\documentclass[11pt]{amsart}
\usepackage{standard}
\usepackage{cleveref}
\usepackage{mathtools}
\AtBeginDocument{\let\coloneq\coloneqq} 
\usepackage{xcolor}
\usepackage{enumitem}

  \definecolor{darkgreen}{rgb}{0.0, 0.4, 0.13}

\usepackage[a4paper]{geometry}
\title[Resolvent estimates for Maxwell's equations]{Maxwell's equations in exterior domains:~nontrapping resolvent estimates and analysis of PML truncation}
\date{\today}
\author{Izak Oltman, Euan A.~Spence, Jared Wunsch, and Yuzhou Joey Zou}

\newcommand{\bT}{\mathbf{T}}
\newcommand{\bg}{\mathbf{g}}
\newcommand{\bn}{\mathbf{n}}
\newcommand{\bx}{\mathbf{x}}
\newcommand{\by}{\mathbf{y}}
\newcommand{\bu}{\mathbf{u}}

\newcommand{\bE}{\mathbf{E}}
\newcommand{\bH}{\mathbf{H}}
\newcommand{\bF}{\mathbf{F}}
\newcommand{\bG}{\mathbf{G}}

\newcommand{\hbE}{\hat{\mathbf{E}}}
\newcommand{\hbH}{\hat{\mathbf{H}}}
\newcommand{\hbe}{\hat{\mathbf{e}}}
\newcommand{\hbh}{\hat{\mathbf{h}}}

\renewcommand{\bf}{\mathbf{f}}
\newcommand{\bv}{\mathbf{v}}
\newcommand{\bw}{\mathbf{w}}
\newcommand{\balpha}{\boldsymbol{\alpha}}
\newcommand{\bbeta}{\boldsymbol{\beta}}

\newcommand{\bz}{\mathbf{z}}

\newcommand{\p}{\partial}
\newcommand{\m}{\mathbf{m}}
\renewcommand{\j}{\mathbf{j}}
\newcommand{\br}{\mathbf{r}}
\newcommand{\bs}{\mathbf{s}}
\newcommand{\hbr}{\hat{\mathbf{r}}}
\DeclareMathOperator{\curlt}{curl}
\newcommand{\curl}{{\rm curl}}
\newcommand*{\dd}{\mathop{}\!\mathrm{d}}

\newcommand{\R}{\mathbb{R}}
\newcommand{\Rscat}{R_{\rm scat}}
\newcommand{\Rstart}{R_{\rm start}}
\newcommand{\Rlin}{R_{\rm lin}}
\newcommand{\Rtr}{R_{\rm tr}}
\newcommand{\set}[1]{ \left \{ #1 \right  \}}
\newcommand{\loc}{\text{loc}}
\newcommand{\Id}{\operatorname{Id}}

\newcommand{\newE}{\hbE}
\newcommand{\newH}{\hbH}
\newcommand{\newF}{\mathbf{F}}
\newcommand{\newG}{\mathbf{G}}
\newcommand{\newU}{\widehat{\mathbf{U}}}
\newcommand{\newV}{\widehat{\mathbf{V}}}

\newcommand{\cM}{\mathcal{M}}
\newcommand{\bnu}{\boldsymbol{\nu}}
\newcommand{\btau}{\bT}
\newcommand{\brho}{\boldsymbol{\rho}}
\newcommand{\beq}{\begin{equation}}
\newcommand{\eeq}{\end{equation}}
\newcommand{\beqs}{\begin{equation*}}
\newcommand{\eeqs}{\end{equation*}}
\newcommand{\tr}{{\rm{tr}}}
\newcommand{\fr}{{\rm{free}}}

\newcommand{\dataF}{\mathbf{m}}
\newcommand{\dataG}{\mathbf{j}}

\begin{document}

\begin{abstract}
We prove sharp, frequency-explicit bounds on the solution operator (a.k.a. the resolvent) for the time-harmonic Maxwell equations in the exterior of a nontrapping, perfectly conducting obstacle.

We also establish analogous bounds on a commonly-used approximation to the solution of this problem, namely that obtained by truncating the exterior domain with a perfectly conducting boundary condition, and inserting a perfectly matched layer (PML) -- a.k.a.~complex scaling -- near the truncation boundary. Specifically, we treat radial PML with a Lipschitz truncation boundary
and Cartesian PML with truncation on the faces of a box, 
showing that the approximation error decays exponentially with respect to the frequency, scaling strength, and layer width.

To our knowledge, these are the first sharp frequency-explicit bounds for (i) the Maxwell resolvent exterior to a non-empty perfectly conducting obstacle, (ii) the Maxwell radial PML solution and error for a non-empty scatterer, and (iii) the Maxwell Cartesian PML solution and error, even when the scatterer is empty.
\end{abstract}

\maketitle

\section{Introduction}

\subsection{Maxwell's equation in exterior domains}  
Let $\Omega\subset \RR^3$ be a connected exterior domain with smooth boundary $\Gamma$;
let $\bn$ denote the exterior normal vector field to $\Omega$. 
We assume that $\Gamma$ is perfectly conducting and consider the \emph{time-harmonic Maxwell resolvent}; i.e., we consider in $\Omega$ the inhomogeneous system
\begin{align}\label{inhomog}
    \begin{cases}
        \nabla \times \hat \bH + i \omega \hat\bE  = \j \\
        \nabla \times \hat \bE - i\omega \hat \bH=-\m \\
       \hat  \bE \times \bn |_\Gamma = {\mathbf 0}
    \end{cases}
\end{align}
in the notation of, e.g., \cite{AbNe:92}.
We study the scattering problem, which is to say we focus attention on
\emph{outgoing} solutions of \eqref{inhomog}.  These are the solutions
satisfying the Silver--M\"uller radiation condition
\be\label{silvermuller}
(\nabla \times \hbE) \times \hbr-i\omega \hbE =o(r^{-1}),\quad
  (\nabla \times \hbH) \times \hbr-i\omega \hbH =o(r^{-1})
  \ee
 where $r=|\bx|$ and $\hbr=\bx/|\bx|$.

We slightly abuse notation by setting
\begin{align}
  H_c^k(\overline\Omega;\CC^3)
  \coloneqq
  \left\{
    \bu\in H^k(\Omega;\CC^3):
    \supp_{\overline\Omega}\bu\ \text{is compact}
  \right\}.
\end{align}
In particular, the support is permitted to meet $\Gamma$.
Since we are particularly interested in high-frequency asymptotics,
we set
$$
h=\abs{\omega}^{-1}
$$
and phrase our main estimates in the language of \emph{semiclassical Sobolev norms}, with
derivatives scaled by $\omega^{-1}$, i.e.,
\begin{align}\label{eq:sobolev_def}
  \norm{u}^2_{H^k_h} \coloneq \sum_{\abs{\alpha}\leq k} \norm{(\omega^{-1}
  D)^\alpha u}^2_{L^2}=\sum_{\abs{\alpha}\leq k} \norm{(h
  D)^\alpha u}^2_{L^2}.
\end{align}

\subsection{Nontrapping resolvent estimates}

\begin{theorem}[Nontrapping resolvent estimate]\label{t:main}
  Suppose the domain $\Omega$ is non-trapping. 
Given a compact set $K$ and $\chi
\in \mathcal{C}_c^\infty(\RR^3)$ there exists $C>0$ such that the following is true. Given 
  $\j, \m \in
  H^2_c(\overline{\Omega})$ with $(\supp \j\cup \supp \m)\subset K$ and $\omega\in \RR\backslash(-1,1)$, 
  the solution to
\eqref{inhomog} satisfying \eqref{silvermuller} is unique in $H^2_\loc(\overline\Omega)$ and enjoys 
the estimates
\be\begin{aligned}\label{mainest}
\norm{\chi\hbE}_{H^2_h} &\leq C \big(
\norm{\j}_{H^2_h}+\norm{\m}_{H^1_h}\big),\\
\norm{\chi\hbH}_{H^2_h} &\leq C \big( \norm{\m}_{H^2_h}+\norm{\j}_{H^1_h}\big).
\end{aligned}
\ee
\end{theorem}

The non-trapping hypothesis in Theorem \ref{t:main} is that any classical particle trajectory
(i.e., unit-speed motion in a straight line) reflecting off the obstacle according to
the generalized bicharacteristic flow of Melrose--Sj\"ostrand
eventually escapes any compact subset of $\Omega$; see Section 24.3 of \cite{Ho:07} for
details.

The main ingredients in the proof of Theorem \ref{t:main} are the following:
\begin{itemize}
\item
A propagation of singularities result of Yamamoto \cite{yamamoto1988singularities} that
tells us that solutions to the  time-dependent Maxwell
equations with homogeneous boundary conditions (assuming non-trapping) are eventually smooth
in any compact region, subject to the non-trapping hypothesis (a ``weak
Huygens principle'')
\item
  An extension argument for reducing to the case of homogeneous
  boundary conditions in the case   when 
there are volume currents whose support can meet the boundary,
    crucially working in semiclassically scaled spaces.
\item
  The parametrix construction of Vainberg \cite{Va:88}, which converts
  the weak Huygens principle into information about analytic
  continuation and estimates for the resolvent; here we adapt this to the vectorial setting, verifying that the boundary-value problems satisfy the resulting vectorial black-box-Vainberg hypotheses.
  \end{itemize}

Theorem \ref{t:main} combined with a duality argument gives the following  bound for $L^2$ data. To state this result we recall the notation that, 
for a Lipschitz domain $D$ with exterior normal vector field $\bnu$,
\[
H(\curlt; D):= \{ \bv \in L^2(D) :  \nabla\times\bv \in L^2(D)\}, 
\]
\[
 H_0(\curlt; D):= \{ \bv \in L^2(D) :  \nabla\times\bv \in L^2(D),\, \bnu \times \bv = {\mathbf 0} \,\text{ on } \,\partial D\},
\]
where the homogeneous perfect electric conductor (PEC) boundary condition makes sense on elements of $H(\curlt;D)$ for $D$ Lipschitz by, e.g., \cite[\S3.5.3]{Mo:03}, and
\[
H_{\rm loc}(\curlt ; \Omega):= \big\{ \bv : \chi \bv \in H(\curlt; \Omega) \text{ for all } \chi\in \mathcal{C}_c^\infty(\R^3;\R)\big\},
\]
\[
H_{0, \rm loc }(\curlt ; \Omega):= \big\{ \bv : \chi \bv \in H_0(\curl; \Omega) \text{ for all } \chi \in \mathcal{C}_c^\infty(\R^3;\R)\big\}.
\]

\begin{corollary}[Nontrapping resolvent estimate for $L^2$ data]\label{c:main}
  Suppose the domain $\Omega$ is non-trapping. 
Given a compact set $K$ and $\chi
\in \mathcal{C}_c^\infty(\RR^3)$ there exists $C>0$ such that the following is true. Given 
  $\j, \m \in
  L^2_c(\overline{\Omega})$ with $(\supp \j\cup \supp \m)\subset K$ and $\omega\in \RR\backslash(-1,1)$, 
 there exists a unique $(\newE, \newH) \in H_{0,\rm loc}(\curlt ; \Omega)\times H_{\rm loc}(\curl;\Omega)$ 
satisfying \eqref{inhomog}
and  \eqref{silvermuller} and such that 
\beqs
|\omega|^{-1} \norm{\chi \nabla\times\hbE}_{L^2} + |\omega|^{-1} \norm{\chi\nabla\times \hbH}_{L^2} + 
\norm{\chi\hbE}_{L^2} +\norm{\chi\hbH}_{L^2} \leq C \big(
\norm{\j}_{L^2}+\norm{\m}_{L^2}\big).
\eeqs
\end{corollary}

We highlight that the bounds in Theorem \ref{t:main} and Corollary \ref{c:main} are sharp in their $\omega$-dependence; this can be seen by considering the case $\Omega^c=\emptyset$ and $\hbE$ and $\hbH$ given by plane waves multiplied by appropriate cut-off functions (see, e.g., \cite[\S1.4.1]{ChMoSp:23}).

\begin{remark}[The context and novelty of Theorem \ref{t:main} and Corollary \ref{c:main}]
To our knowledge, the only other $\omega$-explicit resolvent estimates for exterior Maxwell with real $\omega$ are the following:
\begin{itemize}
\item The paper \cite[Theorem 3.10]{MaShenWangYang2018} proves a resolvent estimate in the exterior of a PEC ball with a $\omega^{1/3}$ loss; this is proved by expanding the data and solution in vector spherical harmonics and proving bounds on the appropriate combination of Hankel and Bessel functions. 
\item The paper \cite{ChMoSp:23} proves the sharp resolvent estimate for scattering by variable $\epsilon,\mu \in L^\infty$ satisfying a condition stronger than nontrapping (and, in particular, having wave speed jumps only of the nontrapping sign across star-shaped interfaces). This is proved by using the Morawetz multiplier (a.k.a.~the vector field method) for $\epsilon,\mu \in W^{1,\infty}$ and then using approximation arguments to reduce the regularity to $L^\infty$. We note that the multiplier method used in this paper does not apply to PEC boundary conditions -- this can be seen from \cite[Equation 2.13]{ChMoSp:23} where the boundary terms are sign-indefinite under $\bn \times \newE={\mathbf 0}$ and $\bn \cdot \newH=0$ (with this fact also discussed in \cite[Pages 4146-4147]{NguyenTran2019}).
\end{itemize} 
The bounds in Theorem \ref{t:main} and Corollary \ref{c:main} are therefore the first sharp frequency-explicit bounds on the Maxwell solution in the exterior of a non-empty PEC obstacle, and the first frequency-explicit bounds (even non-sharp) on the Maxwell solution in the exterior of a PEC obstacle that is not a ball.

While not proving resolvent estimates the following papers are also relevant.
\begin{itemize}
\item The paper \cite{Kapitonov1990} proves local exponential energy decay for the time-dependent Maxwell equations in the exterior of a star-shaped obstacle with the impedance boundary condition
(recall that this absorbs energy, in contrast to a PEC boundary condition that reflects energy). Via the Fourier transform, this is morally equivalent to a resolvent estimate for this problem for real $\omega$. We note that \cite{Morawetz1974} considers the time-dependent Maxwell equations in the exterior of a PEC star-shaped obstacle and states local exponential energy decay. However, 
there is a sign error in the second term in \cite[Equation 9]{Morawetz1974} (the fact that an error exists in this paper was also communicated to the second author by Morawetz in October 2012); this is consistent with the fact mentioned above that the standard Morawetz multiplier in the frequency domain gives rise to sign-indefinite boundary terms.
\item The paper \cite{DAnconaSchnaubelt2022} proves global Strichartz estimates for a matrix-valued Helmholtz-type operator arising from Maxwell's equations, under the assumption that the product $\epsilon \mu$ satisfies a nontrapping assumption.
\item The paper \cite{Schippa2022} proves global \(L^p\to L^q\) estimates for complex frequencies and certain, constant, $\epsilon$ and $\mu$, with the follow-up paper \cite{MandelSchippa2022} considering more-general coefficients. 
\end{itemize}
\end{remark}

\subsection{Analysis of PML truncation}\label{sec:PML}

In numerical-analysis applications, a commonly-used approximation of the solution of the exterior Maxwell equation is obtained by truncating $\Omega$ outside the support of the data and introducing a \emph{perfectly matched layer (PML)} in which the PDE coefficients are modified according to a complex change of variables that converts the oscillation of solutions satisfying the Silver-M\"uller radiation condition \eqref{silvermuller} into exponential decay. In the analysis literature this complex change of variables is known as \emph{complex scaling} and (in the scalar case) dates back to \cite{AgCo:71} (see \cite[\S4.7]{dyatlov2019mathematical} and the references therein). PML with scaling in Cartesian coordinate directions was first introduced in \cite{Be:94} and radial scaling in \cite{CoMo:98a}.

We consider two choices of PML. For radial PML, $R>0$ denotes a radius
and $\mathcal B_R:=B_R(0)$. For Cartesian PML, $R=(R_j)_{j=1}^3$ denotes the half-widths of the open box
\[
 \mathcal B_R:=\prod_{j=1}^3(-R_j,R_j).
\]
When we write 
inequalities involving Cartesian half-widths, these are understood componentwise,
and $(R+t)_j:=R_j+t$ for $t\in\R$. Given $\varepsilon>0$,
choose $\Rscat,\Rstart,\Rlin,\Rtr$ such that $\Omega^c\subset\mathcal B_{\Rscat}$ and
\begin{equation}\label{eq:cart-boxes}
 0<\Rscat<\Rstart,\qquad \Rstart+\varepsilon<\Rlin,\qquad
 \Rlin+\varepsilon<\Rtr
\end{equation}
(in the Cartesian case $R_{\star}=(R_{\star, j})_{j=1}^3$, for $\star\in\{ {\rm scat}, {\rm start}, {\rm lin}, {\rm tr}\}$).

For radial PML choose $f\in C^3([0,\infty);\R)$ and for Cartesian PML
choose $f_j\in \mathcal{C}^\infty(\R;\R)$, $j=1,2,3$, satisfying, respectively,
\begin{alignat}{3}
 f(r)=0\ (r\le\Rstart),&\qquad
 f'(r)>0\ (r>\Rstart),&\qquad
 f(r)=r\ (r\ge\Rlin),\label{eq:radialprofile}\\
 f_j(t)=0\ (|t|\le R_{{\rm start},j}),&\qquad
 f_j'(t)>0\ (|t|>R_{{\rm start},j}),&\qquad
 f_j(t)=t\ (|t|\ge R_{{\rm lin},j}).\label{eq:cart-scaling}
\end{alignat}
(The difference in regularity is because we use a semiclassical propagation result in the Cartesian case, but not in the radial case; see the discussion in Remark \ref{rem:PMLideas}.)
For $\theta\in(0,\pi/2)$, define
\begin{equation}\label{eq:scaling}
 \Phi_\theta(\bx):=\bx+i\tan\theta
 \begin{cases}
   f(|\bx|)\widehat \bx & \text{for radial PML},\\
   (f_1(x_1),f_2(x_2),f_3(x_3)) & \text{for Cartesian PML}.
 \end{cases}
\end{equation}
Here $\widehat \bx=\bx/|\bx|$ for $\bx\ne0$, with $f(|\bx|)\widehat \bx$ defined
to be zero at the origin. 
Observe that, in both cases, $\Phi_\theta$ is the identity on $\mathcal B_{\Rstart}$. Let
\begin{equation}\label{eq:Mtheta}
 J_\theta:=\det(D\Phi_\theta)\quad\text{ and }\quad
 M_\theta:=J_\theta(D\Phi_\theta)^{-1}(D\Phi_\theta)^{-T}.
\end{equation}
Let $D_\tr$ be a bounded Lipschitz domain satisfying
\begin{equation}\label{eq:trgeometry}
 \begin{aligned}
  \overline{\mathcal B_{\Rtr}} &\subset D_\tr
       &\text{for radial PML},\\
  D_\tr &=\mathcal B_{\Rtr} &\text{for Cartesian PML}.
 \end{aligned}
\end{equation}
The truncated exterior domain and its artificial boundary are then defined by
\beq\label{eq:Omegatr}
 \Omega_\tr:=D_\tr\cap\Omega \qquad\text{and}\qquad
 \partial\Omega_\tr\setminus\partial\Omega=\partial D_\tr,
\eeq
and the PML width is then
\begin{equation}\label{eq:width}
 \operatorname{dist}\big(\overline{\mathcal B_{\Rstart}},\partial\mathcal B_{\Rtr}\big)
 =
 \begin{cases}
  \Rtr-\Rstart & \text{for radial PML},\\
  \min_{1\le j\le 3}(R_{{\rm tr},j}-R_{{\rm start},j}) & \text{for Cartesian PML}.
 \end{cases}
\end{equation}
For fixed $\varepsilon$, $\Rscat$, $\Rstart$, $\Rlin$ and scaling profiles,
we say that $(\Rtr,D_\tr)$ is an \emph{admissible truncation} if
$\Rtr>\Rlin+\varepsilon$ and \eqref{eq:trgeometry} holds.

Given $\dataF, \dataG \in L^2_c(\Omega)$ that are zero almost everywhere outside $\mathcal{B}_{\Rstart}$, the PML approximation to the solution $(\newE,\newH)$ of \eqref{inhomog},\eqref{silvermuller} 
is defined as the solution to 
\begin{equation}\label{eq:PML}
 \begin{pmatrix}\nabla\times \newE_\tr-i\omega M_\theta \newH_\tr\\\nabla\times \newH_\tr+i\omega M_\theta \newE_\tr \end{pmatrix}
 =\begin{pmatrix}-\dataF\\\dataG\end{pmatrix} \text{ in } \Omega_\tr 
    \qquad \bnu\times \newE_\tr={\mathbf 0}\text{ on } \partial \Omega_\tr,
\end{equation}
where $\bnu$ is the exterior normal vector field to $\Omega_\tr$  (so that $\bnu=-\bn$ on $\Gamma$); for the derivation of this system, see \S\ref{a:scaled} below.
 Note that in the results about PML, for simplicity, we only consider $\omega>0$ (when $\omega<0$, one needs to replace $\theta$ by $-\theta$ in \eqref{eq:scaling}).

\begin{theorem}[PML solution operator inherits the nontrapping estimate]\label{t:PMLinherit_intro}
Suppose that $\Omega$ is nontrapping.
Given either scaling in \eqref{eq:scaling} and $\varepsilon\in(0,\pi/4)$, 
there exist $C,\omega_0>0$ such that, for every admissible truncation, all
$\theta\in(\varepsilon,\pi/2-\varepsilon)$,
all  $\omega\geq \omega_0$, 
and all $\dataF, \dataG \in L^2(\Omega_\tr)$, 
the solution to \eqref{eq:PML} exists, is unique, and satisfies 
\be\begin{aligned}
\omega^{-1} \norm{\nabla\times \newE_\tr}_{L^2} + \omega^{-1} \norm{\nabla\times\newH_\tr}_{L^2} +
\norm{\newE_\tr}_{L^2} + \norm{\newH_\tr }_{L^2}\leq C \big(
\norm{\j}_{L^2}+\norm{\m}_{L^2}\big).
\end{aligned}
\label{eq:PMLbound}
\ee
\end{theorem}
We highlight that, while $\dataF$ and $\dataG$ in \eqref{eq:PML} must be zero outside $\mathcal{B}_{\Rstart}$ for the PML solution to be a sensible approximation to the Maxwell scattering problem, Theorem \ref{t:PMLinherit_intro} proves a bound for general $L^2(\Omega_\tr)$ data (i.e., the theorem proves a bound on the PML solution operator.

\begin{remark}[Existence and uniqueness of the PML solution]
Theorem \ref{t:PMLinherit_intro} proves that the PML solution \eqref{eq:PML} exists and is unique for $\omega$ sufficiently large. 

For radial PML \cite[Theorems 4.2 and 5.1]{BrPa:07} prove this existence and uniqueness for general truncation boundaries (for the Maxwell equations in second-order form) when the PML width is sufficiently large, while 
\cite[Theorem 3.2(i)]{BaoWu2005} prove it for spherical truncation boundaries with \emph{either} the PML scaling \emph{or} the PML width is sufficiently large. 

For Cartesian PML \cite[Theorem 6.1]{bramble2012analysis} prove this existence and uniqueness (for the Maxwell equations in second-order form) when the PML width is sufficiently large. 

We note that, to our knowledge, even in the Helmholtz case it is still not yet known if the PML solution exists for all $\omega>0$. 
\end{remark}

\begin{theorem}[The PML error is exponentially small]
\label{t:exp_conv_intro}
Suppose that $\Omega$ is nontrapping. 
Given either scaling in \eqref{eq:scaling} and $\varepsilon\in(0,\pi/4)$,
there exists $c_*>0$ -- with $c_*=1/2$  for radial PML --
 such that, for all $0<c<c_*$, there exist $C,\omega_0>0$
such that, for every admissible truncation, all
$\theta\in(\varepsilon,\pi/2-\varepsilon)$, 
  all  $\omega\geq \omega_0$, 
and all $\dataF, \dataG \in L^2(\Omega)$ equal to zero almost everywhere
outside $\mathcal B_{\Rstart}$ the solution to \eqref{eq:PML} exists, is unique, and satisfies
\beq
\label{eq:error}
\begin{aligned}
&
\omega^{-1}\norm{\nabla\times(\newE-\newE_\tr)}_{L^2(\mathcal B_{\Rstart}\cap\Omega)}
+\omega^{-1}\norm{\nabla\times(\newH-\newH_\tr)}_{L^2(\mathcal B_{\Rstart}\cap\Omega)}
\\
&\qquad+
\|\newE-\newE_\tr\|_{L^2(\mathcal B_{\Rstart}\cap\Omega)}
+\|\newH-\newH_\tr\|_{L^2(\mathcal B_{\Rstart}\cap\Omega)}
\\&\leq C\exp\big(-c\omega\tan\theta\,
  \operatorname{dist}(\overline{\mathcal B_{\Rstart}},\partial\mathcal B_{\Rtr})\big)
 \big(\|\dataF\|_{L^2(\mathcal B_{\Rstart}\cap\Omega)}
          +\|\dataG\|_{L^2(\mathcal B_{\Rstart}\cap\Omega)}\big).
\end{aligned}
\eeq
\end{theorem}
In other words, the error incurred by approximating $\newE$ by $\newE_\tr$ decays exponentially in the width of the PML ($\operatorname{dist}(\overline{\mathcal B_{\Rstart}},\partial\mathcal B_{\Rtr}$), the strength of the scaling (via $\tan \theta$), and the frequency $\omega$.

\begin{remark}[Generalizations of Theorems \ref{t:PMLinherit_intro} and \ref{t:exp_conv_intro}]
In Theorems \ref{t:PMLinherit} and \ref{t:exp_conv} below we prove more general versions of Theorems \ref{t:PMLinherit_intro} and \ref{t:exp_conv_intro}:~namely that if the resolvent is polynomially bounded in $\omega$, then (i) the PML solution operator is bounded by an $\omega$-independent multiple of the Maxwell resolvent, and (ii) the difference between the PML solution and the Maxwell scattering solution is exponentially small in $\omega$, $\tan \theta$, and
the PML width
$\operatorname{dist}(\overline{\mathcal B_{\Rstart}},\partial\mathcal B_{\Rtr})$. These more-general results hold independent of the particular scatterer, and thus, in particular, imply results analogous to 
Theorems \ref{t:PMLinherit_intro} and \ref{t:exp_conv_intro} about the PML approximation to the time-harmonic Maxwell equations with the particular $\epsilon,\mu\in L^\infty$ 
studied in \cite{ChMoSp:23} (satisfying a nontrapping condition).
\end{remark}

\begin{remark}[The context and novelty of Theorems \ref{t:PMLinherit_intro} and \ref{t:exp_conv_intro}]
The non-frequency-explicit analysis of radial PML truncation for Maxwell was performed in \cite{BaoWu2005, BrPa:07}, with \cite{BaoWu2005} considering truncation by a ball, and \cite{BrPa:07} considering truncation by a general Lipschitz boundary (as in this paper).
The non-frequency explicit analysis of cartesian PML truncation for Maxwell was performed in \cite{bramble2012analysis}.

To our knowledge, the only frequency-explicit results about Maxwell PML truncation in the literature are in the very recent paper \cite{ShiLiWu2026}. This paper considers the constant-coefficient time-harmonic Maxwell equations (in second-order form) in free space (i.e., with no scattering). For a radial PML and spherical truncation boundary, \cite[Theorem 3.4]{ShiLiWu2026} proves the bound \eqref{eq:PMLbound} when $\omega$ and the PML absorption strength are sufficiently large relative to the PML width; this is done by expanding in vector spherical harmonics and bounding the relevant combinations of Hankel and Bessel functions. Combining this bound with \cite[Theorem 3.2]{BaoWu2005} gives a frequency-explicit bound on the PML error in terms of the data (although this fact seems not to be noted in \cite{ShiLiWu2026}).

Theorems \ref{t:PMLinherit_intro} and \ref{t:exp_conv_intro} are 
therefore the first frequency-explicit bounds on (i) the Maxwell radial PML solution/PML error for a non-empty scatterer, and 
(ii) the Maxwell Cartesian PML solution and PML error (even when the scatterer is empty).
\end{remark}

\begin{remark}[The use of Theorems \ref{t:PMLinherit_intro} and \ref{t:exp_conv_intro} in the numerical analysis of the time-harmonic Maxwell equations]
The frequency-explicit analyses of numerical methods for computing approximations to the solution of the time-harmonic Maxwell equations rely on a bound on the relevant Maxwell solution operator. 
For scattering by a nontrapping PEC obstacle, with the radiation condition approximated by a PML, the relevant bound is then given by Theorem \ref{t:PMLinherit_intro}. For example, 
for the finite-element analyses of \cite{ChGaSp:26} 
and \cite{ChaumontFreletVega2024DG} applied to this PML problem, Theorem \ref{t:PMLinherit_intro} gives an $\omega$-explicit bound on, respectively, the quantity in \cite[Equation 1.3]{ChGaSp:26} and the quantities in \cite[Assumption 2.2]{ChaumontFreletVega2024DG}.

We highlight that a large number of finite-element analyses for the time-harmonic Maxwell equations consider the constant-coefficient interior impedance problem; i.e., no scatterer, and the radiation condition approximated by an impedance boundary condition; see, e.g., \cite{HiptmairMoiolaPerugia2013, FengWu2014, FengLuXu2016,
LuChenQiu2017,
LuWuXu2019,
NicaiseTomezyk2020,
MelenkSauter2024,
MelenkWorgotter2026,LuWu2026Recovery}.
 This approximation of the radiation condition gives errors bounded below in frequency \cite{GLS1} (in contrast to the exponential accuracy of PML); however an attraction of the interior impedance problem is that a frequency-explicit bound on the solution was given in \cite{HiMoPe:11} (using the Morawetz multiplier). Theorems \ref{t:PMLinherit_intro} and \ref{t:exp_conv_intro} mean that these analyses can now be repeated for a nontrapping PEC obstacle with a radial or Cartesian PML and fully frequency-explicit error bounds obtained.
\end{remark}

\begin{remark}[The ideas behind the proofs of Theorems  \ref{t:PMLinherit_intro} and \ref{t:exp_conv_intro}]\label{rem:PMLideas}
Theorems \ref{t:PMLinherit_intro} and \ref{t:exp_conv_intro} use a combination and refinement of the Helmholtz arguments in \cite{GLS2} (for radial PML) and \cite{AGS3} (for Cartesian PML), translated to the Maxwell setting. The overall line of argument is as follows.
\begin{enumerate}
\item Obtain a bound on the free scaled Maxwell resolvent from the bound on the free scaled Helmholtz resolvent in \cite[Theorem 3.2]{GLS2} (for radial PML) or \cite[Theorem 3.1]{AGS3} (for Cartesian PML); see Lemma \ref{lem:free} below.
\item Show that the scaled Maxwell resolvent (with obstacle) inherits the resolvent bound (see Theorem \ref{thm:scaledbound}). This result uses 
(i) the free scaled bound and (ii) agreement of the two resolvents away from scaling (which in turn uses the free scaled resolvent).
\item For radial PML, bound the solution near the truncation boundary by
integration by parts using ellipticity of the PML operator in the scaling region (Lemmas \ref{lem:absorption} and \ref{lem:iteration}).
For Cartesian PML, use a reflection argument to remove the boundary, and then apply 
the propagation argument of \cite[Lemma 5.1]{AGS3} to the resulting scalar Helmholtz
equations (Lemma \ref{lem:cart-boundary}).
\item Use the results in Points 2 and 3 to show that the Maxwell PML resolvent inherits the resolvent bound (Theorems 
\ref{t:PMLinherit_intro}/\ref{t:PMLinherit}).
\item Use the results in Points 2 and 4, along with decay estimates of the fundamental solution in the scaled region (Lemmas \ref{lem:decay}), to prove exponential convergence of the PML solution (Theorems \ref{t:exp_conv_intro}/\ref{t:exp_conv}).
\end{enumerate}

\end{remark}

  \subsection*{Acknowledgements}

  The authors are grateful to 
  Nicolas Burq for helpful discussions.
  IO acknowledges support from NSF grant DMS-2136217.
ES acknowledges support from ERC Synergy Grant ``PSINumScat'' 101167139.
  JW acknowledges partial support from NSF grants DMS-2054424 and DMS-2452331 and from Simons Foundation grant MPS-TSM-00007464. 
  
  \subsection{Semiclassical analysis}\label{sec:SCA}
  As noted above, we use the scale of semiclassical Sobolev spaces for the bookkeeping of high-frequency estimates.
  This scale of spaces can be defined globally on $\RR^n$ as having norms
  $$
\norm{f}_{H^s_h(\RR^n)} = \norm{\ang{hD}^s f}_{L^2(\RR^n)},
  $$
where $\langle\cdot\rangle\coloneq (1+ |\cdot|^2)^{1/2}$,  
  and are coordinate invariant (hence are well-defined on $\Gamma$ as
well).  They can be localized to half-spaces or
domains with boundary as in \cite[Appendix B.2]{Ho:07}.  We mainly deal with integer Sobolev exponents on the domain $\Omega$, so
that we can freely use the physical space definition
\eqref{eq:sobolev_def} in that setting;
however, we will also need to consider half-integer Sobolev exponents on the boundary $\Gamma$ for trace estimate purposes,
for which we use the localized version of the spaces defined via the Fourier transform above.

If we let
$$
\operatorname{Diff}_h^k(\RR^n)=\big\{\sum_{\abs{\alpha}\leq k} a_\alpha(x; h) (hD)^\alpha\big\}
$$
denote the space of semiclassical differential operators (with
coefficients that are smooth in $x$ and $h$) then each $P\in
\operatorname{Diff}_h^k(\RR^n)$ acts continuously as a map $P: H^s_h(\RR^n)\to
H^{s-k}_h(\RR^n)$ for all $s$.   This likewise holds locally on the exterior domain
$\Omega$ (away from $\Gamma$).
For $k\in \{1,2\}$,  $P\in
\operatorname{Diff}_h^k(\RR^n)$ also maps
$H^k_h(\Omega) \to L^2(\Omega)$.

See
\cite[Section 5.15]{Hi:25} or \cite[Section E.1]{dyatlov2019mathematical}
for a more thorough introduction to
semiclassical Sobolev spaces. A discussion of trace estimates in
semiclassical spaces, for which we have not been able to find a
suitable reference, is in Appendix~\ref{section:trace} below.

  \section{Preliminaries}\label{sec:setup}

In this section, we discuss the correct boundary conditions for the
time-harmonic inhomogeneous system, and the reduction to scalar
equations of second order.

\subsection{Boundary condition}
We now turn to the question of the boundary condition for $\hbH$,
which appears to have been omitted from formulation of the inhomogeneous 
\eqref{inhomog}; in fact such a condition is implicit.   The boundary condition
on $\hbE$ implies that along $\Gamma$, $\hbE=f\bn$ for some scalar
function $f$.  We may extend $\bn$ to a vector field in the interior
with $\nabla \times \bn={\mathbf 0}$ since
$\bn$ can
be extended to be locally the gradient of a scalar function (signed
distance to the boundary).
In terms of our local extension, then, $\hbE=f \bn+g\bw$
for some vector field $\bw$ and scalar function $g$ vanishing on
$\Gamma$. Note that
$\nabla g$ is normal to $\Gamma$. 
Then $$\nabla \times
\hbE\rvert_\Gamma=(\nabla f \times \bn + \nabla g \times \bw)\rvert_\Gamma$$
is tangent to $\Gamma$, hence taking the dot
product of the second equation in \eqref{inhomog} with $\bn$ gives
$$
\bn \cdot \hbH|_\Gamma=(i\omega)^{-1} \bn \cdot \m|_\Gamma.
$$
  
\subsection{Reduction to Helmholtz}
  We take both the curl and divergence of the first two equations in
  \eqref{inhomog} to obtain
\be
\begin{aligned}\label{curlanddiv}
  \nabla \times \nabla \times\hbH+i\omega \nabla \times \hbE & =\nabla \times \j\\
\nabla \times \nabla \times \hbE -i\omega \nabla \times \hbH &= -\nabla \times
\m\\
i\omega \nabla \cdot \hbE &=\nabla \cdot \j\\
-i\omega \nabla \cdot \hbH &=-\nabla \cdot \m.
\end{aligned}
\ee
Using
$$
\nabla \times \nabla \times\bu =-\Lap\bu + \nabla (\nabla \cdot \bu)
$$
and plugging the second pair of equations into divergence terms in the first, we obtain
\be\label{helmholtz-system}
\begin{aligned}
-\Lap\hbH-\omega^2 \hbH &=\nabla \times \j+i\omega \m-(i\omega)^{-1}
\nabla (\nabla \cdot \m)=:\m'\\
-\Lap\hbE-\omega^2 \hbE &=-\nabla \times \m+i\omega \j-(i\omega)^{-1}
\nabla (\nabla \cdot \j)=:\j'.
\end{aligned}
\ee
(Cf.\ \cite{Ce:96}, Ch.~3, Sec.~1.2.1.)
For later reference, we record estimates on the inhomogeneities in
terms of the scale of semiclassical Sobolev spaces defined above in \eqref{eq:sobolev_def}. 

\begin{lemma}\label{lemma:jmestimates}
For $\j'$ and $\m'$ defined as in \eqref{helmholtz-system}, 
  \be\label{primedestimates0}
\begin{aligned}
\abs{\omega}^{-1}\norm{\j'}_{L^2} &\leq  \norm{\j}_{H^2_h}+\norm{\m}_{H^1_h},\\
\abs{\omega}^{-1}  \norm{\m'}_{L^2} &\leq \norm{\m}_{H^2_h}+\norm{\j}_{H^1_h}.
  \end{aligned}
  \ee
  \end{lemma}
  \begin{proof}
From \eqref{helmholtz-system},
\be
\begin{aligned}
\norm{\j'}_{L^2} &\leq  \norm{D
    \m}_{L^2}+\abs{\omega}\norm{\j}_{L^2}+\abs{\omega}^{-1} \norm{D^2 \j}_{L^2}\\
  \norm{\m'}_{L^2} &\leq \norm{D
    \j}_{L^2}+\abs{\omega}\norm{\m}_{L^2}+\abs{\omega}^{-1} \norm{D^2 \m}_{L^2}
  \end{aligned}
  \ee
with $\norm{D\bullet}^2_{L^2}$ denoting $\sum_j \norm{D_j \bullet}^2_{L^2}$ and
$\norm{D^2\bullet}^2_{L^2}=\sum_{i,j}\norm{D_iD_j \bullet}^2_{L^2}$, and dividing by
$|\omega|$ gives a semiclassical scaling to the derivatives on the RHS.
    \end{proof}

As noted above, we continue to have a homogeneous boundary condition on $\hbE$ but
recall the inhomogeneous condition that we are forced to accept on $\hbH$:
\be\label{BC0}
       \bn \times \hat  \bE |_\Gamma = {\mathbf 0},\ \bn \cdot \hbH|_\Gamma=(i\omega)^{-1} \bn \cdot \m|_\Gamma.
\ee
       For our formulation as a Helmholtz equation, we need to
       supplement these with the conditions implicit in the equation
       for $\nabla \cdot \hbE$ in \eqref{curlanddiv} as well as the
       equation obtained by taking the cross product of $\bn$ with the
       first equation in \eqref{inhomog}. In light of the
       homogeneous boundary condition on $\bn \times \hbE$, these conditions read
       \be\label{inhomog-BC}\begin{aligned}
i\omega \nabla \cdot \hbE \rvert_{\Gamma}&=\nabla \cdot \j\rvert_{\Gamma}\\
\bn \times (\nabla \times \hbH)\rvert_{\Gamma}&= \bn \times \j\rvert_{\Gamma}.
\end{aligned}
\ee

Thus, grouping our boundary conditions separately for $\hbE$ and
$\hbH$, we have arrived at
\be\label{fullBCE}
\begin{aligned}\bn \times \hbE |_\Gamma &= 0,\\ \nabla \cdot \hbE
  \rvert_{\Gamma}&=(i\omega)^{-1} \nabla \cdot \j\rvert_{\Gamma},
\end{aligned}\ee

\be\label{fullBCH}\begin{aligned}
\bn \cdot \hbH\rvert_{\Gamma}&=(i\omega)^{-1} \bn \cdot \m\rvert_{\Gamma},\\ \bn \times (\nabla \times \hbH)\rvert_{\Gamma}&= \bn \times \j\rvert_{\Gamma}.
\end{aligned}\ee

\begin{remark}\label{rem:boundary_cond_name}
  \mbox{}
\begin{enumerate}\item The boundary conditions \eqref{fullBCE} and \eqref{fullBCH} are
sometimes known as \emph{relative} and \emph{absolute} boundary
conditions, respectively, and arise naturally if we convert $\hbE$ and
$\hbH$ to one-forms and view the Helmholtz equations above as arising
from the Hodge Laplacian on forms; see \cite[Chapter 6, Section
3]{taylor1996partial}.

\item
These boundary conditions should be viewed in this context as
inhomogeneous mixed Dirichlet and Neumann
conditions.  In the special case where we have a flat boundary $\Gamma=\{x_3=0\}$,
we get boundary conditions
$$
\begin{aligned}
&E_1=0,\ E_2=0,\ \pa_3 E_3=(i\omega)^{-1}\nabla \cdot \j,\\ &\pa_3
H_1=j_2+(i\omega)^{-1} \pa_1m_3 ,\ \pa_3 H_2=-j_1+(i\omega)^{-1}\pa_2
m_3,\  H_3=(i\omega)^{-1} m_3.
\end{aligned}
$$
\end{enumerate}
\end{remark}

As our final step in converting the Maxwell system into
a (vectorial) Helmholtz system, we now turn to the radiation condition.  By 
\cite[Theorem 6.8]{CoKr:19}, the field $\hbE$ and $\hbH$ automatically
satisfy the Sommerfeld radiation condition
\be\label{Sommerfeld}
(\pa_r -i\omega)\hbE = o(r^{-1}),\ (\pa_r -i\omega )\hbH = o(r^{-1})
\ee
as a consequence of the Silver--M\"uller condition \eqref{silvermuller}.

There is also a converse to the above reasoning: the Helmholtz system
is
in fact \emph{equivalent} to the inhomogeneous Maxwell
system, with the radiation conditions (Sommerfeld and
Silver--M\"uller) moreover equivalent.  We require higher boundary
regularity as a technical crutch here, in order to avoid discussion of
boundary conditions in the weak sense.
\begin{proposition}\label{proposition:equivalence}
Let $\m, \j \in H_c^3(\overline{\Omega})$.
  Vector fields $\hbE$ and $\hbH$ in $H_\loc^2(\overline\Omega)$ solve the
inhomogeneous Maxwell system \eqref{inhomog} and satisfy the
Silver--M\"uller radiation condition \eqref{silvermuller}
iff they solve the Helmholtz system \eqref{helmholtz-system}
  with the
boundary conditions \eqref{fullBCE}, \eqref{fullBCH} and satisfy the Sommerfeld radiation
condition \eqref{Sommerfeld}.
  \end{proposition}
  \begin{proof}
One direction of implication was discussed above; we now tackle the
converse.

Assume that $\hbE$, $\hbH$ satisfy \eqref{helmholtz-system},
\eqref{fullBCE}, \eqref{fullBCH}.  The $H^3$ regularity of the
inhomogeneity now implies that $\m',\ \j' \in H^1$, while $\nabla
\cdot \j\rvert_\Gamma \in H^{3/2}$, $\bn\cdot \m\rvert_\Gamma \in
H^{5/2}$,  $\bn \times \j \rvert_{\Gamma} \in H^{5/2}$.  Higher elliptic
regularity for the Hodge Laplacian \cite[Chapter 5, Proposition
9.7]{taylor1996partial} then gives $\hbE,\ \hbH \in H^3_\loc$.
 
Now let
\be
\begin{aligned}
\bF &=         \nabla \times \hat \bH + i \omega \hat\bE  - \j,\\
\bG&=       \nabla \times \hat \bE - i\omega \hat \bH+\m;
  \end{aligned}
  \ee
  these vector fields are in $H^2_{\loc}$.
A tedious but trivial computation then yields
\be
\begin{aligned}
  (-\Lap-\omega^2)\bF &= 0,\\
  (-\Lap-\omega^2)\bG &= 0.
  \end{aligned}
  \ee
  $\bF$ and $\bG$ also satisfy homogeneous boundary conditions
  (relative or absolute): since $\bF,\ \bG \in H^2_{\loc}$ the
  following computations of boundary traces hold:
  \be
  \begin{aligned}
\bn\times \bF\rvert_\Gamma &=   \bn \times(\nabla \times \hat
\bH)\rvert_\Gamma + i \omega \bn \times\hat\bE\rvert_\Gamma  - \bn
\times \j\rvert_\Gamma={\mathbf 0}
\end{aligned}
\ee
by \eqref{fullBCE}, \eqref{fullBCH}.
Also
\be
\begin{aligned}
\nabla\cdot \bF\rvert_\Gamma &=   \nabla \cdot(\nabla \times 
\hbH)\rvert_\Gamma + i \omega \nabla \cdot\hbE\rvert_\Gamma  - \nabla
\cdot \j\rvert_\Gamma=   0\end{aligned}
\ee
by \eqref{fullBCE}, \eqref{fullBCH}.
Since $\hbE$
is normal to the boundary by \eqref{fullBCE}, applying Stokes's
theorem on an arbitrary small patch of the surface $\Gamma_0 \subset \Gamma$
shows that $\int_{\Gamma_0}(\nabla \times \hbE) \cdot \bn \, dS$
vanishes; thus $\nabla \times \hbE$ is
tangential.  Consequently,
\be
\begin{aligned}
  \bn \cdot \bG\rvert_\Gamma &=
  \bn \cdot( \nabla \times \hat \bE)\rvert_\Gamma  - i\omega \bn \cdot \hbH\rvert_\Gamma +\bn
  \cdot \m\rvert_\Gamma  =0.
\end{aligned}
\ee
Finally,
\be\begin{aligned}
\bn \times (\nabla \times \bG)\rvert_\Gamma  &= 
   \bn \times (\nabla \times ( \nabla \times \hbE) )\rvert_\Gamma - i\omega \bn
   \times(\nabla \times \hbH)\rvert_\Gamma +\bn \times (\nabla \times\m)\rvert_\Gamma \\
  &= \bn \times (\nabla (\nabla \cdot \hbE) )\rvert_\Gamma -
   \bn \times \Lap \hbE \rvert_\Gamma
   - i\omega \bn\times \j
\rvert_\Gamma +\bn \times (\nabla \times\m)\rvert_\Gamma \\
  &= \bn \times (\nabla (\nabla \cdot \hbE) )\rvert_\Gamma +\omega^2
\bn \times \hbE \rvert_\Gamma\\ &\quad+\bn \times (-\nabla \times \m+i\omega \j-(i\omega)^{-1}
\nabla (\nabla \cdot \j))\rvert_\Gamma\\ &\quad
   - i\omega \bn\times \j
   \rvert_\Gamma +\bn \times (\nabla \times\m)\rvert_\Gamma\\
     &= \bn \times (\nabla (\nabla \cdot \hbE)) -\bn \times (i\omega)^{-1}
\nabla (\nabla \cdot \j)\rvert_\Gamma,
\end{aligned}
\ee
where we have used the equation \eqref{helmholtz-system} for $\hbE$ as
well as the boundary conditions.  By
\eqref{fullBCE}, $\nabla\cdot
\hbE-(i\omega)^{-1} \nabla \cdot \j$ vanishes on $\Gamma$, hence has a
gradient that is normal to $\Gamma$, which establishes that this last
expression vanishes.

We have now established that $\bF$ and $\bG$ both satisfy the
homogeneous Helmholtz equation with homogeneous boundary conditions.
We claim that they also satisfy the Sommerfeld radiation condition.
Recall first that the radiation condition in its usual differential
form 
\be\label{Sommerfeld2}
(\pa_r-i\omega)\hbE=o(r^{-1})
\ee
is, for solutions of the Helmholtz equation with compactly supported inhomogeneity, equivalent to the
stronger condition that for $r$ sufficiently large there is a complete
asymptotic expansion, or equivalently,
$$
\hbE = r^{-1  } e^{i\omega r}{\mathbf a}(r^{-1},\theta),\ {\mathbf a} \in
\mathcal{C}^\infty([0,\infty) \times S^2;\R^3)
$$
(and likewise for $\hbH$).
As $\pa_r$ is a differential operator with coefficients that are
Kohn--Nirenberg symbols of order $0,$ $[\pa_r, \curl]$ is (away from
the origin) a first-order differential operator with coefficients that
are $O(r^{-1})$.  Thus since $\hbE$ and $\hbH$ satisfy
\eqref{Sommerfeld2}, so do $\bF$ and $\bG$.

Finally, then, $\bF$ and $\bG$  are outgoing
(in the sense of \eqref{Sommerfeld}) solutions to the homogeneous
Helmholtz equation with homogeneous boundary conditions. By
Appendix~\ref{s:black_box}, the black box scattering setup of \cite[Chapter
4]{dyatlov2019mathematical} applies here, and in particular the unique
continuation result of Theorem 4.17 then shows that $\bF$ and $\bG$
vanish outside a compact set.  Unique continuation for solutions of
elliptic equations shows that they vanish identically, and hence
$\hbE$ and $\hbH$ satisfy Maxwell's equations as desired, with the
boundary condition in \eqref{inhomog} being among the ones prescribed
for the Helmholtz system in $H^1$.

Finally, we verify that the fields satisfy the Silver--M\"uller condition.
This follows by \cite[Theorem
6.8]{CoKr:19}, as the field components satisfy the Sommerfeld
radiation condition.

\end{proof}

\subsection{Reduction to homogeneous boundary conditions}\label{section:extension}
The problem of solving the Helmholtz system \eqref{helmholtz-system} with boundary
conditions \eqref{inhomog-BC} decouples into systems of equations for
$\hbE$ and $\hbH$.  We can solve the former by reducing to the case of
a homogeneous boundary condition if we subtract vector fields
satisfying the correct inhomogeneous boundary conditions and solve
away the resulting interior error term with a homogeneous boundary
condition.  

\begin{lemma}
\label{lemma:extension}
Given $h=\abs{\omega}^{-1}>0$ and 
\be
g_E\in H^{1/2}(\Gamma),\ \bw_E \in H^{3/2}(\Gamma; T\Gamma),\
  g_H\in H^{3/2}(\Gamma),\ \bw_H \in H^{1/2}(\Gamma; T\Gamma),
\ee
there exist ($h$-dependent) $\hbe, \hbh \in H_c^2(\overline{\Omega})$ with
\be\label{ebc}
\begin{aligned}\bn \times \hbe |_{\Gamma} &= \bw_E,\\ \nabla \cdot \hbe
  \rvert_{\Gamma}&=g_E,
\end{aligned}\ee
\be\label{hbc}
\begin{aligned}
\bn \cdot \hbh\rvert_{\Gamma}&=g_H,\\ \bn
\times (\nabla \times \hbh)\rvert_{\Gamma}&=  \bw_H,
\end{aligned}\ee
which moreover enjoy the estimates
\be\label{ext1}
\norm{\hbe}_{H^2_h(\Omega)} \le C\left(h^{3/2}\norm{g_E}_{H^{1/2}_h(\Gamma)} + h^{1/2}\norm{\bw_E}_{H^{3/2}_h(\Gamma)}\right),
\ee
\be\label{ext2}
\norm{\hbh}_{H^2_h(\Omega)} \le C\left(h^{1/2}\norm{g_H}_{H^{3/2}_h(\Gamma)} + h^{3/2}\norm{\bw_H}_{H^{1/2}_h(\Gamma)}\right),
\ee
where $C$ does not depend on $h$. Finally, the $\hbe$, $\hbh$ can be chosen in a continuous manner, in that if $\{g_E^{(j)}\}$, $\{\bw_E^{(j)}\}$, $\{g_H^{(j)}\}$, and $\{\bw_H^{(j)}\}$ are sequences in $H^{1/2}$, $H^{3/2}$, $H^{3/2}$, and $H^{1/2}$, respectively, which converge to $g_E$, $\bw_E$, $g_H$, and $\bw_H$ in their respective spaces, and $\{h^{(j)}\}$ is a sequence in $(0,\infty)$ converging to $h>0$, then the corresponding sequences $\{\hbe^{(j)}\}$ and $\{\hbh^{(j)}\}$ converge to $\hbe$ and $\hbh$ in $H^2$.
\end{lemma}
To prove this, we need one fact from vector calculus:
\begin{lemma}
\label{lem:curl-boundary}
Suppose $\bbeta$ is a vector field with coefficients in $H^2(\Omega)$ such that $\bbeta|_\Gamma = \mathbf{0}$ and $\bn\cdot\partial_{\bn}\bbeta|_\Gamma=0$. Then $\bn\times(\nabla\times\bbeta)|_\Gamma = -\partial_{\bn}\bbeta|_\Gamma$.
\end{lemma}
\begin{proof}
  Let $\rho$ denote the distance to $\Gamma$, hence $\nabla \rho\rvert_\Gamma=-\bn$.  The conditions on
$\bbeta$ imply, by Taylor's theorem, that $\bbeta=\rho \bT$ for some vector field $\bT$
tangent to $\Gamma$.  
Since $\nabla\times\bbeta = (\nabla\rho)\times\bT + \rho(\nabla\times\bT)$, with $\nabla\rho\rvert_\Gamma=-\bn$ and $\rho\rvert_\Gamma=0$, it follows that
$$
\bn \times (\nabla \times \bbeta)\rvert_{\Gamma} = -\bn \times (\bn
\times \bT)\rvert_\Gamma  =\bT\rvert_{\Gamma},
$$
since $\bn \perp \bT$. Since
$\bT\rvert_\Gamma=-\pa_{\bn}\bbeta\rvert_{\Gamma}$, the result follows.
\end{proof}

\begin{proof}[Proof of Lemma \ref{lemma:extension}]
By Proposition \ref{prop:right-inverse-h} (see Appendix) applied to the components of $\bw_E$, we can extend $\bw_E$ to a vector field in $H^2(\Omega)$ (if needed, supported in a fixed neighborhood of $\Gamma$); we can do so with $\|\bw_E\|_{H^2_h(\Omega)}\le Ch^{1/2}\|\bw_E\|_{H^{3/2}_h(\Gamma)}$. Let $\balpha_E = -\bn\times\bw_E$, so that $\bn\times\balpha_E|_\Gamma = \bw_E$; note then that (up to changing $C$) we have $\|\balpha_E\|_{H^2_h(\Omega)}\le Ch^{1/2}\|\bw_E\|_{H^{3/2}_h(\Gamma)}$ as well. Then set $g'=(g_E-\nabla\cdot\balpha_E)|_{\Gamma}$. Note that $g'\in H^{1/2}(\Gamma)$, with
\be
\begin{aligned}
\|g'\|_{H^{1/2}_h(\Gamma)}&\le \|g_E\|_{H^{1/2}_h(\Gamma)} + \|(\nabla\cdot\balpha_E)|_{\Gamma}\|_{H_h^{1/2}(\Gamma)} \\
&\le \|g_E\|_{H^{1/2}_h(\Gamma)} + Ch^{-1/2}\|(\nabla\cdot\balpha_E)\|_{H^1_h(\Omega)} \\
&\le \|g_E\|_{H^{1/2}_h(\Gamma)} + Ch^{-3/2}\|\balpha_E\|_{H^2_h(\Omega)} \\
&\le\|g_E\|_{H^{1/2}_h(\Gamma)} + Ch^{-1}\norm{\bw_E}_{H^{3/2}_h(\Gamma)}.
\end{aligned}
\ee The third line follows noting that
$\nabla\cdot\in h^{-1}\text{Diff}_h^1$. We now construct
$\bbeta_E\in H^2(\Omega)$, vanishing on $\Gamma$, such that
$\nabla\cdot\bbeta_E|_\Gamma = g'$. 
To do so, we
set $\bbeta_E = f\bn$, in which case 
$\nabla\cdot\bbeta_E = (\nabla f)\cdot\bn + f\nabla\cdot\bn$. Hence,
requiring $f|_\Gamma = 0$ yields
$\nabla\cdot\bbeta_E|_\Gamma = (\nabla f\cdot\bn)|_\Gamma =
\partial_{\bn}f|_{\Gamma}$. Thus we look for $f$ satisfying \be
f|_\Gamma = 0, \quad\partial_{\bn}f|_{\Gamma} = g'.  \ee By
Proposition \ref{prop:right-inverse-h}, this is achievable, with
$f\in H^2(\Omega)$, satisfying \be \|f\|_{H^2_h(\Omega)} \le
Ch^{3/2}\|g'\|_{H^{1/2}_h(\Gamma)} \le
C(h^{3/2}\|g_E\|_{H^{1/2}_h(\Gamma)} +
h^{1/2}\|\bw_E\|_{H_h^{3/2}(\Gamma)}).  \ee Hence, there exists
$\bbeta_E\in H^2(\Omega)$ vanishing on $\Gamma$ with \be \|\bbeta_E\|_{H^2_h(\Omega)} \le
C(h^{3/2}\|g_E\|_{H^{1/2}_h(\Gamma)} +
h^{1/2}\|\bw_E\|_{H_h^{3/2}(\Gamma)}), \ee such that
$\nabla\cdot\bbeta_E|_\Gamma = g'$.  Then, $\hbe = \balpha_E+\bbeta_E$
satisfies $\bn\times\hbe|_\Gamma = \bn\times\balpha_E|_\Gamma = \bw_E$
since $\bbeta_E$ vanishes on $\Gamma$, while
$\nabla\cdot\hbe|_\Gamma =
\nabla\cdot\balpha_E|_\Gamma+\nabla\cdot\bbeta_E|_\Gamma =
\nabla\cdot\balpha_E|_\Gamma+g' = g_E|_\Gamma$ by
construction. Finally, we estimate \be
\begin{aligned}
\|\hbe\|_{H^2_h(\Omega)} &\le \|\balpha_E\|_{H^2_h(\Omega)} + \|\bbeta_E\|_{H^2_h(\Omega)} \\
&\le Ch^{1/2}\|\bw_E\|_{H^{3/2}_h(\Gamma)} + \left(C(h^{3/2}\|g_E\|_{H^{1/2}_h(\Gamma)} + h^{1/2}\|\bw_E\|_{H_h^{3/2}(\Gamma)})\right) \\
&\le C'(h^{3/2}\|g_E\|_{H^{1/2}_h(\Gamma)} + h^{1/2}\|\bw_E\|_{H_h^{3/2}(\Gamma)}).
\end{aligned}
\ee Similarly, for $\hbh$, we construct $\balpha_H\in H^2(\Omega)$
with $\bn\cdot\balpha_H = g_H$. We again do this by setting
$\balpha_H = f\bn$, in which case we need $f|_{\Gamma} = g_H$. By
Proposition \ref{prop:right-inverse-h}, this is achievable, with
$\|f\|_{H^2_h(\Omega)} \le Ch^{1/2}\|g_H\|_{H^{3/2}_h(\Gamma)}$. Thus
we obtain $\balpha_H$, satisfying
$\|\balpha_H\|_{H^2_h(\Omega)}\le
Ch^{1/2}\|g_H\|_{H^{3/2}_h(\Gamma)}$.  Then set
$\bw' = \bw_H - \bn\times(\nabla\times\balpha_H)|_\Gamma\in
H^{1/2}(\Gamma;T\Gamma)$. Note that \be
\begin{aligned}
\|\bw'\|_{H^{1/2}_h(\Gamma)} &\le \|\bw_H\|_{H^{1/2}_h(\Gamma)} + \|(\nabla\times\balpha_H)|_\Gamma\|_{H^{1/2}_h(\Gamma)} \\
&\le \|\bw_H\|_{H^{1/2}_h(\Gamma)} + Ch^{-1/2}\|\nabla\times\balpha_H\|_{H^1_h(\Omega)} \\
&\le \|\bw_H\|_{H^{1/2}_h(\Gamma)} + Ch^{-3/2}\|\balpha_H\|_{H^2_h(\Omega)} \\
&\le \|\bw_H\|_{H^{1/2}_h(\Gamma)} + Ch^{-1}\|g_H\|_{H^{3/2}_h(\Gamma)}.
\end{aligned}
\ee
We now construct $\bbeta_H\in H^2(\Omega)$ vanishing on $\Gamma$ with $\bn\times(\nabla\times\bbeta_H)|_\Gamma = \bw'$. Indeed, just take $\bbeta_H$ to satisfy $\bbeta_H|_\Gamma={\mathbf 0}$ and $\partial_{\bn}\bbeta_H|_\Gamma = -\bw'$ by applying Proposition \ref{prop:right-inverse-h} to each component; doing so also gives
\be
\|\bbeta_H\|_{H^2_h(\Omega)}\le Ch^{3/2}\|\bw'\|_{H^{1/2}_h(\Gamma)}\le C\left(h^{3/2}\|\bw_H\|_{H^{1/2}_h(\Gamma)}+h^{1/2}\|g_H\|_{H^{3/2}_h(\Gamma)}\right).
\ee
Then, since $\bw'$ is tangent to $\Gamma$, we can apply Lemma \ref{lem:curl-boundary} to show that $\bn\times(\nabla\times\bbeta_H)|_{\Gamma} = \bw'$, as desired. Setting $\hbh = \balpha_H + \bbeta_H$, we see as before that $\hbh$ has the desired boundary conditions; moreover
\be
\|\hbh\|_{H^2_h(\Omega)} \le \|\balpha_H\|_{H^2_h(\Omega)} + \|\bbeta_H\|_{H^2_h(\Omega)} \le C\left(h^{3/2}\|\bw_H\|_{H^{1/2}_h(\Gamma)}+h^{1/2}\|g_H\|_{H^{3/2}_h(\Gamma)}\right).
\ee
Finally, the continuity of the constructed $\hbe$ and $\hbh$, with respect to the various parameters, follows from the continuity of the constructions in Proposition \ref{prop:right-inverse-h}.
\end{proof}

Using this local solution, we can now reduce the problem of solving
\eqref{helmholtz-system} with boundary conditions \eqref{fullBCE} and
\eqref{fullBCH} to a problem of the same form with \emph{homogeneous}
boundary conditions.

To start, given $\j \in H^2(\Omega)$ supported in $B(0,R)$, let
$g_E\in H^{1/2}$ be given by $g_E=(i\omega)^{-1} \nabla \cdot \j\rvert_\Gamma$. 
Let us obtain $\hbe$ as in Lemma~\ref{lemma:extension}, with $\bw_E={\mathbf 0}$. 
By Lemma \ref{lemma:extension} and Proposition \ref{prop:dir-h} (applied with $h = \abs{\omega}^{-1}$), we can do so with
\be\label{hbeest}
\begin{aligned}
\norm{\hbe}_{H^2_h(\Omega)} &\lesssim \abs{\omega}^{-3/2}\norm{(i\omega)^{-1}\nabla\cdot\j}_{H^{1/2}_h(\Gamma)} \\
&\lesssim \abs{\omega}^{-3/2}\cdot\abs{\omega}^{1/2}\norm{\abs{\omega}^{-1}\nabla\cdot\j}_{H^1_h(\Omega)}\lesssim \abs{\omega}^{-1}\norm{\j}_{H^2_h(\Omega)} .
\end{aligned}
\ee
Likewise, choosing an extension $\hbh$ in the same manner yields
\be\label{hbhest}
\begin{aligned}
\norm{\hbh}_{H^2_h(\Omega)} &\lesssim \abs{\omega}^{-1/2} \norm{(i\omega)^{-1}\m}_{H^{3/2}_h(\Gamma)} + \abs{\omega}^{-3/2}\norm{\j}_{H^{1/2}_h(\Gamma)} \\
& \lesssim \abs{\omega}^{-1/2}\cdot\abs{\omega}^{1/2}\norm{\abs{\omega}^{-1}\m}_{H^2_h(\Omega)} + \abs{\omega}^{-3/2}\cdot\abs{\omega}^{1/2}\norm{\j}_{H^1_h(\Omega)} \\
&= \abs{\omega}^{-1}(\norm{\m}_{H^2_h(\Omega)}+\norm{\j}_{H^1_h(\Omega)}).
\end{aligned}
\ee

Let $\psi$ be
a cutoff function equal to $1$ near $\Gamma$ and supported in $B(0,
R)$. 
We can obtain a solution to the system given by the second equation in
\eqref{helmholtz-system} and \eqref{fullBCE} in the form
$\hbE=\psi\hbe+\br$ if $\br$ solves
\be\label{foo.7.14}
(-\Lap-\omega^2)\br = \j'+\psi (\Lap+\omega^2) \hbe+[\Lap,\psi]\hbe,
\ee
\emph{with homogeneous boundary conditions}.
Noting that $\psi(\Lap+\omega^2)+[\Lap,\psi]\in h^{-2}\text{Diff}_h^2(\Omega)$, it follows that
\be
\norm{\psi(\Lap+\omega^2)\hbe + [\Lap,\psi]\hbe}_{L^2}\lesssim \abs{\omega}^2\norm{\hbe}_{H^2_h(\Omega)} \lesssim \abs{\omega}\|\j\|_{H^2_h(\Omega)}.
\ee
Finally, Lemma~\ref{lemma:jmestimates}
  yields
  \be
\norm{\j'}_{L^2} \leq  \abs{\omega} \norm{\j}_{H^2_h}+\abs{\omega} \norm{\m}_{H^1_h},
\ee
Hence in the general case of surface currents, we are faced with
estimating the outgoing solution to
\be
(-\Lap-\omega^2) \br=\j'',
\ee
where $\j'' = \j'+\psi (\Lap+\omega^2) \hbe+[\Lap,\psi]\hbe$,
with \emph{homogeneous} boundary conditions
\be\label{BCr}
\begin{aligned}\bn \times \br |_\Gamma &= {\mathbf 0},\\ \nabla \cdot \br
  \rvert_{\Gamma}&=0
\end{aligned}\ee
and with
\be\label{jdoubleprime}
\norm{\j''}_{L^2} \lesssim \abs{\omega} \norm{\j}_{H^2_h}+\abs{\omega}
\norm{\m}_{H^1_h}.
\ee

Now we turn to $\hbH$, which we have chosen to write as $\psi\hbh+\bs$ with
$\hbh$ given by Lemma~\ref{lemma:extension}, with
$g_H=(i\omega)^{-1} \bn \cdot \m\rvert_{\Gamma}$ and $\bw_H=\bn\times
\j\rvert_{\Gamma}$.
Thus we seek
the outgoing solution of 
$$
(-\Lap-\omega^2)\bs = \m'+\psi (\Lap+\omega^2) \hbh+[\Lap,\psi]\hbh.
$$
We similarly estimate
\be
\norm{\psi (\Lap+\omega^2) \hbh+[\Lap,\psi]\hbh}_{L^2} \lesssim \abs{\omega}^2\norm{\hbh}_{H^2_h(\Omega)} \lesssim \abs{\omega}(\norm{\m}_{H^2_h(\Omega)}+\norm{\j}_{H^1_h(\Omega)}).
\ee
Combining this with Lemma~\ref{lemma:jmestimates} we find that we must
obtain $\bs$ solving
\be
(-\Lap-\omega^2) \bs=\m'',
\ee
where $\m'' = \m'+\psi (\Lap+\omega^2) \hbh+[\Lap,\psi]\hbh$,
with \emph{homogeneous} boundary conditions
\be\label{BCs}
\begin{aligned}
\bn \cdot \bs\rvert_{\Gamma}&=0,\\ \bn \times (\nabla \times \bs)\rvert_{\Gamma}&= {\mathbf 0}
\end{aligned}\ee
and with
\be\label{mdoubleprime}
\norm{\m''}_{L^2} \lesssim \abs{\omega}  \norm{\m}_{H^2_h}+ \abs{\omega} \norm{\j}_{H^1_h}.
\ee

This, then, will be the input to the estimate for the resolvent with
homogeneous boundary conditions that we obtain from the Vainberg
parametrix construction.

\section{Vainberg parametrix}

The goal of this section is to reduce our problem to the usual non-trapping black box setting for a principally scalar operator.
Once we have established that our operator is a non-trapping black box
Hamiltonian, the proof presented in \cite{dyatlov2019mathematical}
follows almost verbatim, and gives the following result.

Throughout this section, we assume that the generalized bicharacteristic flow in $\Omega$
is non-trapping, as in Theorem~\ref{thm:non-trapping-maxwell}.

\begin{theorem}\label{theorem:vainberg}
For $\Im \omega>0$, let $R_\Lap(\omega)$ denote the solution operator to the second order
principally scalar vector-valued system
\be
\label{eq:helmholtz-vec-eq}
(-\Lap-\omega^2)\bv=\bf,
\ee
subject to a boundary condition that is either of
\be\label{tdbc2}
\begin{cases} \bv \times \bn |_\Gamma = {\mathbf 0}\\
\nabla \cdot \bv|_\Gamma =0\\ (\text{``relative B.C.''})\end{cases}
   \hspace{1cm} \mathrm{ or } \hspace{1cm}\begin{cases} \bv \cdot \bn|_\Gamma = 0\\ \bn \times
      (\nabla \times \bv)|_\Gamma={\mathbf 0}\\ (\text{``absolute B.C.''}).\end{cases}
\ee
{Let $\chi\in \mathcal C_c^\infty(\mathbb R^3)$ be a fixed cutoff. Then for every $A>0$ there exists $R>0$ such that $\chi
R_\Lap(\omega)\chi$ has an analytic continuation from
$\Im \omega>0$ to}
\be
\label{eq:logregion}
\big\{\Im \omega >-A \log \abs{\omega},\ \abs{\omega}>R \big\}
\ee
  and for some $C,T>0$ depending on $A, R$, enjoys the estimates
  \be\label{vainbergestimates}
  \begin{aligned}
\norm{ \chi R_\Lap(\omega)\chi}_{L^2 \to L^2} &\le C
\abs{\omega}^{-1}e^{T(\Im\omega)_-},\\
\norm{ \chi R_\Lap(\omega)\chi}_{L^2 \to H^1} &\le C
e^{T(\Im\omega)_-}.
\end{aligned}
\ee
\end{theorem}

Note that we have slightly abused notation by omitting the boundary
condition from the notation $R_\Delta(\omega)$, but of course the
resolvent depends on the choice.

Here the solution is automatically locally in the domain of the black-box
Hamiltonian for each $\omega$, hence the boundary conditions are
satisfied in the strong sense.

Under these assumptions, we can also obtain a (semiclassical) $H^2$ estimate on the resolvent; see Corollary \ref{cor:vainberg-h2} at the end of this section.

The proof of \Cref{theorem:vainberg} requires proving $-\Lap$ with either relative or absolute boundary conditions is a non-trapping black box Hamiltonian in the sense of \cite[Chapter 4]{dyatlov2019mathematical}.
For the convenience of the reader, we prove this in Appendix \ref{s:black_box}. 
We summarize the result in the following lemma:

\begin{lemma}[Black box conditions]\label{lem:black_box}
For $\#\in \{\mathrm{rel},\mathrm{abs}\}$, let $P_\# \coloneq -\Lap$ be the vector Laplacian with domain
\begin{align}
  \mathcal{D}_{\mathrm{rel}} &\coloneq \{ \bu \in H^2(\Omega;\CC^3) : \bn \times \bu|_\Gamma = 0,\ \nabla \cdot \bu|_\Gamma = 0\},\\
  \mathcal{D}_{\mathrm{abs}} &\coloneq \{ \bu \in H^2(\Omega;\CC^3) : \bn \cdot \bu|_\Gamma = 0,\ \bn \times (\nabla \times \bu)|_\Gamma = 0\}.
\end{align}
Then, for $\Rscat >0$ such that $\Gamma \subset B(0,\Rscat)$, the following properties hold:
\begin{enumerate}
  \item $P_\#$ is an unbounded, self-adjoint, and non-negative operator on $L^2(\Omega;\CC^3)$ with domain $\mathcal D_\#$;
  \item $1_{B(0,\Rscat)}(P_\# + i)^{-1}$ is compact;
  \item If $\bu \in \mathcal{D}_\#$, then 
  \begin{align}
    \bu |_{\RR^3 \setminus B(0,\Rscat)} &\in H^2(\RR^3 \setminus B(0,\Rscat);\CC^3),\\
    (P_\# \bu ) |_{\RR^3 \setminus B(0,\Rscat)}& = -\Lap \bu |_{\RR^3 \setminus B(0,\Rscat)};
  \end{align}
  \item If $\bv \in H^2(\RR^3; \CC^3)$ and $\bv|_{B(0,\Rscat + \epsilon)} \equiv 0$ for some $\epsilon>0$, then $\bv|_{\Omega} \in \mathcal{D}_\#$.
\end{enumerate}
\end{lemma}

Because $P_\#$ is self-adjoint, the spectral theorem allows us to define
\begin{align}
   U_\# (t) \coloneq \frac{\sin t \sqrt {P_\#} }{\sqrt {P_\#} }. \label{eq:779}
\end{align}
By the spectral theorem, for $\bf\in\mathcal H\coloneqq L^2(\Omega;\CC^3)$ the function $\bv(t)\coloneq U_\#(t)\bf$ solves the wave equation
\begin{equation}\label{eq:WE}\begin{aligned}
    (\p_t^2 + P_\#)\bv = {\mathbf 0},\qquad \bv(0)={\mathbf 0},\quad \p_t\bv(0) = \bf,
\end{aligned}\end{equation}
so $U_\#(t)$ is the (sine) wave propagator for $P_\#$. Writing
$\mathcal D^s_\#\coloneq\mathcal D((\Id+P_\#)^s)$ for the scale of
spaces associated with $P_\#$ (so that $\mathcal D^0_\#=\mathcal H$,
$\mathcal D^1_\#=\mathcal D_\#$, and $\mathcal D^{1/2}_\#$ is the form
domain $V_\#$ from the proof of Lemma~\ref{lem:vainlem1},  further
characterized in Corollary~\ref{cor:domainsquareroot}), we have
\begin{align}\label{eq:U-mapping}
    U_\#(t)&\in\mathcal L(\mathcal D^s_\#,\mathcal D^{s+1/2}_\#),
    &
    \partial_tU_\#(t)&\in\mathcal L(\mathcal D^s_\#,\mathcal D^s_\#),
\end{align}
where both operator families are strongly continuous in $t$; cf.\ \cite[(4.6.29)]{dyatlov2019mathematical}. Moreover, since $P_\#\ge 0$, the functional calculus gives the propagator bounds
\begin{align}\label{eq:propagatorbounds}
    \norm{U_\#(t)}_{\mathcal H\to\mathcal H}\le \abs{t},\qquad
    \norm{\p_tU_\#(t)}_{\mathcal H\to\mathcal H}\le 1,\qquad
    \norm{\sqrt {P_\#}\,U_\#(t)}_{\mathcal H\to\mathcal H}\le 1 .
\end{align}

\begin{theorem}[Non-trapping Maxwell]\label{thm:non-trapping-maxwell}
Let $P_\#$ be the self-adjoint realization of $-\Lap$ with either relative or absolute boundary conditions on $L^2 (\Omega ; \CC^3)$  (as in \Cref{lem:black_box}) and let $U_\#(t)$ be the associated (sine) wave propagator defined in \eqref{eq:779}.
Assume that the generalized bicharacteristic flow of the scalar wave equation is non-trapping (\cite{MelroseSjostrand1978,MelroseSjostrand1982}, see also \cite[Section 24.3]{Ho:07}). Let $\chi_1, \chi_2 \in \mathcal{C}^\infty _c (\RR^3)$ be constant near $\Gamma$.
Then there exists a $T>0$ such that for every $N \in \NN$, 
\begin{align}
  \chi _1 U_\#(t)\chi _2 \in \mathcal{C}^\infty ((T,\infty) ; \mathcal{L} (\mathcal{H}, \mathcal D(P_\#^N))) .
\end{align}
\end{theorem}

\begin{proof}
This follows from Yamamoto's work on the singularities of Maxwell's
equations \cite[Theorem 2.5]{yamamoto1988singularities}.  Indeed,
\cite[equations (2.3)--(2.4)]{yamamoto1988singularities} are exactly the
relative and absolute boundary conditions considered here, and
\cite[Theorem 2.5]{yamamoto1988singularities}, applied to the Schwartz
kernel of $U_\#(t)$, shows that its singularities propagate along the
same generalized bicharacteristics as for the scalar Dirichlet wave
equation.

Set
\begin{align}
  K_j=\supp\chi_j\cap\overline\Omega,\qquad j=1,2.
\end{align}
By nontrapping and compactness, there exists $T>0$ such that no
generalized bicharacteristic issuing over $K_2$ meets $K_1$ after time
$T$.  Consequently,
\begin{align}
  \operatorname{WF}_b\!\left(
    \chi_1(x)U_\#(t,x,y)\chi_2(y)
  \right)
  =\emptyset,\qquad t>T,
\end{align}
where $U_\#(t,x,y)$ is the Schwartz kernel of $U_\#(t)$ and
$\operatorname{WF}_b$ denotes the
b-wavefront set in the sense of \cite{MelroseSjostrand1978}.
Thus the cutoff kernel is smooth in $(t,x,y)$ for $t>T$ and compactly
supported in $(x,y)$ and so it defines a smooth family of bounded operators from
$\mathcal H$ into every b-Sobolev space, i.e., enjoys iterated
regularity under differentiation along vector fields tangent to
$\pa (\RR_t \times \Omega)$.  Note in particular that this entails regularity under
arbitrarily high powers of $\pa_t$, which by \eqref{eq:WE} yields
regularity under arbitrary powers of $P_\#$.

Finally, set $A(t) \coloneq \chi _1 U_\# (t) \chi_2$.
Since $P_\# = - \Lap $ componentwise, 
\begin{align}
  P_\# A(t) = -\chi_1 \partial_t^2 U_\# (t) \chi_2 + [P_\#,\chi_1] U_\#(t) \chi_2
\end{align}
where
\begin{align}
  [P_\#,\chi_1]
  =
  -2\nabla\chi_1\cdot\nabla-(\Lap\chi_1).
\end{align}
In general, for $N \in \NN$,
\begin{equation}\label{eq:856}\begin{aligned}
  P_\#^N A(t)
  ={}&
  (-1)^N\chi_1\partial_t^{2N}U_\#(t)\chi_2 \\
  &+
  \sum_{j=0}^{N-1}
  (-1)^jP_\#^{N-1-j}[P_\#,\chi_1]
  \partial_t^{2j}U_\#(t)\chi_2.
\end{aligned}
\end{equation}
By the preceding kernel argument, every term on the right-hand side of
\eqref{eq:856}  maps data in $\mathcal H$ to $\mathcal H$ when
restricted to any fixed $t>T$.  
The terms in the sum are supported away from $\Gamma$, since $\chi_1$ is constant near
$\Gamma$, and therefore satisfy the boundary conditions automatically.
Near $\Gamma$, the first term is a constant multiple of a time
derivative of $U_\#(t)$ and hence satisfies the corresponding
homogeneous boundary conditions.  The characterization of
$\mathcal D(P_\#)$ in \Cref{lem:vainlem1} therefore gives, by induction,
\begin{align}
  A(t)\in\mathcal L\big(\mathcal H,\mathcal D(P_\#^N)\big)
\end{align}
for every $N$.  The same argument after any number of time derivatives,
together with smoothness of the localized kernel, gives
\begin{align}
  A\in\mathcal \mathcal{C}^\infty\big(
    (T,\infty);
    \mathcal L(\mathcal H,\mathcal D(P_\#^N))
  \big).
\end{align}

\end{proof}

With \Cref{lem:black_box} and \Cref{thm:non-trapping-maxwell}, $P_\#$
satisfies the (vectorial) non-trapping black box conditions of
\cite[Chapter 4]{dyatlov2019mathematical}, and we now prove
\Cref{theorem:vainberg} by following the proof of \cite[Theorem
4.43]{dyatlov2019mathematical} almost verbatim.  This method of
obtaining resolvent estimates and resonance-free regions is originally
due to Vainberg
\cite{Va:73,Va:88}.

\begin{proof}[Proof of \Cref{theorem:vainberg}]
The proof in \cite[Theorem 4.43]{dyatlov2019mathematical} follows with almost no modification.
We therefore give only a sketch of the proof but highlight precisely which modifications are needed in this vectorial setting.

There is no distinction in the proof between the relative and absolute boundary conditions, so we drop the $\#$ subscript in $P$ and $U$ for the remainder of the proof.

The proof constructs the resolvent using the wave propagator $U(t)$, motivated by the formal identity $R_\Lap(\omega) \sim \int_0^\infty e^{it\omega}U(t)\dd t$.

This is done by first defining an approximate resolvent 
\begin{align}
    \mathcal R_0 (\omega ) = \int_0^{\infty} e^{it\omega} \zeta_a(t,x) U(t) \chi_a(x) \dd t\label{eq:927}
\end{align}
for well-chosen smooth functions $\zeta_a$ and $\chi_a$.
{Here $a > \Rscat$ is fixed with $\supp \chi \subset B(0,a)$, and $\chi_a \in \CcI(B(0,a);[0,1])$ satisfies $\chi_a \equiv 1$ on $\supp \chi$.}
The function $\zeta_a$ turns off only after singularities from within the black box have escaped.

It is then a straightforward computation to see that
\begin{align}
    (P -\omega ^2 ) \mathcal R_0 (\omega ) = \chi_a \id_3 + \int_0^\infty e^{it\omega }[\Box_0,\zeta_a] U(t)\chi_a \dd t \label{eq:934}
\end{align}
where $\Box_0 \coloneq -\Lap + \p_t^2$ and $\id_3$ is the $3\times 3$ identity matrix.
A complete modification of the proof presented in \cite{dyatlov2019mathematical} requires the inclusion of $\id_3$ in many places, but the nature of the proof does not need modification, as almost everything works component-wise.

The next step is to produce a better approximate resolvent by solving away the error produced in \eqref{eq:934}.
This is done by solving the inhomogeneous wave equation
\begin{align}
    \Box_0 W_a(t) = -(1-\chi_b) [\Box_0 ,\zeta_a ] U(t) \chi _a, \quad W_a(t) |_{t\le 0} = 0
\end{align}
for a certain cut-off function $\chi_b$.
{Here and below, $\chi_b , \chi_c \in \CcI (B(0,a);[0,1])$ denote
  cutoffs with $\chi_c \equiv 1$ near $B(0,\Rscat)$, $\chi_b \equiv 1$ on
  $\supp \chi_c$, and $\chi_a \equiv 1$ on $\supp \chi_b$ (the cutoff
  $\chi_c$ will be used below).}

Several properties must be proven, but everything follows
component-wise from the proof in \cite{dyatlov2019mathematical},
namely:
\begin{enumerate}
    \item $[\Box_0 ,\zeta_a ] U(t) \chi _a \in \mathcal
      C^\infty (\RR_t ; \mathcal L(\mathcal H,\mathcal{D}_{\#}^{1/2}))$. This follows from non-trapping of $U(t)$
      (\Cref{thm:non-trapping-maxwell}) along with the strong Huygens
      principle in $\RR^3$. 
    \item For every $g\in \mathcal H$
   \begin{align}
    &W_a(\cdot)g \in \mathcal C^\infty\big(\R_t;\,
      \mathcal{D}_\#^{1/2} \big),\\
    &\supp\big(W_a(t)g\big) \subset \set{(t,x) : |x| + T_a \le t \le |x| + C_a}. \label{eq:922}
\end{align}
The upper bound of the support is effectively the key step in the proof.
\end{enumerate}

{We then define the improved parametrix
\begin{align}
    \mathcal R_a^\# (\omega) \coloneq \mathcal R_0 (\omega) + \int_{-\infty}^{\infty} e^{it\omega} (1-\chi_c) W_a(t) \dd t .
\end{align}
A computation combining \eqref{eq:934} with the wave equation for $W_a$ then gives the factorized identity
\begin{align}
    (P - \omega^2)\, \mathcal R_a^\#(\omega) &= \chi_a \big( \id_3 + K_a (\omega) \big), \label{eq:vain-factorized} \\
    K_a(\omega) &\coloneq \int_0^\infty e^{it\omega} \Big( \chi_b [\Box_0 , \zeta_a] U(t) \chi_a + [\Lap , \chi_c] W_a (t) \Big) \dd t , \nonumber
\end{align}
where the factorization through $\chi_a$ holds because $\chi_b$ and $\nabla \chi_c$ are supported in $\set{\chi_a = 1}$.}

{By properties (1) and (2), both integrands in $K_a(\omega)$ are smooth in $t$ and, on the supports of $\chi_b$ and $\nabla \chi_c$, compactly supported in $t$, with values in $\mathcal L (\mathcal H , \mathcal H)$. Integrating by parts $N$ times in $t$ therefore yields 
\begin{align}\label{eq:vain-Ka}
    \norm{K_a (\omega)}_{\mathcal H \to \mathcal H} \le C_N \ang{\omega}^{-N} e^{T (\Im \omega)_-} , \qquad \omega \in \CC ,
\end{align}
for every $N$, with $T$ depending only on $a$. Given $A > 0$, on the region $\set{ \Im \omega > - A \log \abs{\omega} ,\ \abs{\omega} > R }$ we have $e^{T (\Im\omega)_-} \le \abs{\omega}^{TA}$, so taking $N > TA$ in \eqref{eq:vain-Ka} and $R = R(A)$ large enough gives $\norm{K_a(\omega)}_{\mathcal H \to \mathcal H} \le 1/2$ there. Hence $\id_3 + K_a(\omega)$ is invertible by Neumann series, with holomorphic inverse of norm at most $2$.}

Since $P \ge 0$, for $\Im \omega > 0$ the genuine resolvent $R_\Lap (\omega) = (P - \omega^2)^{-1}$ exists and is holomorphic; applying it to \eqref{eq:vain-factorized} and multiplying by $\chi$ on both sides (using $\chi \chi_a = \chi$) gives
\begin{align}\label{eq:vain-chiRchi}
    \chi R_\Lap (\omega) \chi = \chi \, \mathcal R_a^\# (\omega) \, \big( \id_3 + K_a (\omega) \big)^{-1} \chi .
\end{align}
The right-hand side is holomorphic on all of $\set{\Im \omega > -A \log \abs\omega ,\ \abs\omega > R}$: the last factor by the Neumann series, and $\chi \mathcal R_a^\# (\omega)$ because its defining integrands, localized to $\supp \chi$, are compactly supported in $t$, so that $\chi \mathcal R_a^\#(\omega)$ is in fact an entire family in $\mathcal L (\mathcal H, \mathcal H)$. Thus \eqref{eq:vain-chiRchi} provides the asserted analytic continuation of $\chi R_\Lap (\omega) \chi$.

By \eqref{eq:vain-chiRchi}, the estimates \eqref{vainbergestimates}
reduce to estimates on $\chi \mathcal R_a^\# (\omega)$, in which the
correction term ($\chi\int_\R \exp(it\omega)(1-\chi_c) W_a (t) \dd t$) is
$O (\ang{\omega}^{-\infty} e^{T (\Im \omega)_-})$ in $\mathcal
L(\mathcal H , H^1)$ by \eqref{eq:922} and Corollary~\ref{cor:domainsquareroot}. 

It thus remains to estimate $\mathcal R_0(\omega)$.
For the $L^2 \to L^2$ estimate, the propagator bounds \eqref{eq:propagatorbounds} together with one integration by parts in $t$ give
\begin{align}
    \norm{\chi \mathcal R_0 (\omega)}_{\mathcal H \to \mathcal H} \lesssim \ang{\omega}^{-1} e^{T (\Im \omega)_-} .
\end{align}
For the $L^2\to H^1$ estimate,
 we again employ Corollary~\ref{cor:domainsquareroot} to estimate the
 $H^1$ norm in terms of $\sqrt{P}$.  In particular,
for $\bf\in L^2 (\Omega ; \CC^3)$, we get
\begin{align}
    \norm{ U(t) \chi _a \bf }_{H^1 }^2 &\lesssim \norm{\sqrt P  U(t) \chi _a \bf }_{L^2}^2 + \norm{ U(t) \chi _a \bf}_{L^2}^2 \lesssim \langle t \rangle^2  \norm {\bf}_{\mathcal H}^2 ,
\end{align}
where in the second inequality we use the bounds on $U(t)$ and $\sqrt P U(t)$ from \eqref{eq:propagatorbounds}.
Consequently $\norm{U(t) \chi_a f}_{H^1} \lesssim \ang{t}
\norm{f}_{\mathcal H}.$ Since the integrand in
\eqref{eq:927} is supported in a compact interval in $t$, this
gives the second estimate in \eqref{vainbergestimates}.
\end{proof}

\Cref{theorem:vainberg} gives resolvent estimates only for sufficiently
large $|\omega|$.  Since the Corollary below is stated for every real
$|\omega|\geq1$, it remains to control a compact frequency band
$1\leq|\omega|\leq R$.  We do this by ruling out nonzero real outgoing
resonances and using standard black-box meromorphic continuation.

\begin{lemma}[Compact interval of real frequencies]
\label{lem:compact-real-frequencies}
Let $\chi\in\mathcal C_c^\infty(\RR^3)$ and let $R>1$.  For either
choice of $\#\in\{\mathrm{rel},\mathrm{abs}\}$, the outgoing cutoff
resolvent has no poles on $\{\lambda\in\RR:1\leq|\lambda|\leq R\}.$

Moreover, there exists $C_R>0$ such that
\begin{align}
  \|\chi R_\Lap(\lambda)\chi\|_{L^2\to L^2}
  &\leq C_R|\lambda|^{-1},\\
  \|\chi R_\Lap(\lambda)\chi\|_{L^2\to H^1}
  &\leq C_R
\end{align}
for $1\leq|\lambda|\leq R$, where $R_\Lap(\lambda)$ denotes the
outgoing boundary value of the resolvent.
\end{lemma}

\begin{proof}
Suppose that $\lambda\in\RR\setminus\{0\}$ is a real pole of the
continued cutoff resolvent.  Then there exists a nonzero outgoing
resonant state $\bu\in H^2_{\mathrm{loc}}(\overline\Omega;\CC^3)$
satisfying $  (P_\#-\lambda^2)\bu={\mathbf 0}$ and the corresponding homogeneous boundary conditions.

Choose $\Rscat$ sufficiently large such that $\Gamma\subset B(0,\Rscat)$ and set
$\Omega_\rho=\Omega\cap B(0,\rho)$ for $\rho>\Rscat$.  Applying Green's first identity (\Cref{lemma:Green}) to $\bu$ on $\Omega_\rho$ gives
\begin{equation}
  \label{eq:1019}
  \begin{split}
      &\int_{\Omega_\rho}
  \left(
    |\nabla\times\bu|^2
    +
    |\nabla\cdot\bu|^2
    -
    \lambda^2|\bu|^2
  \right)\dd x \\
  &\qquad =
  \int_{\partial\Omega_\rho}
  \bn\cdot
  \left(
    \overline{\bu}\times(\nabla\times\bu)
    +
    \overline{\bu}\,\nabla\cdot\bu
  \right)\dd S.
  \end{split}
\end{equation}

The contribution from $\Gamma$ vanishes for both boundary conditions.
Indeed, for the relative condition this follows from
\begin{align}
  \bn\times\bu={\mathbf 0},
  \qquad
  \nabla\cdot\bu=0,
\end{align}
while for the absolute condition it follows from
\begin{align}
  \bn\cdot\bu=0,
  \qquad
  \bn\times(\nabla\times\bu)={\mathbf 0}.
\end{align}
Since the left-hand side of \eqref{eq:1019} is real, it follows that
\begin{align}\label{eq:flux_integral}
  \operatorname{Im}
  \int_{\partial B(0,\rho)}
  \widehat{\bx}\cdot
  \left(
    \overline{\bu}\times(\nabla\times\bu)
    +
    \overline{\bu}\,\nabla\cdot\bu
  \right)\dd S
  =0
\end{align}
where $r=|\bx|$ and $\widehat{\bx}=\bx/|\bx|$.

For $\lambda>0$, the standard far-field expansion for radiating
solutions of the scalar Helmholtz equation
\cite[Theorem 2.5]{CoKr:19}, applied componentwise, gives
$\bu_\infty\in\mathcal C^\infty(\mathbb S^2;\CC^3)$ such that
\begin{align}\label{eq:far_field_ex}
  \bu(r,\theta)
  =
  \frac{e^{i\lambda r}}{r}\bu_\infty(\theta)
  +
  O(r^{-2}).
\end{align}
The case $\lambda<0$ follows by applying the same result to
$\overline{\bu}$.  The representation formula underlying this expansion
may be differentiated, and hence
\begin{align}
  \nabla\times\bu
  &=
  i\lambda\,\widehat{\bx}\times\bu+O(r^{-2}),\\
  \nabla\cdot\bu
  &=
  i\lambda\,\widehat{\bx}\cdot\bu+O(r^{-2}).
\end{align}

Substituting these expansions into the integrand of
\eqref{eq:flux_integral} gives
\begin{align}
  i\lambda\,\widehat{\bx}\cdot
  \left(
    \overline{\bu}\times(\widehat{\bx}\times\bu)
    +
    \overline{\bu}\,(\widehat{\bx}\cdot\bu)
  \right)
  +
  O(\rho^{-3}).
\end{align}
The vector triple-product identity gives
\begin{align}
  \widehat{\bx}\cdot
  \left(
    \overline{\bu}\times(\widehat{\bx}\times\bu)
  \right)
  =
  |\bu|^2-|\widehat{\bx}\cdot\bu|^2,
\end{align}
while
\begin{align}
  \widehat{\bx}\cdot
  \left(
    \overline{\bu}\,(\widehat{\bx}\cdot\bu)
  \right)
  =
  |\widehat{\bx}\cdot\bu|^2.
\end{align}
Consequently, the integrand in \eqref{eq:flux_integral} is
\begin{align}
  i\lambda|\bu|^2+O(\rho^{-3}).
\end{align}
Taking imaginary parts and using
$|\partial B(0,\rho)|=O(\rho^2)$, we obtain
\begin{align}\label{eq:1126}
  0
  =
  \lambda
  \int_{\partial B(0,\rho)}
  |\bu|^2\dd S
  +
  O(\rho^{-1}).
\end{align}
On the other hand, the far-field expansion \eqref{eq:far_field_ex} gives
\begin{align}\label{eq:1136}
  |\bu(\rho,\theta)|^2
  =
  \rho^{-2}|\bu_\infty(\theta)|^2
  +
  O(\rho^{-3}),
\end{align}
so that
\begin{align}
  \int_{\partial B(0,\rho)}
  |\bu|^2\dd S
  =
  \int_{\mathbb S^2}
  |\bu_\infty(\theta)|^2\dd\theta
  +
  O(\rho^{-1}).
\end{align}
Letting $\rho\to\infty$ therefore yields (by \eqref{eq:1126} and \eqref{eq:1136})
\begin{align}
  \lambda
  \int_{\mathbb S^2}
  |\bu_\infty(\theta)|^2\dd\theta
  =
  0.
\end{align}

Since $\lambda\neq0$, $\bu_\infty$ must identically vanish.
Rellich's lemma \cite[Lemma 2.11]{CoKr:19}, applied componentwise, shows that $\bu$
vanishes outside a sufficiently large ball.  Unique continuation then
gives $\bu={\mathbf 0}$ throughout $\Omega$.  This
contradicts the choice of $\bu$, and hence the cutoff resolvent has no
nonzero real poles.

Standard black-box meromorphic continuation
\cite[Chapter 4]{dyatlov2019mathematical} and
  Corollary~\ref{cor:domainsquareroot}
now shows that
\begin{align}
  \lambda\longmapsto\chi R_\Lap(\lambda)\chi
\end{align}
is continuous on $\{1\leq|\lambda|\leq R\}$ as a family of operators
from $L^2$ to $H^1$, by local elliptic regularity up to the boundary.
  Compactness of this frequency set gives a uniform
$L^2\to H^1$ bound and hence also a uniform $L^2\to L^2$ bound.  Since
$|\lambda|^{-1}\geq R^{-1}$ on this set, the latter can be written as
\begin{align}
  \|\chi R_\Lap(\lambda)\chi\|_{L^2\to L^2}
  \leq C_R|\lambda|^{-1}.
\end{align}
\end{proof}

We conclude the section by proving a (semiclassical) $H^2$ estimate on
the resolvent. This kind of estimate is usually not included as part
of the Vainberg argument result, but it easily follows and is used
later:~Recall in the following
result that we employ the semiclassical parameter
$h=\abs{\omega}^{-1}$ in the norms of the semiclassical Sobolev spaces.
\begin{corollary}
\label{cor:vainberg-h2}
For either relative or absolute boundary conditions, and for $\omega$ either in the region given by \eqref{eq:logregion}, or in the region $\{\lambda\in\RR:1\leq|\lambda|\leq R\}$,
\be
\norm{\chi R_\Lap(\omega)\chi}_{L^2\to H^2_h} \le C|\omega|^{-1}e^{T(\Im\omega)_-}.
\ee
\end{corollary}

\begin{proof}[Proof of Corollary \ref{cor:vainberg-h2}]
Let $\chi_1\in \mathcal{C}_c^\infty(\mathbb{R}^3)$ be identically $1$
in a neighborhood of $\Gamma\cup\supp\chi$, hence $\chi_1\chi =
\chi$. It will suffice to prove the estimate for $\chi_1R_\Lap(\omega)\chi_1$. 

Fix $\bf\in L^2$, and let $\bv = R_\Lap(\omega)\chi_1\bf$. It suffices to show that $\norm{\chi_1\bv}_{H^2_h} \le C|\omega|^{-1}e^{T(\Im\omega)_-}\norm{\bf}_{L^2}$, with $C$ depending only on the choice of $\chi_1$. From Theorem \ref{theorem:vainberg} or Lemma \ref{lem:compact-real-frequencies}, we already know that $\norm{\tilde\chi\bv}_{L^2} \le C|\omega|^{-1}e^{T(\Im\omega)_-}\norm{\bf}_{L^2}$ and $\norm{\tilde\chi\bv}_{H^1} \le Ce^{T(\Im\omega)_-}\norm{\bf}_{L^2}$ for any $\tilde\chi\in \mathcal{C}_c^\infty$; note that these imply 
\be
\label{eq:vainberg-h1}
\norm{\tilde\chi\bv}_{H^1_h} \le
C|\omega|^{-1}e^{T(\Im\omega)_-}\norm{\bf}_{L^2}.  \ee We proceed by
first estimating
$\norm{\abs{\omega}^{-2}\Lap(\chi_1\bv)}_{L^2}$. Observe that
\be
\abs{\omega}^{-2}\Lap(\chi_1\bv)
=
\chi_1\left(
-\frac{\omega^2}{\abs{\omega}^2}\bv
-\abs{\omega}^{-2}\chi_1\bf
\right)
+
[\abs{\omega}^{-2}\Lap,\chi_1]\bv.
\ee
and that
$[\abs{\omega}^{-2}\Lap,\chi_1]\in \abs{\omega}^{-1} \text{Diff}^1_h$, with the
coefficients of $[\abs{\omega}^{-2}\Lap,\chi_1]$ compactly
supported. Thus,
$[\abs{\omega}^{-2}\Lap,\chi_1] = \abs{\omega}^{-1} V\tilde\chi$, where
$V\in\text{Diff}^1_h$, and $\tilde\chi\in \mathcal{C}_c^\infty$. It
follows that \be \norm{[\abs{\omega}^{-2}\Lap,\chi_1]\bv}_{L^2} =
\abs{\omega}^{-1}\norm{V\tilde\chi\bv}_{L^2} \lesssim \abs{\omega}^{-1}\norm{\tilde\chi\bv}_{H^1_h}
\lesssim |\omega|^{-2}e^{T(\Im\omega)_-}\norm{\bf}_{L^2}, \ee and
hence \be
\label{eq:h2lap-est}
\begin{aligned}
\norm{\abs{\omega}^{-2}\Lap(\chi_1\bv)}_{L^2} &\le \norm{\chi_1\bv}_{L^2} + \abs{\omega}^{-2}\norm{\chi_1^2\bf}_{L^2} + \abs{\omega}^{-1}\norm{V\tilde\chi\bf}_{L^2}\\
&\lesssim \left(|\omega|^{-1}e^{T(\Im\omega)_-} + |\omega|^{-2} + |\omega|^{-2}e^{T(\Im\omega)_-}\right)\norm{\bf}_{L^2} \\
&\lesssim |\omega|^{-1}e^{T(\Im\omega)_-}\norm{\bf}_{L^2}.
\end{aligned}
\ee
We thus get an estimate of the form $\norm{\abs{\omega}^{-2}\Lap(\chi_1\bv)}_{L^2}\le C|\omega|^{-1}e^{T(\Im\omega)_-}\norm{\bf}_{L^2}$. To upgrade this to an $H^2_h$ estimate, we note that since $\bv$ satisfies one of the chosen set of boundary conditions in \eqref{tdbc2}, and that $\chi_1\equiv 1$ near $\Gamma$, it follows $\chi_1\bv$ satisfies the same set of boundary conditions. 
 After localizing to a bounded region containing
$\supp\chi_1$, boundary elliptic regularity and the associated
a priori estimate for the Hodge Laplacian
\cite[Chapter~5, Proposition~9.6 and equation~(9.32)]{taylor1996partial}
give
\be
\label{eq:elliptic-regularity-vect}
  \|\chi_1\bv\|_{H_h^2}
  \leq
  C\left(
    \|\chi_1\bv\|_{H_h^1}
    +
    \abs{\omega}^{-2}\|\Lap(\chi_1\bv)\|_{L^2}
  \right)
\ee
for either boundary condition, uniformly for $\abs{\omega}\geq1$.
Combining Equations \eqref{eq:vainberg-h1}, \eqref{eq:h2lap-est}, and \eqref{eq:elliptic-regularity-vect} yields the desired estimate.
\end{proof}

\section{Proofs of Theorem \ref{t:main} and Corollary \ref{c:main}}

\begin{proof}[Proof of Theorem \ref{t:main}]
We begin by taking $\j,\m \in H^3_c(\overline{\Omega})$, so that by
Proposition~\ref{proposition:equivalence}, the Maxwell system with
Silver--M\"uller radiation condition is equivalent to the Helmholtz
system with Sommerfeld radiation condition.

Choose $\psi\in \mathcal{C}_c^\infty$ which is identically $1$ in a neighborhood of $\Gamma$.
Recall
from Section~\ref{section:extension} that we may write
\begin{align}
  \hbE=\psi\hbe+\br,
  \qquad
  \hbH=\psi\hbh+\bs,
\end{align}
for some fields $\hbe$ and $\hbh$, where fields $\br$ and $\bs$ satisfy
\be
\label{eq:rs}
\begin{aligned}
  (-\Lap-\omega^2)\br&=\j'',\\
  (-\Lap-\omega^2)\bs&=\m'',
\end{aligned}
\ee
with \textbf{homogeneous} boundary conditions \eqref{BCr} and
\eqref{BCs}, respectively.
The fields $\hbe$ and $\hbh$ can be chosen to satisfy
\be\label{eq:lifting_terms}
\begin{aligned}
  \norm{\hbe}_{H^2_h}
  &\lesssim
  \abs{\omega}^{-1}\norm{\j}_{H^2_h},\\
  \norm{\hbh}_{H^2_h}
  &\lesssim
  \abs{\omega}^{-1}\left(\norm{\m}_{H^2_h}
  +
  \norm{\j}_{H^1_h}\right),
\end{aligned}
\ee
in which case the inhomogeneities $\j''$ and $\m''$ satisfy
\be
\begin{aligned}
\norm{\j''}_{L^2} &\lesssim \abs{\omega} \left(\norm{\j}_{H^2_h} +
\norm{\m}_{H^1_h}\right),\\
\norm{\m''}_{L^2} &\lesssim \abs{\omega}  \left(\norm{\m}_{H^2_h}+ \norm{\j}_{H^1_h}\right),
\end{aligned}
\ee
by \eqref{jdoubleprime} and \eqref{mdoubleprime}.

Because $\br$ and $\bs$ satisfy \eqref{eq:rs} with homogeneous boundary conditions, we can apply Corollary \ref{cor:vainberg-h2} to obtain
\begin{align}\label{H2norm}
  \|\chi_0\br\|_{H_h^2}
  &\leq C|\omega|^{-1}\|\j''\|_{L^2} \leq C\left(\norm{\j}_{H^2_h}+
\norm{\m}_{H^1_h}\right),\\
  \|\chi_0\bs\|_{H_h^2}
  &\leq C|\omega|^{-1}\|\m''\|_{L^2} \leq C\left(\norm{\m}_{H^2_h} + \norm{\j}_{H^1_h}\right).
\end{align}
Moreover, since $\norm{\chi_0\psi\hbe}_{H^2_h} \lesssim |\omega|^{-1}\norm{\j}_{H^2_h}$, it follows that
\be
\begin{aligned}
\norm{\chi_0\hbE}_{H^2_h} &\le \norm{\chi_0\psi\hbe}_{H^2_h} + \norm{\chi_0\br}_{H^2_h} \\
&\le C|\omega|^{-1}\norm{\j}_{H^2_h} + C\left(\norm{\j}_{H^2_h}+
\norm{\m}_{H^1_h}\right) \\
&\le C'\left(\norm{\j}_{H^2_h}+
\norm{\m}_{H^1_h}\right).
\end{aligned}
\ee
Similarly, from $\norm{\chi_0\psi\hbh}_{H^2_h} \lesssim \abs{\omega}^{-1}\left(\norm{\m}_{H^2_h} + \norm{\j}_{H^1_h}\right)$,
we conclude that
\be
\norm{\chi_0\hbH}_{H^2_h} \le C'\left(\norm{\m}_{H^2_h} + \norm{\j}_{H^1_h}\right).
\ee
This proves the estimate \eqref{mainest}.

We also verify that the solution obtained from the Helmholtz
resolvents is outgoing.  Fix $\lambda\in\RR$ with
$\abs{\lambda}\geq1$.  
The Vainberg parametrix (\Cref{theorem:vainberg}) with \Cref{lem:compact-real-frequencies} prove that the localized relative and absolute resolvents ($\chi R_\Lap (\lambda) \chi$) are holomorphic
in a neighborhood of $\lambda$.  By local elliptic regularity, this
holomorphy holds with values in $H^1_{\mathrm{loc}}(\overline\Omega)$.

Consequently, for every fixed
$\chi_1\in\mathcal C_c^\infty(\RR^3)$, 
\begin{align}
\chi_1\br(\lambda+i\ep)&\longrightarrow\chi_1\br(\lambda),\\
\chi_1\bs(\lambda+i\ep)&\longrightarrow\chi_1\bs(\lambda)
\end{align}
in $H^1(\Omega)$ as $\ep\downarrow0$, where $\br$, $\bs$ are as in \eqref{eq:rs}.
Moreover, from Lemma \ref{lemma:extension}, we have that the lifts $\hbe$ and $\hbh$ also vary continuously in $H^2$. Hence
\begin{align}
\chi_1\psi\hbe(\lambda+i\ep)&\longrightarrow\chi_1\psi\hbe(\lambda),\\
\chi_1\psi\hbh(\lambda+i\ep)&\longrightarrow\chi_1\psi\hbh(\lambda)
\end{align}
in $H^2(\Omega)$ (and hence in $H^1(\Omega)$) as $\ep\downarrow0$. Combining these yields
\begin{align}
  \chi_1\hbE(\lambda+i\ep)
  &\longrightarrow
  \chi_1\hbE(\lambda),\\
  \chi_1\hbH(\lambda+i\ep)
  &\longrightarrow
  \chi_1\hbH(\lambda)
\end{align}
in $H^1(\Omega)$ as $\ep\downarrow0$.

Choose $\chi_1\in\mathcal C_c^\infty(\RR^3)$ equal to $1$ on a
neighborhood of the obstacle and the supports of all the
inhomogeneities.  For $\omega=\lambda+i\ep$, extend
$(1-\chi_1)\hbE(\omega)$ by zero across the obstacle.  It then
satisfies on $\RR^3$
\begin{align}
  (-\Lap-\omega^2)(1-\chi_1)\hbE(\omega)
  =
  [\Lap,\chi_1]\hbE(\omega).
\end{align}
The right-hand side is compactly supported and, by the local $H^1$
convergence above,
\begin{align}
  [\Lap,\chi_1]\hbE(\lambda+i\ep)
  \longrightarrow
  [\Lap,\chi_1]\hbE(\lambda)
\end{align}
in $L^2(\RR^3)$ as $\ep\downarrow0$.

For $\ep>0$, let
\begin{align}
  R_0(\omega)=(-\Lap-\omega^2)^{-1}
\end{align}
denote the free resolvent (where $\omega = \lambda+i\ep$ as before).  Then
\begin{align}\label{eq:1617}
  (1-\chi_1)\hbE(\omega)
  =
  R_0(\omega)[\Lap,\chi_1]\hbE(\omega).
\end{align}
Letting $\ep\downarrow0$ in \eqref{eq:1617} and using the free
limiting-absorption principle, together with the convergence of the
compactly supported right-hand side in $L^2$, gives
\begin{align}
  (1-\chi_1)\hbE(\lambda)
  =
  R_0(\lambda+i0)[\Lap,\chi_1]\hbE(\lambda)
\end{align}
locally in $H^2(\RR^3)$.

It follows from \cite[Theorem~3.37]{dyatlov2019mathematical} that the components of
$\hbE(\lambda)$ satisfy the Sommerfeld radiation condition.  The same
free resolvent argument applied to $\hbH(\lambda)$ gives the
corresponding Sommerfeld condition for its components.  

By construction, these fields solve the Helmholtz equation \eqref{helmholtz-system} with the
boundary conditions \eqref{fullBCE} and \eqref{fullBCH}.
Proposition~\ref{proposition:equivalence} therefore shows that they
solve the Maxwell system \eqref{inhomog} and satisfy the
Silver--M\"uller radiation condition \eqref{silvermuller}.

Uniqueness likewise follows from known results; if $(\hbE,\hbH)$ and $(\hbE',\hbH')$
are two solutions to the same inhomogeneous Maxwell system
\eqref{inhomog} satisfying the radiation condition \eqref{silvermuller},
then their difference satisfies the homogeneous Maxwell system,
including the homogeneous boundary condition and the radiation
condition \eqref{silvermuller}.
The difference must then vanish identically by \cite[Theorem
6.11]{CoKr:19}. 

It remains to remove the temporary assumption that
$\j,\m\in H_c^3(\overline\Omega)$; we now assume merely $\j,\m\in H_c^2(\overline\Omega)$.
  Choose a fixed compact
neighborhood $K_1\subset\overline\Omega$ of $K$, with
$K_1\cap\Gamma=\emptyset$ when $K\cap\Gamma=\emptyset$.  By density,
there exist
\begin{align}
  \j_n,\m_n\in H_c^3(\overline\Omega),
  \qquad
  \supp\j_n\cup\supp\m_n\subset K_1,
\end{align}
such that
\begin{align}
  \j_n\xrightarrow{n\to \infty}\j,
  \qquad
  \m_n\xrightarrow{n\to \infty}\m\quad \text{in }H^2(\Omega).
\end{align}

Let $(\hbE_n,\hbH_n)$ be the outgoing Maxwell fields corresponding to
$(\j_n,\m_n)$.
By linearity, the differences
\begin{align}
  (\hbE_n-\hbE_k,\hbH_n-\hbH_k)
\end{align}
are the outgoing fields corresponding to the sources
$(\j_n-\j_k,\m_n-\m_k)$.  The estimate \eqref{mainest} gives, for every
$\chi\in\mathcal C_c^\infty(\RR^3)$, 
\be
\begin{aligned}
  \norm{\chi(\hbE_n-\hbE_k)}_{H_h^2}
  &\leq
  C\left(
    \norm{\j_n-\j_k}_{H_h^2}
    +
    \norm{\m_n-\m_k}_{H_h^1}
  \right),\\
  \norm{\chi(\hbH_n-\hbH_k)}_{H_h^2}
  &\leq
  C\left(
    \norm{\m_n-\m_k}_{H_h^2}
    +
    \norm{\j_n-\j_k}_{H_h^1}
  \right).
\end{aligned}
\ee
The constant is independent of $n$ and $k$ because all the
approximating sources are supported in the same compact set $K_1$.
Since $\j_n\to\j$ and $\m_n\to\m$ in $H^2(\Omega)$, the right-hand
sides tend to zero.  Hence the localized fields are Cauchy in
$H_h^2\times H_h^2$.
They therefore define limiting
fields
\begin{align}
  \hbE,\hbH\in H^2_{\mathrm{loc}}(\overline\Omega;\CC^3).
\end{align}
Since $\hbE_n\to\hbE$ and $\hbH_n\to\hbH$ locally in $H^2$ (and hence their curls converge locally in $H^1$), while
$\j_n\to\j$ and $\m_n\to\m$ in $H^2(\Omega)$, it follows that
\begin{align}
  \nabla\times\hbH_n+i\omega\hbE_n&=\j_n & \implies   \nabla\times\hbH+i\omega\hbE&=\j,\\
  \nabla\times\hbE_n-i\omega\hbH_n&=-\m_n & \implies  \nabla\times\hbE-i\omega\hbH&=-\m,
\end{align}
where the right-hand side equations \emph{a priori} make sense in $H^1_{\mathrm{loc}}(\overline\Omega;\CC^3)$. This yields the first-order Maxwell equations. Furthermore, the trace map is continuous $H^2_{\mathrm{loc}}(\overline\Omega;\CC^3)\to H^{3/2}(\Gamma;\CC^3)$, so
\be
\hbE\times\bn|_\Gamma = \lim_{n\to\infty} \left(\hbE_n\times\bn|_\Gamma\right) = 0,
\ee
where the limit is taken in $H^{3/2}(\Gamma;\CC^3)$, using that $\hbE_n\times\bn|_\Gamma = 0$ for each $n$. 
Thus $(\hbE,\hbH)$ satisfies the Maxwell system
\eqref{inhomog}.

It remains to verify that the limiting fields are outgoing.  Choose
$\chi_2\in\mathcal C_c^\infty(\RR^3)$ equal to $1$ on a neighborhood
of the obstacle and of $K_1$.  Since each
$(\hbE_n,\hbH_n)$ is outgoing, the free-resolvent representations give
\be
\begin{aligned}
  (1-\chi_2)\hbE_n
  &=
  R_0(\omega+i0)[\Lap,\chi_2]\hbE_n,\\
  (1-\chi_2)\hbH_n
  &=
  R_0(\omega+i0)[\Lap,\chi_2]\hbH_n.
\end{aligned}
\ee
The local $H^2$ convergence implies
\be
\begin{aligned}
  [\Lap,\chi_2]\hbE_n
  &\longrightarrow
  [\Lap,\chi_2]\hbE,\\
  [\Lap,\chi_2]\hbH_n
  &\longrightarrow
  [\Lap,\chi_2]\hbH
\end{aligned}
\ee
in $H^1(\RR^3)$.  By continuity of the outgoing free resolvent on
compactly supported data, we may pass to the limit and obtain
\be
\begin{aligned}
  (1-\chi_2)\hbE
  &=
  R_0(\omega+i0)[\Lap,\chi_2]\hbE,\\
  (1-\chi_2)\hbH
  &=
  R_0(\omega+i0)[\Lap,\chi_2]\hbH.
\end{aligned}
\ee
Thus the components of $\hbE$ and $\hbH$ satisfy the Sommerfeld
radiation condition.  Since the limiting fields satisfy the Maxwell system,
\cite[Theorem~6.8]{CoKr:19} shows that their componentwise Sommerfeld
radiation conditions imply the Silver--M\"uller condition
\eqref{silvermuller}.

Finally, letting $n\to\infty$ in \eqref{mainest} gives the corresponding estimates for
$(\hbE,\hbH)$.  Indeed, the localized fields converge strongly in the
Sobolev spaces appearing on the left-hand sides, while
$\j_n\to\j$ and $\m_n\to\m$ in $H^2(\Omega)$.  The constants are
independent of $n$ because all approximating sources are supported in
the fixed compact set $K_1$.  This completes the proof.
\end{proof}

\begin{proof}[Proof of Corollary \ref{c:main}]
The uniqueness statement follows exactly as in the proof of Theorem \ref{t:main}. Given $\dataG, \dataF\in L^2_c$, existence of $(\newE, \newH) \in H_{0,\rm loc}(\curlt ; \Omega)\times H_{\rm loc}(\curl;\Omega)$ 
satisfying \eqref{inhomog}
and \eqref{silvermuller} follows from, e.g., 
\cite[Theorem 4.3]{AbNe:92}. 
Let $\cM_0(\omega)$ denote the Maxwell operator. 
$$
\cM_{0}(\omega):=
\begin{pmatrix}\curl&-i\omega \\i\omega &\curl\end{pmatrix}
: H(\curlt;\Omega)^2
  \to L^2(\Omega).
$$
Let $\mathcal{M}_0^{-1}(\omega)$ denote the outgoing Maxwell resolvent, and let $\chi \in \mathcal{C}^\infty_c(\mathbb{R}^3;\mathbb{R})$.  
Observe that the existence and uniqueness result above implies that 
\[\chi \mathcal{M}_0^{-1}(\omega)\chi : L^2(\Omega)\to H_0(\curlt ;\Omega)\times H(\curlt;\Omega) \subset 
L^2(\Omega)
\]
is well-defined. 
Furthermore, given bounds on $\chi \newE$ and $\chi\newH$, the required bounds on $\chi \curl \newE$ and $\chi\curl \newH$ follow by the PDE. 
It  is therefore sufficient to prove that 
\beq\label{eq:swim0}
\|\chi \mathcal{M}_0^{-1}(\omega)\chi \|_{L^2\to L^2}\leq C.
\eeq
The result of Theorem \ref{t:main} implies that 
\[
\|\chi \mathcal{M}_0^{-1}(\omega)\chi \|_{H^2_h\to H^2_h}\leq C.
\]
The main idea of the rest of the proof is to prove the relation 
\beq\label{eq:dual2}
(\chi \mathcal{M}_0^{-1}(\omega)\chi )^* = \mathsf P\mathsf J (\chi \mathcal{M}_0^{-1}(\omega)\chi) \mathsf P\mathsf J .
\eeq
where $\mathsf J$ denotes componentwise complex
conjugation and $\mathsf P(\newE,\newH):=(\newH,\newE)$ (observe that  then $(\mathsf P \mathsf J)^2= I$). 
By \eqref{eq:dual2} and the fact that  $\mathsf P\mathsf J$ is an isometry 
$$
\|\chi \mathcal{M}_0^{-1}(\omega)\chi \|_{(H^2_h)^*\to (H^2_h)^*}\leq C,
$$
and then \eqref{eq:swim0} follows by interpolation. 

It therefore remains to prove \eqref{eq:dual2}. Given $\newF_1, \newF_2 \in L^2$ and 
$\chi \in \mathcal{C}^\infty_c(\R^3;\R)$, 
let $\newU_1=(\newE_1,\newH_1)$ and $\newU_2=(\newE_2,\newH_2)$
\beq\label{eq:swim2}
\cM_0(\omega)\newU_1=\chi \newF_1\quad\text{ and }\quad \cM_0(\omega)\newU_2=\chi\newF_2
\eeq
satisfying the Silver-M\"uller radiation condition and the boundary conditions $\newE_1\times \bn={\mathbf 0}$ and $\newE_2\times \bn={\mathbf 0}$.
By standard vector-calculus identities,
\beq\label{eq:Green2}
\cM_0(\omega)\newU_1 \cdot \overline{\newU_2} - \newU_1 \cdot \overline{(\cM_0(\omega)\newU_2)} = \nabla \cdot (\bE_1\times \overline{\bE_2} + \bH_1 \times \overline{\bH_2}).
\eeq
Furthermore, the definitions of $\mathsf{P}$ and $\mathsf{J}$, and the fact that $\omega$ is real, imply that
\[
 \mathsf P\mathsf J \newU_2=(\overline{\newH_2},\overline{\newE_2})
\quad \text{ and } \quad
 \cM_0(\omega)(\mathsf P\mathsf J \newU_2)
   =\mathsf P\mathsf J\cM_0(\omega)\newU_2.
\]
Fix $R> \rm{diam}(\Omega^c)$. 
Combining the last displayed equation with \eqref{eq:Green2} and integrating over $B_R\cap \Omega$, we obtain that
\begin{equation*}
\begin{aligned}
 &\langle\cM_0(\omega)\newU_1,\mathsf P\mathsf J \newU_2\rangle_{B_R\cap \Omega}
  -\langle\newU_1,\mathsf P\mathsf J\cM_0(\omega)\newU_2\rangle_{B_R\cap\Omega}\\
 &\qquad=\int_{\partial(B_R\cap \Omega)}
  \bigl((\bnu\times \newE_1)\cdot \newH_2+(\bnu\times \newH_1)\cdot \newE_2\bigr)\dd S,
\end{aligned}
\end{equation*}
where $\bnu$ is the outward normal to $\Omega_R$ (i.e., $\bnu=-\bn$ on $\partial\Omega$ and $\bnu=\hat\bx$ on $\partial B_R$).  On $\partial \Omega$, the first term in the boundary integral 
vanishes since $\bn\times \newE_1={\mathbf 0}$; the second vanishes because
$\bn\times \newH_1$ is tangential and $\newE_2$ is normal. 
The Silver-M\"uller condition \eqref{silvermuller} implies that 
\[
 \newH_1=\widehat \bx\times \newE_1+O(R^{-2}),\qquad
 \newH_2=\widehat \bx\times \newE_2+O(R^{-2}),\qquad
 \newE_1,\newE_2=O(R^{-1});
\]
see, e.g., \cite[Theorem 5.2.2]{Ne:01}.
Since 
\[
 (\widehat \bx\times \newE_1)\cdot(\widehat \bx\times \newE_2)
 +\bigl(\widehat \bx\times(\widehat \bx\times \newE_1)\bigr)\cdot \newE_2=0,
\]
the integrand is $O(R^{-3})$, and thus the integral over $\partial B_R$ tends to zero as $R\to \infty$. 
Therefore, 
\beq\label{eq:chicken1}
 \langle\cM_0(\omega)\newU_1,\mathsf P\mathsf J \newU_2\rangle_{\Omega}
 =\langle\newU_1,\mathsf P\mathsf J\cM_0(\omega)\newU_2\rangle_{\Omega}.
\eeq
By \eqref{eq:swim2},
Because $\chi$ is real and scalar,
$\mathsf P\mathsf J\cM_0(\omega)\newU_2
 =\mathsf P\mathsf J(\chi\newF_2)=\chi \mathsf P\mathsf J\newF_2$, so that \eqref{eq:chicken1} becomes
$$
 \langle\chi\newF_1,\mathsf P\mathsf J \newU_2\rangle_{\Omega}
 =\langle\newU_1,\chi \mathsf P\mathsf J\newF_2\rangle_{\Omega}.
$$
Inputting the definitions of $\newU_1$ and $\newU_2$, and moving the (real) cutoffs across, we then obtain that 
\beqs
\langle \newF_1, \mathsf P\mathsf J (\chi \mathcal{M}_0^{-1}(\omega)\chi) \newF_2\rangle_\Omega
=\langle \chi \mathcal{M}_0^{-1}(\omega)\chi \newF_1, \mathsf P\mathsf J \newF_2\rangle_\Omega
 \quad\text{ for all } \newF_1, \newF_2 \in L^2(\Omega).
\eeqs
Replacing $\newF_2$ by $\mathsf P\mathsf J \newF_2$, and recalling that $(\mathsf P\mathsf J )^2=I$, we obtain 
\eqref{eq:dual2}, and hence also the result.
\end{proof}

\section{Proofs of Theorem \ref{t:PMLinherit_intro} and \ref{t:exp_conv_intro}}

In both this section and in Appendix~\ref{a:scaled}, we write $\curl$ for $\nabla\times$, ${\rm div}$ for $\nabla\cdot$, and then 
 $\curl_\theta$ and ${\rm div}_\theta$ 
 for the corresponding scaled operators (defined in ~\eqref{eq:scaledops}).

\subsection{Bound on the free scaled Maxwell resolvent}

Let 
$$
\cM_{\theta,\fr}(\omega):=
\begin{pmatrix}\curl&-i\omega M_\theta\\i\omega M_\theta&\curl\end{pmatrix}
: H(\curlt;\mathbb{R}^3)^2
  \to L^2(\mathbb{R}^3),
$$
where $H({\rm curl}; \mathbb{R}^3):= \{ \bv \in L^2(\mathbb{R}^3) : \curl \,\bv \in L^2(\mathbb{R}^3)\}$. 

The main result of this subsection is the following.

\begin{lemma}[Bound on the free scaled Maxwell resolvent]
\label{lem:free}
For either scaling in \eqref{eq:scaling} and every $\varepsilon\in (0,\pi/4)$, there exist
$C>0$ and $\omega_0>0$ such that, for all $\omega\geq \omega_0$
and $\theta\in (\varepsilon,\pi/2-\varepsilon)$,  
$\cM_{\theta,\fr}(\omega): H(\curlt;\mathbb{R}^3)^2  \to L^2(\mathbb{R}^3)$ is invertible with 
\begin{equation}\label{eq:freebound}
 \norm{\cM_{\theta,\fr}^{-1}(\omega)}_{L^2\to L^2}\le C.
\end{equation}
\end{lemma}

To prove this, we recall the following results about the free scaled Helmholtz resolvent.

\begin{theorem}[Free scaled Helmholtz resolvent]
\label{thm:GLS}
For either scaling in \eqref{eq:scaling} and every $\varepsilon\in(0,\pi/4)$, there exist $C>0$ and $\omega_0\geq1$ such that,
for all $\omega\geq\omega_0$ and $\theta\in(\varepsilon,\pi/2-\varepsilon)$, 
$-\Delta_\theta-\omega^2:H^2(\R^3)\to L^2(\R^3)$ is invertible with
\begin{equation}\label{eq:GLS}
 \big\|(-\Delta_\theta-\omega^2)^{-1}\big\|_{L^2(\R^3)\to H^s(\R^3)}
 \leq C\omega^{s-1},\qquad s=0,1,2.
\end{equation}
\end{theorem}
\begin{proof}[References for the proof]

For radial scaling, this follows from \cite[Theorem 3.2]{GLS2}. For Cartesian scaling, this follows from \cite[Theorem 3.1]{AGS3}.
\end{proof}

We also use in the proof of Lemma \ref{lem:free} the following representation of the free scaled Maxwell resolvent in terms of free scaled Helmholtz resolvent.

\begin{lemma}[Free scaled Maxwell resolvent in terms of free scaled Helmholtz resolvent]
\label{lem:free_rep}
Define the scaled differential operators $\nabla_\theta, \operatorname{div}_\theta$, and 
$\curl_\theta$ by \eqref{eq:scaledops}, and $\Delta_\theta$ by \eqref{eq:scaledDelta}.
Let $P_\theta:=-\Delta_\theta-\omega^2$. If $P_\theta^{-1}$ exists then, 
given $\mathsf F,\mathsf G\in L^2(\R^3)$, \begin{align}
 \mathsf E&:=\curl_\theta (P_\theta^{-1}\mathsf F)+i\omega (P_\theta^{-1}\mathsf G)
    +\frac{i}{\omega}\nabla_\theta\operatorname{div}_\theta (P_\theta^{-1}\mathsf G),
    \label{eq:Epot}\\
 \mathsf H&:=\curl_\theta (P_\theta^{-1}\mathsf G)-i\omega (P_\theta^{-1}\mathsf F)
    -\frac{i}{\omega}\nabla_\theta\operatorname{div}_\theta (P_\theta^{-1}\mathsf F),
    \label{eq:Hpot}
\end{align}
are a solution of the system
\begin{equation}\label{eq:scaled_curl0}
 \curl_\theta\mathsf E-i\omega\mathsf H=\mathsf F,\qquad
 \curl_\theta\mathsf H+i\omega\mathsf E=\mathsf G.
\end{equation}
\end{lemma}

\begin{proof}
By \eqref{eq:GLS}, both $P_\theta^{-1}\mathsf F$ and $P_\theta^{-1}\mathsf G$ are in $H^2(\R^3)$, so the right-hand sides of \eqref{eq:Epot}--\eqref{eq:Hpot}, and hence $\mathsf E$ and $\mathsf H$,
are in $L^2(\R^3)$. 
Since the scaled operators in \eqref{eq:scaledops} are 
Cartesian differential operators in scaled coordinates, the following familiar identities hold:
\begin{equation}\label{eq:stretched-vector-identities}
 \curl_\theta(\curl_\theta \bv)
 =\nabla_\theta\operatorname{div}_\theta \bv-\Delta_\theta \bv,
 \qquad \operatorname{div}_\theta(\curl_\theta \bv)={\mathbf 0}, \quad\text{ and }\quad \curl_\theta(\nabla_\theta \phi)=0.
\end{equation}
Thus
\begin{align*}
 \curl_\theta\mathsf E-i\omega\mathsf H
 &=\big(\curl_\theta\curl_\theta
       -\nabla_\theta\operatorname{div}_\theta-\omega^2\big)P_\theta^{-1}\mathsf F
   =(-\Delta_\theta-\omega^2)P_\theta^{-1}\mathsf F=\mathsf F,\\
 \curl_\theta\mathsf H+i\omega\mathsf E
 &=\big(\curl_\theta\curl_\theta
       -\nabla_\theta\operatorname{div}_\theta-\omega^2\big)P_\theta^{-1}\mathsf G
   =(-\Delta_\theta-\omega^2)P_\theta^{-1}\mathsf G=\mathsf G.
\end{align*}
\end{proof}

\begin{proof}[Proof of Lemma \ref{lem:free}]
Given $\newF,\newG\in L^2(\R^3)$, define the data for \eqref{eq:scaled_curl0} by
\[
 \mathsf F=J_\theta^{-1}(D\Phi_\theta)\newF,\qquad
 \mathsf G=J_\theta^{-1}(D\Phi_\theta)\newG,
\]
and let $\mathsf E,\mathsf H$ be given by \eqref{eq:Epot}--\eqref{eq:Hpot} (i.e., 
we undo the transformations
\eqref{eq:pullbackfields} and \eqref{eq:transformed-sources} used in the derivation of the scaled equations involving the standard $\curl$ operator; see \S\ref{a:scaled}).
By Lemma \ref{lem:free_rep}, these fields solve \eqref{eq:scaled_curl0}.

We now show that the bounds on $(D\Phi_\theta)^{-1}$ in Lemma \ref{lem:scaled-coefficients} (ii) imply that 
\beq\label{eq:undo}
\|\curl_\theta \bv\|_{L^2}\leq C\|\bv\|_{H^1} \quad\text{ and }\quad \|\nabla_\theta\operatorname{div}_\theta \bu\|_{L^2}\leq C\|\bu\|_{H^2}
\eeq
for all $v \in H^1$ and $u\in H^2$. 
Indeed, with $B=(D\Phi_\theta)^{-T}$, the scaled coordinate derivatives are
$D_{\theta,j}=\sum_\ell B_{j\ell}\partial_\ell$. The $L^\infty$ bound on $B$ in Lemma \ref{lem:scaled-coefficients} (ii)
gives the first inequality in \eqref{eq:undo}. For the second inequality, we use the Piola identity (see, e.g., \cite[Lemma 9.6, Equation 9.8c]{ErGu:21}):~
since $B=(D\Phi_\theta)^{-T}$, the matrix $J_\theta B$ is the cofactor
matrix of $D\Phi_\theta$ and thus 
$\sum_\ell\partial_\ell(J_\theta B_{j\ell})=0$ for each $j$. Therefore
\[
\begin{aligned}
 \operatorname{div}_\theta v
= J_\theta^{-1}\sum_{j,\ell}
    \partial_\ell\big(J_\theta B_{j\ell}v_j\big)&= \sum_{j,\ell} B_{j\ell}\,\partial_\ell v_j
  = \sum_j D_{\theta,j}v_j
\end{aligned}
\]
and 
\[
 (\nabla_\theta\operatorname{div}_\theta \bv)_i
 =\sum_{j,k,\ell} B_{ik}B_{j\ell}\,\partial_k\partial_\ell v_j
  +\sum_{j,k,\ell} B_{ik}(\partial_k B_{j\ell})\,\partial_\ell v_j.
\]
The bounds on  $(D\Phi_\theta)^{-1}$ and its derivative in
Lemma \ref{lem:scaled-coefficients}\textup{(ii)} therefore imply the second inequality in \eqref{eq:undo}.

With \eqref{eq:undo} in hand, taking the $L^2$ norms of \eqref{eq:Epot}--\eqref{eq:Hpot} and using \eqref{eq:undo} and \eqref{eq:GLS}, we find that 
\begin{equation}\label{eq:freedual}
 \norm{\mathsf{E}}_{L^2}+\norm{\mathsf{H}}_{L^2}\le C(\norm{\mathsf{F}}_{L^2}+\norm{\mathsf{G}}_{L^2}).
\end{equation}
Define $\newE=(D\Phi_\theta)^T\mathsf E$ and $\newH=(D\Phi_\theta)^T\mathsf H$ as in
\eqref{eq:pullbackfields}, and let $\newU=(\newE,\newH)$. The 
bound \eqref{eq:freedual} combined with 
$L^\infty$ bounds on
$D\Phi_\theta$ and $J_\theta^{-1}$ in Lemma \ref{lem:scaled-coefficients} (ii) imply that 
\[
 \norm{\newU}_{L^2}\le C\big(\norm{\newF}_{L^2}+\norm{\newG}_{L^2}\big).
\]
By \eqref{eq:transformed-sources}, $\cM_{\theta,\fr}(\omega)\newU=(\newF,\newG)$.
Since $M_\theta$ is bounded, these equations give $\curl\newE,\curl\newH\in L^2(\R^3)$; 
we have therefore constructed a right inverse with values in $H(\curlt;\R^3)^2$ and $L^2\to L^2$ norm bounded uniformly in $\omega$ and $\theta$.

Arguing in a very similar way to in the proof of Corollary \ref{c:main}, and using that $M_\theta$ defined by \eqref{eq:Mtheta} satisfies $M_\theta^T= M_\theta$, we find that 
\beqs
(\mathcal{M}_{\theta,\fr}(\omega))^* = \mathsf P\mathsf J (\mathcal{M}_{\theta,\fr}(\omega)) \mathsf P\mathsf J 
\eeqs
(compare to \eqref{eq:dual2}) where $\mathsf J$ denotes componentwise complex
conjugation and $\mathsf P(\newE,\newH):=(\newH,\newE)$. Observe that $ \mathsf P\mathsf J $ is invertible (since $( \mathsf P\mathsf J )^2=I$). Thus surjectivity of 
$\mathcal{M}_{\theta,\fr}(\omega)$ implies surjectivity of $(\mathcal{M}_{\theta,\fr}(\omega))^*$, which implies injectivity of $\mathcal{M}_{\theta,\fr}(\omega)$, and the proof is complete.
\end{proof}

\subsection{Results about the scaled Maxwell resolvent}

Let $\cM_\theta(\omega)$ denote the complex-scaled Maxwell operator: 
$$
\cM_{\theta}(\omega):=
\begin{pmatrix}\curl&-i\omega M_\theta\\i\omega M_\theta&\curl\end{pmatrix}
: H_0(\curl;\Omega)\times H(\curlt;\Omega)
  \to L^2(\Omega).
$$
As in the proof of Corollary \ref{c:main}, let $\mathcal{M}_0^{-1}(\omega)$ denote the outgoing Maxwell resolvent (i.e., the solution to \eqref{inhomog}). 
Let $\cM_{0,\fr}^{-1}(\omega)$ denote the free outgoing Maxwell resolvent (i.e., the solution to \eqref{inhomog} with $\Omega^c=\emptyset$).

\newcommand{\data}{{\mathbf F}}

\begin{theorem}[Agreement away from scaling (version 1)]
\label{thm:agreement}
For either scaling in \eqref{eq:scaling}, fix $\varepsilon\in(0,\pi/4)$
and let $\omega_0$ be as in Lemma \ref{lem:free}. If 
$\omega\geq\omega_0$, $\theta\in(\varepsilon,\pi/2-\varepsilon)$, 
$\newU\in H_0({\rm curl};\Omega)\times H(\curlt;\Omega)$,
and $\data:=\cM_\theta(\omega)\newU$ is supported in a compact subset of
$\mathcal B_{\Rstart}$, then
\begin{equation}\label{eq:agreement-domain}
 \newU=\mathcal{M}_0^{-1}(\omega)\data\qquad\text{in }\Omega\cap \mathcal B_{\Rstart}.
\end{equation}
\end{theorem}

We highlight that Theorem \ref{thm:agreement} is stated without assuming that $\cM_\theta(\omega):H_{0}(\curl;\Omega)\times H(\curlt;\Omega)\to L^2(\Omega)$ is invertible; this invertibility is then proved -- using Theorem \ref{thm:agreement} -- in Theorem \ref{thm:scaledbound}.

\begin{proof}[Proof of Theorem \ref{thm:agreement}]
Let $\psi\in \mathcal{C}^\infty(\R^3;\R)$ be zero near $\Omega^c\cup\supp\data$
and one outside a compact subset of $\mathcal B_{\Rstart}$; note that  $\supp\nabla\psi\Subset\mathcal B_{\Rstart}\cap\Omega$.
As in the proof of the analogous Helmholtz result in, e.g., \cite[Theorem 4.1]{AGS3}, the plan is to show that 
\beq\label{eq:newU+}
\newU_+ := (1-\psi)\newU + \newU_\fr
\eeq
is the outgoing solution $\mathcal{M}_0^{-1}(\omega)\data$, where $\newU_\fr$ is a solution of the free Maxwell problem such that
\begin{equation}\label{eq:physicalannulus}
\newU_{\fr}= \psi \newU\qquad\text{on }\mathcal B_{\Rstart},
\end{equation}
so that $\newU_+ = \newU$ on $\mathcal B_{\Rstart}\cap\Omega$.
To implement this plan, we first observe that 
with $\newU=(\newE, \newH)$, since  
$\psi \data={\mathbf 0}$, 
\begin{equation}\label{eq:patchsource}
 \cM_{\theta,\fr}(\omega)(\psi \newU)=\widetilde \data,
 \quad\text{ where }\quad  \widetilde \data:=[\cM_\theta(\omega),\psi]\newU
 =\begin{pmatrix}\nabla\psi\times \newE\\\nabla\psi\times \newH\end{pmatrix}
 \in L^2_{c}(\mathcal B_{\Rstart}).
\end{equation}
Let 
\beq\label{eq:newUfr}
\newU_{\fr}=(\newE_\fr, \newH_\fr):=\cM_{0,\fr}^{-1}(\omega)\widetilde \data
\eeq
and define
\begin{equation}\label{eq:freecont}
 \begin{aligned}
 \mathcal E_\theta(\bx)&:=
 \begin{cases}\newE_\fr(\bx),&\bx\in\mathcal B_{\Rstart},\\
 (D\Phi_\theta)(\bx)^T \newE_\fr(\Phi_\theta(\bx)),&\bx\notin\mathcal B_{\Rstart},
 \end{cases}\\
 \mathcal H_\theta(\bx)&:=
 \begin{cases}\newH_\fr(\bx),&\bx\in\mathcal B_{\Rstart},\\
 (D\Phi_\theta)(\bx)^T \newH_\fr(\Phi_\theta(\bx)),&\bx\notin\mathcal B_{\Rstart}.
 \end{cases}
 \end{aligned}
\end{equation}
As discussed in \S\ref{a:scaled}, evaluating $\newE_\fr$ and $\newH_\fr$ at $\Phi_\theta(\bx)\notin \R$ requires an analytic continuation; this is justified for in the proof of 
\cite[Lemma~4.33]{dyatlov2019mathematical},  and shows that the resulting fields decay exponentially at infinity (see also Lemma \ref{lem:decay} below). 
The chain-rule calculations in the derivation of the complex-scaled operators in \S\ref{a:scaled} (see 
the last equation in \eqref{eq:scaledops} and 
\eqref{eq:scaledcurl-chain})
then imply that 
$(\mathcal E_\theta,\mathcal H_\theta)$ satisfies
$\cM_{\theta,\fr}(\omega)(\mathcal E_\theta,\mathcal H_\theta)=\widetilde \data$ on $\R^3$.
The decay at infinity gives
$(\mathcal E_\theta,\mathcal H_\theta)\in L^2(\R^3)$, and the PDEs then give
$(\mathcal E_\theta,\mathcal H_\theta)\in H(\curlt;\R^3)^2$. Thus Lemma \ref{lem:free} and
\eqref{eq:patchsource} imply that $(\mathcal E_\theta,\mathcal H_\theta)=\psi\newU$
on $\R^3$, and \eqref{eq:physicalannulus} follows from \eqref{eq:freecont}.

Now define $\newU_+$ by \eqref{eq:newU+} 
and observe that, by \eqref{eq:physicalannulus},
$$
\newU_+ = 
\begin{cases} 
\newU& \text{ in } \mathcal B_{\Rstart}\cap\Omega,\\
\newU_{\fr} & \text{ in } \Omega\setminus\mathcal B_{\Rstart}.
\end{cases}
$$
To complete the proof, we need to show that $\newU_+= \mathcal{M}_0^{-1}(\omega)\data$. Since $\newU$ satisfies the PEC boundary condition, so does $\newU_+$. Furthermore, since
$\newU_{\fr} $ satisfies the Silver-M\"uller radiation condition (via \eqref{eq:newUfr}), so does $\newU_+$. Finally, 
by the definitions of $\newU_+$ \eqref{eq:newU+}, $\newU_\fr$ \eqref{eq:newUfr}, and $\widetilde\data$ \eqref{eq:patchsource}, and the fact that $\psi \data={\mathbf 0}$, 
\begin{align*}
 \cM_0(\omega)\newU_+ =\cM_0(\omega)((1-\psi)\newU)+\cM_0(\omega)\newU_\fr
 &=(1-\psi)\data-[\cM_0(\omega),\psi]\newU+\widetilde \data\\
 &=\data.
\end{align*}
By uniqueness of the solution of the exterior Maxwell problem $\newU_+= \mathcal{M}_0^{-1}(\omega)\data$ and the proof is complete.
\end{proof}

The following result is the Maxwell analogue of the Helmholtz result \cite[Lemma 3.3]{GLS2}.

\begin{theorem}[The complex-scaled resolvent inherits the resolvent bound]
\label{thm:scaledbound}
Given $\varepsilon\in(0,\pi/4)$ there exists $\omega_0>0$ such that given 
$\chi\in \mathcal{C}_c^\infty(\mathcal B_{\Rstart};\R)$
with $\supp(1-\chi)\cap \Omega^c = \emptyset$,
there exists $C>0$ such that for all 
$\theta\in(\varepsilon,\pi/2-\varepsilon)$, 
all 
$\omega \geq \omega_0$, $\cM_\theta(\omega):  H_0(\curl;\Omega)\times H(\curlt;\Omega) \to L^2(\Omega)$ is invertible with
\begin{equation*}
 \norm{\cM_\theta^{-1}(\omega)}_{L^2\to L^2}
 \leq C\norm{\chi \cM_0^{-1}(\omega)\chi}_{L^2\to L^2}.
\end{equation*}
\end{theorem}

\begin{corollary}[Agreement away from scaling (version 2)]\label{cor:agreement}
Given $\varepsilon\in(0,\pi/4)$ there exists $\omega_0>0$ such that for all $\theta\in(\varepsilon,\pi/2-\varepsilon)$ and 
all 
$\omega \geq \omega_0$
\begin{equation}\label{eq:agreement}
1_{\mathcal B_{\Rstart}}\cM_\theta^{-1}(\omega)1_{\mathcal B_{\Rstart}}
=1_{\mathcal B_{\Rstart}}\mathcal{M}_0^{-1}(\omega)1_{\mathcal B_{\Rstart}}
\quad \text{in }L^2(\Omega).
\end{equation}
\end{corollary}

The relation \eqref{eq:agreement} is then 
the familiar agreement of the resolvent with the  complex-scaled resolvent away from the scaling; see~\cite[Theorem 4.37]{dyatlov2019mathematical}/\cite[Proposition A.10]{GLS2} for the Helmholtz analogue. 

We emphasise that having indicator functions on the right-hand side of \eqref{eq:agreement} -- as opposed to compactly-supported cut-off functions -- is important in our arguments to make the constants in Theorem \ref{t:exp_conv_intro}/\ref{t:exp_conv} uniform as the support of the data approaches $\partial \mathcal B_{\Rstart}$.

\begin{proof}[Proof of Corollary \ref{cor:agreement}]
Given $\newF\in L^2(\Omega)$ vanishing almost everywhere outside $\mathcal B_{\Rstart}$,
let $\newF_n:=1_{\mathcal B_{\Rstart-1/n}}\newF$ for $n$ sufficiently large.
Theorem \ref{thm:agreement} gives
\[
 \cM_\theta^{-1}(\omega)\newF_n=\mathcal M_0^{-1}(\omega)\newF_n
 \qquad\text{in }\mathcal B_{\Rstart}\cap\Omega.
\]
Since $\newF_n\to\newF$ in $L^2(\Omega)$, the result follows from the bounds
on the scaled and cut-off outgoing resolvents.
\end{proof}

\begin{proof}[Proof of Theorem \ref{thm:scaledbound}]
Given $\newU\in H_0(\curl; \Omega)\times H(\curlt; \Omega)$, let $\data:= \cM_\theta(\omega)\newU$.
Arguing in a very similar way to in the proofs of Lemma \ref{lem:free} and Corollary \ref{c:main}, 
\beqs
(\mathcal{M}_\theta(\omega))^* = \mathsf P\mathsf J (\mathcal{M}_\theta(\omega)) \mathsf P\mathsf J 
\eeqs
(compare to \eqref{eq:dual2}), where 
\[
(\mathcal{M}_\theta(\omega))^*: H(\curlt;\Omega)\times H_0(\curl;\Omega) \to L^2(\Omega).
\]
Since $\mathsf P\mathsf J$ invertible,
arguing exactly as in the proof of Lemma \ref{lem:free},  
it is sufficient to prove the bound 
\beq\label{eq:scaledbound}
\| \newU\|_{L^2} \leq C\norm{\chi \cM_0^{-1}(\omega)\chi}_{L^2\to L^2}\| \data\|_{L^2}.
\eeq

The idea to do this is to write $\newU$ away from the obstacle using $\cM_{\theta,\fr}^{-1}(\omega)$   (which exists for sufficiently large $\omega$ by Lemma \ref{lem:free}) and near the obstacle using $\cM_0^{-1}(\omega)$.
Given $\chi \in \mathcal{C}^\infty_c(\mathcal B_{\Rstart};\R)$ with $\supp(1-\chi)\cap \Omega^c = \emptyset$ choose $\chi_j\in \mathcal{C}_c^\infty(\mathcal B_{\Rstart};\R)$, $j=0,1,2$, with 
$\supp(1-\chi_j)\cap\Omega^c=\emptyset$ and
 $\chi >\chi_2>\chi_1>\chi_0$, in the sense that $\supp(1-\chi)\cap \supp\chi_2=\emptyset$, etc. 
Given $\newU\in H_0(\curl; \Omega)\times H(\curlt; \Omega)$, let $\data:= \cM_\theta(\omega)\newU$ and  
 \beq\label{eq:newV}
 \newV:= \newU-(1-\chi_0) \cM^{-1}_{\theta, \fr}(\omega)\big((1-\chi_1)\data\big). 
 \eeq
 Following the idea above, our goal is to write $\newV$ in terms of $\cM_0^{-1}(\omega)$, using Theorem \ref{thm:agreement}. 
  Since $(1-\chi_0)(1-\chi_1)= 1-\chi_1$, 
 \begin{align}\nonumber
\cM_\theta(\omega)\newV
&= \data -(1-\chi_0)(1-\chi_1) \data + [\cM_\theta(\omega),\chi_0]\cM^{-1}_{\theta, \fr}(\omega)\big((1-\chi_1)\data\big)\\
&=\chi_1\data+[\cM_\theta(\omega),\chi_0]\cM^{-1}_{\theta, \fr}(\omega)\big((1-\chi_1)\data\big)=: \widetilde\data.
\label{eq:glue1}
    \end{align}
Observe that $\widetilde \data$ is compactly supported in $\mathcal B_{\Rstart}$; thus, by Lemma~\ref{lem:free},
\begin{equation}\label{eq:databound}
\norm{\widetilde \data}_{L^2}\le C\norm{\data}_{L^2}.
\end{equation}
By Theorem \ref{thm:agreement}, in $\mathcal B_{\Rstart}\cap \Omega$, $\newV= \cM_0^{-1}(\omega)\widetilde\data$ (we emphasise that since $\widetilde \data$ is compactly supported in $\mathcal B_{\Rstart}$, we only need agreement away from scaling as stated in Theorem \ref{thm:agreement}, as opposed to the later Corollary \ref{cor:agreement}).
By the support properties of $\chi$ and the $\chi_j$,  $\chi\widetilde\data = \widetilde\data$. Thus
\begin{equation}\label{eq:newVnear}
\norm{\chi \newV}_{L^2}
\le \norm{\chi \cM_0^{-1}(\omega)\chi}_{L^2\to L^2}
\norm{\widetilde \data}_{L^2}.
\end{equation}
We now bound $\newV$ away from the obstacle:~since  $(1-\chi_2)\widetilde \data={\mathbf 0}$,
\[
\cM_{\theta,\fr}(\omega)((1-\chi_2)\newV)
=-[\cM_\theta(\omega),\chi_2]\newV
\]
and then, by Lemma \ref{lem:free}, 
\begin{equation}\label{eq:newVfar}
\norm{(1-\chi_2)\newV}_{L^2}
\le C\norm \newV_{L^2(\supp\nabla\chi_2)}
\le C\norm{\chi\newV}_{L^2}
\le C\norm{\chi \cM_0^{-1}(\omega)\chi}_{L^2\to L^2}
\norm{\widetilde \data}_{L^2}.
\end{equation}
The combination of \eqref{eq:databound}, \eqref{eq:newVnear}, and \eqref{eq:newVfar} implies that 
$$
\| \newV\|_{L^2}\leq C\norm{\chi \cM_0^{-1}(\omega)\chi}_{L^2\to L^2} \norm{\data}_{L^2}.
$$
The bound \eqref{eq:scaledbound} then follows from combining this last bound with \eqref{eq:newV}, Lemma \ref{lem:free}, and the fact that $\norm{\chi \cM_0^{-1}(\omega)\chi}_{L^2\to L^2}\geq c$ (as discussed below Corollary \ref{c:main}, with reference to, e.g., \cite[\S1.4.1]{ChMoSp:23}).
 \end{proof}

\subsection{Estimates on the PML solution near the boundary}
We write the Maxwell PML problem \eqref{eq:PML} as 
\begin{equation*}
\cM_{\theta,\tr}(\omega)\newU
 =\begin{pmatrix}-\dataF\\\dataG\end{pmatrix} \text{ in } \Omega_\tr,
    \qquad \bnu\times \newE={\mathbf 0}\text{ on }\partial \Omega_\tr,
\end{equation*}
where $\newU=(\newE,\newH)$; i.e., $\cM_{\theta,\tr}(\omega): H_0(\curl; \Omega_\tr) \times H(\curlt;\Omega_\tr) \to L^2(\Omega_\tr)$.
Exactly as for the other complex-scaled operators
\beq\label{eq:dualPML}
(\cM_{\theta,\tr}(\omega))^*=\mathsf{PJ}(\cM_{\theta,\tr}(\omega))\mathsf{JP}.
\eeq

The following result, obtained by integration by parts, is a Maxwell analogue of the Helmholtz result \cite[Lemma 4.4]{GLS2}.

\begin{lemma}[Estimate on the PML solution near the boundary]\label{lem:absorption}
For every $\varepsilon\in(0,\pi/4)$, there exists $C>0$
such that the following is true for all $\theta\in (\varepsilon, \pi/2-\varepsilon)$, all $\omega>0$, and every 
admissible radial PML truncation.
If $\newU= (\newE,\newH)\in H(\curlt;\Omega_{\tr})^2$ is supported in $\{ |\bx|> \Rlin\}$ 
with $\bnu\times \newE={\mathbf 0}$ on $\partial\Omega_\tr\setminus\partial\Omega$, then 
\begin{equation}\label{eq:ibps}
 \norm{\newU}_{L^2}\le C\omega^{-1}
 \norm{\cM_{\theta,\tr}(\omega)\newU}_{L^2}.
\end{equation}
In addition, 
if $\newU'= (\newE',\newH')\in H(\curlt;\Omega_{\tr})^2$ is supported in $\{ |\bx|> \Rlin\}$ 
with $\bnu\times \newH'={\mathbf 0}$ on $\partial\Omega_\tr\setminus\partial\Omega$, then 
\begin{equation*}
 \norm{\newU'}_{L^2}\le C\omega^{-1}
 \norm{\cM_{\theta,\tr}(\omega)^*\newU'}_{L^2}.
\end{equation*}
\end{lemma}
\begin{proof}
Let  $(\newF,\newG):= \cM_{\theta,\tr}(\omega)\newU$. 
By integration by parts/Green's identity (which is valid on a Lipschitz domain by, e.g., \cite[Theorem 3.31]{Mo:03}) and the PEC boundary condition for $\newE$, 
\begin{equation}\label{eq:Green0}
 \langle\curl \newE,\newH\rangle_{\Omega_{\tr}}-\langle \newE ,\curl \newH\rangle_{\Omega_{\tr}}
 =\langle\bnu\times \newE,\newH\rangle_{\partial\Omega_\tr\setminus\partial\Omega}=0.
\end{equation}
By \eqref{eq:outerM}, 
$M_\theta=(1+i\tan\theta)I$ on $\supp \newU$ so that 
$\curl \newE=i\omega (1+i\tan\theta) \newH+\newF$ and 
$\curl \newH=-i\omega (1+i\tan\theta) \newE+\newG$. Substituting these into \eqref{eq:Green0}  and taking real parts, we find that
\begin{equation}\label{eq:energy}
 \omega (\tan\theta)
 (\norm{\newE}_{L^2}^2+\norm{\newH}_{L^2}^2)
=\Re \Big(
\langle \newF,\newH\rangle_{\Omega_\tr}- \langle \newE, \newG\rangle_{\Omega_\tr}\Big).
\end{equation}
The result \eqref{eq:ibps} then follows from the Cauchy--Schwarz inequality.
For the adjoint problem the argument is essentially identical.
\end{proof}

\begin{lemma}[Iterated boundary estimate for radial PML]\label{lem:iteration}
Given $\varepsilon\in(0,\pi/4)$,and integer $N\ge1$, and $R_*\in (\Rlin,\Rtr)$, 
there exists
$C>0$,
such that the following is true: For all $\theta\in (\varepsilon,\pi/2-\varepsilon)$,
all $\omega\ge1$, and every admission radial PML truncation,
if $\newU\in H_0(\curl;\Omega_{\tr})\times H(\curlt;\Omega_{\tr})$
then 
\begin{equation}\label{eq:iteration}
 \norm{\newU}_{L^2(\Omega_{\tr}\cap\{r>R_*\})}
 \le C\omega^{-1}\norm{\cM_{\theta,\tr}(\omega)\newU}_{L^2} 
 +C\omega^{-N}\norm{\newU}_{L^2}.
\end{equation}
In addition, the same bound holds for all 
$\newU' \in H(\curlt;\Omega_{\tr})\times H_0(\curl;\Omega_{\tr})$ with $\cM_{\theta,\tr}(\omega)$ replaced by $(\cM_{\theta,\tr}(\omega))^*$. 
\end{lemma}
\begin{proof}
Given $\Rlin$ and $R_*$, choose $\{a_j\}_{j=1}^N$ such that 
$\Rlin<a_0<a_1<\cdots<a_N:= R_*$. For $j=0,\ldots,N-1$, take a smooth radial cutoff $\zeta_j$ equal to
zero for $r\le a_j$ and one for $r\ge a_{j+1}$. Observe that $\zeta_j \newU$ satisfies the PEC boundary condition on $\partial\Omega_\tr$ 
and is supported in $\{|\bx|>\Rlin\}$. 
Lemma~\ref{lem:absorption} therefore applies, with the result that 
\[
\begin{aligned}
 \norm{\newU}_{L^2(\Omega_{\tr}\cap\{r>a_{j+1}\})}
 \le\norm{\zeta_j \newU}_{L^2}\le \frac{C_j}{\omega}\left(\norm{\cM_{\theta,\tr}(\omega)\newU}_{L^2}
   +\norm{\newU}_{L^2(\Omega_{\tr}\cap\{r>a_j\})}\right)
\end{aligned}
\]
(where the second term on the right-hand side comes from the commutator). The result \eqref{eq:iteration} then follows by iterating, and the result for the adjoint problem is proved in exactly the same way.
\end{proof}

\begin{remark}[The assumption that linear scaling is reached before the truncation boundary]
The integration by parts argument in Lemma \ref{lem:absorption} requires that there exists a neighbourhood of the truncation boundary such that 
 there exists $c_0>0$
\begin{equation}\label{eq:ImM}
\Im \big(M_\theta(\bx){\boldsymbol \xi}\cdot\overline{\boldsymbol \xi}\big)
 \ge c_0|{\boldsymbol \xi}|^2
 \quad\text{for all ${\boldsymbol \xi}\in\mathbb C^3$ and a.e.~$\bx$}.
\end{equation}
In Lemma \ref{lem:absorption} we achieve \eqref{eq:ImM} by putting the truncation boundary after linear scaling is reached, i.e., by taking $\Rtr>\Rlin$ in \eqref{eq:cart-boxes}, but we emphasise that we could rewrite Lemma \ref{lem:absorption}, and also the PML results of Theorems \ref{t:PMLinherit_intro} and \ref{t:exp_conv_intro} to involve earlier truncation under the assumption \eqref{eq:ImM}.

We note that for the scaling function $f(r) = (r-\Rstart)^n$ for $n\in \mathbb{Z}^+$ (commonly-used in numerical analysis; see, e.g., \cite[Page 3]{BrPa:08}) 
one can easily calculate that the matrix $\Im M_\theta$ is indefinite for small $r-\Rstart$; i.e., reformulating our PML results as outlined above would not allow truncation arbitrarily close to $\Rstart$.
Interestingly, the Helmholtz-analogue of the integration by parts result of Lemma \ref{lem:absorption} holds, in contrast, for truncation arbitrarily close to $\Rstart$; see \cite[Lemma 4.4]{GLS2}.
%
\end{remark} 

\begin{lemma}[Estimate near the boundary of a Cartesian PML]\label{lem:cart-boundary}
Given the Cartesian scaling in \eqref{eq:scaling}, $R>\Rstart$, $\varepsilon\in(0,\pi/4)$ and $C_0,N>0$,
there exist $C,\omega_0>0$ such that the following holds for every admissible
truncation with $\Rtr>R$ and every
$\psi\in \mathcal{C}^\infty(\overline{D_\tr};\R)$ satisfying
\[
 \supp\psi\cap\overline{\mathcal B_R}=\emptyset,\qquad
 \max_{|\alpha|\leq2}\|\partial^\alpha\psi\|_{L^\infty(D_\tr)}\leq C_0:
\]
For all $\omega\ge\omega_0$, $\theta\in(\varepsilon,\pi/2-\varepsilon)$, and $\newU\in H_0(\curl;\Omega_\tr)\times H(\curlt;\Omega_\tr)$,
\begin{equation}\label{eq:cart-boundary}
 \|\psi\newU\|_{L^2(\Omega_\tr)}
 \le C\big(\|\cM_{\theta,\tr}(\omega)\newU\|_{L^2(\Omega_\tr)}
                 +\omega^{-N}\|\newU\|_{L^2(\Omega_\tr)}\big).
\end{equation}
The same estimate holds for the adjoint on
$H(\curlt;\Omega_\tr)\times H_0(\curl;\Omega_\tr)$.
\end{lemma}

The idea of the proof of Lemma \ref{lem:cart-boundary} is to reflect across the truncation boundary, obtain a vector Helmholtz equation, and then use the Helmholtz analogue of Lemma \ref{lem:cart-boundary}, namely \cite[Lemma 5.1]{AGS3}. 
To do the first step of this, we use the following result.

\begin{lemma}[Reflection across the boundary of a Cartesian PML]
\label{lem:cart-reflection}
Given a Cartesian scaling in \eqref{eq:scaling} and an admissible
truncation with $\Rtr>\Rlin+\varepsilon$, let
\[
 V:=\mathcal B_{\Rtr+\varepsilon/2}
       \setminus\overline{\mathcal B_{\Rstart}}.
\]
Given $\omega>0$, $\theta\in(0,\pi/2)$, and
$(\newE,\newH)\in H_0(\curl;\Omega_\tr)\times H(\curlt;\Omega_\tr)$,
let
\[
 (\newF,\newG):=\cM_{\theta,\tr}(\omega)(\newE,\newH).
\]
The restrictions of the fields and data to $V\cap \Omega_\tr$ have
extensions to $V$, with
$\widetilde{\bE},\widetilde{\bH}\in H(\curlt;V)$ and
$\widetilde{\newF},\widetilde{\newG}\in L^2(V)$, satisfying
\[
 \curl\widetilde{\bE}-i\omega M_\theta\widetilde{\bH}
   =\widetilde{\newF}\quad\text{ and }\quad
 \curl\widetilde{\bH}+i\omega M_\theta\widetilde{\bE}
   =\widetilde{\newG}
 \quad\text{in }V.
\]
\end{lemma}

\begin{proof}
For a face $x_j=\pm R_{{\rm tr},j}$, let $\brho$ be reflection in the
face, so that $D\brho=I-2\mathbf{e}_j\mathbf{e}_j^T$. Extend the fields and data by
 \begin{align}\label{eq:reflection1}
 \widetilde{\bE}(\brho(\bx))&:=-(D\brho)\newE(\bx), &
 \widetilde{\bH}(\brho(\bx))&:= (D\brho)\newH(\bx),\\ \nonumber
 \widetilde{\newF}(\brho(\bx))&:= (D\brho)\newF(\bx), &
 \widetilde{\newG}(\brho(\bx))&:=-(D\brho)\newG(\bx).
 \end{align}

We first show that the extended fields are in $H(\curl)$ across the
face. Let $\Sigma$ denote the face and let the unit normal vector $\bn$ point from the
original side $\Omega_-$ to the reflected side $\Omega_+$. By Green's
identity/integration by parts (see, e.g., \cite[Theorem 3.29]{Mo:03}),
\[
 \langle\curlt\bu,\bv\rangle
 =\int_{\Omega_-}(\curlt\bu_-)\cdot\bv
  +\int_{\Omega_+}(\curlt\bu_+)\cdot\bv
  +\big\langle\bn\times(\bu_+-\bu_-),\bv\big\rangle_\Sigma
\]
for every smooth $\bv$ compactly supported in the strip
away from the other faces. 
Therefore a piecewise $H(\curl)$ function is globally $H(\curl)$ if an only if its tangential traces match.
Since $D\brho\,\btau=\btau$ for every vector
$\btau$ tangent to the face and $D\brho$ is symmetric,
$\btau\cdot(D\brho)\bv=((D\brho)\btau)\cdot \bv=\btau\cdot \bv$.
Thus $\btau\cdot \widetilde{\bH}(\brho(\bx)) = \btau\cdot \widetilde{\bH}(\bx)$ and 
$\btau\cdot \widetilde{\bE}(\brho(\bx)) = -\btau\cdot \widetilde{\bE}(\bx)=0$ by the PEC boundary condition; hence the extended fields are both in $H(\curl)$.

We now claim that
\beq\label{eq:reflect_curl}
 \curlt\big((D\brho)(\bv\circ\brho)\big)
 =-(D\brho)\big((\curlt \bv)\circ\brho\big).
\eeq
To see this, without loss of generality, consider the face $x_1=a$. Here
$\brho(\bx)=(2a-x_1,x_2,x_3)$ and
$\bw:=(D\brho)(\bv\circ\brho)=(-v_1,v_2,v_3)\circ\brho$. By the chain rule,
\[
 \begin{aligned}
 (\curlt \bw)_1
 &=\partial_2w_3-\partial_3w_2
   =(\partial_2v_3-\partial_3v_2)\circ\brho
   =(\curlt \bv)_1\circ\brho,\\
 (\curlt \bw)_2
 &=\partial_3w_1-\partial_1w_3
   =(-\partial_3v_1+\partial_1v_3)\circ\brho
   =-(\curlt \bv)_2\circ\brho.
 \end{aligned}
\]
Similarly, $(\curlt \bw)_3=-(\curlt \bv)_3\circ\brho$. Since
$\operatorname{diag}(1,-1,-1)=-D\brho$, this proves \eqref{eq:reflect_curl}.

Let $\bx$ lie in the original strip and let $\by=\brho(\bx)$. By \eqref{eq:reflection1}, \eqref{eq:reflect_curl} and the fact that
$\brho^{-1}=\brho$, 
\[
 (\curlt\widetilde{\bE})(\by)=(D\brho)(\curlt\newE)(\bx),
 \qquad
 (\curlt\widetilde{\bH})(\by)=-(D\brho)(\curlt\newH)(\bx).
\]
Since $\Rtr>\Rlin+\varepsilon$, $f'_j=1$ on both sides of
the face throughout the strip of width $\varepsilon/2$ on each side. Therefore, since  
reflection
changes only the $j$th coordinate,
all entries of $D\Phi_\theta(\bx)$ are unchanged by reflection and thus 
 $M_\theta(\brho(\bx))=M_\theta(\bx)$ by \eqref{eq:Mtheta}. Furthermore,
$M_\theta(\bx)$ and $D\brho$ commute since they are both diagonal in the Cartesian basis.
Thus
\[
 \begin{aligned}
 (\curlt\widetilde{\bE})(\by)-i\omega M_\theta(\by)\widetilde{\bH}(\by)
 &=(D\brho)(\curlt\newE)(\bx)
   -i\omega M_\theta(\by)(D\brho)\newH(\bx)\\
 &=(D\brho)\big((\curlt\newE)(\bx)-i\omega M_\theta(\bx)\newH(\bx)\big)\\
 &=(D\brho)\newF(\bx)=\widetilde{\newF}(\by);
 \end{aligned}
\]
the second equation follows similarly.
Therefore, the equations hold on each side and -- by the matching tangential
traces -- across the face (in a distributional sense).

To go from the PDE being satisfied in  strips to it being satisfied in $V$, observe that at an edge or corner the reflections commute (since each changes a
different coordinate) and their Jacobians also commute (since they are diagonal); 
the extended fields and data are therefore independent of the order
of reflection. Applying Green's identity on each copy of the original strip and summing, we see that the
face terms cancel in pairs and there are no separate edge or corner
terms; the result that the equations hold (in a distributional sense) throughout $V$ then follows.
\end{proof}

\begin{proof}[Proof of Lemma \ref{lem:cart-boundary}]
Given $\newU\in H_0(\curl;\Omega_\tr)\times H(\curlt;\Omega_\tr)$, let 
$(\newF,\newG):=\cM_{\theta,\tr}(\omega)\newU$ and
extend the fields and data to $V$ by Lemma~\ref{lem:cart-reflection}.
We now undo the transformations \eqref{eq:pullbackfields} and \eqref{eq:transformed-sources} on
$V$, and write $\mathsf E,\mathsf H,\mathsf F,\mathsf G$ for the
resulting fields and data. 
Since the Helmholtz result \cite{AGS3} is written using semiclassical Sobolev spaces \eqref{eq:sobolev_def}, we write 
 $h=\omega^{-1}$ 
 and
$P_h=-h^2\Delta_\theta-1$.
Then, similar to \eqref{eq:Epot} and \eqref{eq:Hpot},
 \begin{align}\nonumber
 P_h\mathsf E&=h\big(h\curl_\theta\mathsf F+i\mathsf G
                  +ih^2\nabla_\theta\operatorname{div}_\theta\mathsf G\big),\\
 P_h\mathsf H&=h\big(h\curl_\theta\mathsf G-i\mathsf F
                  -ih^2\nabla_\theta\operatorname{div}_\theta\mathsf F\big),
                  \label{eq:cart-scalar}
 \end{align}
so that given $\eta\in \mathcal{C}_c^\infty(V)$ there exists $C>0$ such that for $u$ any one of the components of $\mathsf E$ or $\mathsf H$
\begin{equation}\label{eq:reflection2}
 \|\eta P_hu\|_{H_h^{-2}(\R^3)}
 \leq Ch\big(\|\mathsf F\|_{L^2(V)}+\|\mathsf G\|_{L^2(V)}\big)
\end{equation}
Then, by \cite[Lemma 5.1]{AGS3},
\[
 \|\psi u\|_{L^2(V\cap D_\tr)}
 \leq Ch^{-1}\|\eta P_hu\|_{H_h^{-2}(\R^3)}
       +C_Nh^N\|u\|_{L^2(V)}
\]
(where we have chosen $\eta$ to be equal to one near the spatial projections of the parts of the flow used in the propagation argument, with derivative bounds independent of
$\Rtr$). We have therefore proven \eqref{eq:cart-boundary}; the adjoint estimate follows from
\eqref{eq:dualPML}.
\end{proof}

\subsection{Proof of Theorem \ref{t:PMLinherit_intro}}

The following is a generalization of Theorem \ref{t:PMLinherit_intro}.
To state this, we use the notation that, for $\newU=(\newE,\newH)$,
\beq\label{eq:weightedNorm}
\|\newU\|_{H_\omega(\curl;D)} := \omega^{-1} \|\curl\newE\|_{L^2(D)}+\omega^{-1}\|\curl\newH\|_{L^2(D)} + \|\newE\|_{L^2(D)}+\|\newH\|_{L^2(D)}.
\eeq

The following result  is the Maxwell analogue of the Helmholtz result \cite[Theorem 1.6]{GLS2}.

\begin{theorem}[The PML resolvent inherits the resolvent bound]\label{t:PMLinherit}
Suppose there exist $\mathcal{J} \subset (0,\infty)$ and $M\ge0$ such that given $\chi \in \mathcal{C}^\infty_c(\R^3;\R)$ there exists $C_0>0$ such that 
\begin{equation}\label{eq:polynomial}
 \norm{\chi \cM_0^{-1}(\omega)\chi}_{L^2\to L^2}
 \le C_0\omega^M,\qquad\omega\in\mathcal J.
\end{equation}
Given 
either scaling in \eqref{eq:scaling}, $\varepsilon\in(0,\pi/4)$, 
and $\chi\in \mathcal{C}_c^\infty(\mathcal B_{\Rstart};\R)$ with $\supp(1-\chi)\cap \Omega^c = \emptyset$,
there exist $C,\omega_0>0$
such that, for every admissible truncation, all $\theta\in (\varepsilon,\pi/2-\varepsilon)$
and all $\omega\in\mathcal J\cap[\omega_0,\infty)$,
$\cM_{\theta,\tr}(\omega): H_0(\curl; \Omega_\tr) \times H(\curlt;\Omega_\tr) \to L^2(\Omega_\tr)$ is invertible with 
\begin{equation}\label{eq:trbound}
 \norm{\cM_{\theta,\tr}^{-1}(\omega)}_{L^2(\Omega_\tr)\to H_\omega(\curl;\Omega_{\tr})}
 \le C\norm{\chi \cM_0^{-1}(\omega)\chi}_{L^2\to L^2}.
\end{equation}
\end{theorem}
\begin{proof}
We first observe that it is sufficient to prove the $L^2\to L^2$ bound, since control of the curl terms follows from the PDE (just as in the proof of Corollary \ref{c:main}).
Furthermore, just as in the proof of Theorem \ref{thm:scaledbound}, 
it is sufficient to prove 
\beq\label{eq:scaledbound2}
\| \newU\|_{L^2} \leq C\norm{\chi \cM_0^{-1}(\omega)\chi}_{L^2\to L^2}\| \cM_{\theta,\tr}(\omega)\newU\|_{L^2}
\eeq
for all $\newU\in H_0(\curl;\Omega_\tr)\times H(\curlt;\Omega_\tr)$.

Fix an integer $N>M$ and take $R=\Rlin+\varepsilon/3$. 
Since the truncation is admissible $\Rlin+\varepsilon<\Rtr$. 
Choose
$\zeta\in \mathcal{C}_c^\infty(\mathcal B_{\Rlin+2\varepsilon/3};[0,1])$ equal to one
near $\overline{\mathcal B_R}$, and $\psi\in \mathcal{C}^\infty(\R^3;[0,1])$
supported away from $\overline{\mathcal B_R}$ and equal to one near
$\supp(1-\zeta)$; observe that 
cutoffs are then independent of the truncation.
The plan is to bound $ \|\newU\|_{L^2(\Omega_\tr)}$ via bounding $\|\zeta\newU\|_{L^2(\Omega_\tr)}$ and $ \|\psi\newU\|_{L^2(\Omega_\tr)}$ separately (since $\psi\equiv 1$ on $\supp(1-\zeta)$).

We claim that for both scalings 
\begin{equation}\label{eq:claimSunday}
 \|\psi\newU\|_{L^2(\Omega_\tr)}
 \le C_N\big(\|\data\|_{L^2(\Omega_\tr)}
                  +\omega^{-N}\|\newU\|_{L^2(\Omega_\tr)}\big).
\end{equation}
For radial scaling \eqref{eq:claimSunday} inequality follows from Lemma~\ref{lem:iteration} with
$\Rlin<a_0<\cdots<a_N=R$, since $\supp\psi\subset\{r>R\}$ and
$\omega\geq1$. For Cartesian scaling \eqref{eq:claimSunday} is just \eqref{eq:cart-boundary} (the fact that $\supp\zeta$ is fixed independent of the truncation implies that $\psi$ satisfies the cutoff hypothesis of
Lemma~\ref{lem:cart-boundary} with the same $C_0$ for every admissible truncation).

With $\zeta\newU$ extended by zero through the truncation boundary,
\[
 \cM_\theta(\omega)(\zeta\newU)
 =\zeta\data+[\cM_\theta(\omega),\zeta]\newU .
\]
We now apply Theorem~\ref{thm:scaledbound} with a cutoff
$\chi_0\in \mathcal{C}_c^\infty(\mathcal B_{\Rstart};[0,1])$ equal to one near
$\Omega^c$ and supported where $\chi\equiv 1$. Since $\chi_0\chi=\chi_0$,
$\|\chi_0\cM_0^{-1}(\omega)\chi_0\|_{L^2\to L^2}\leq \|\chi\cM_0^{-1}(\omega)\chi\|_{L^2\to L^2}$.
Since $\psi\equiv 1$ on $\supp \nabla \zeta$,
\begin{equation}\label{eq:Sunday2}
 \|\zeta\newU\|_{L^2}\leq C \|\chi\cM_0^{-1}(\omega)\chi\|_{L^2\to L^2}
             \big(\|\data\|_{L^2}+\|\psi\newU\|_{L^2}\big).
\end{equation}
Combining \eqref{eq:claimSunday}, \eqref{eq:Sunday2}, the bound 
$\|\chi\cM_0^{-1}(\omega)\chi\|_{L^2\to L^2}\geq c>0$, and \eqref{eq:claimSunday}, we obtain 
\[
 \|\newU\|_{L^2}\leq C \|\chi\cM_0^{-1}(\omega)\chi\|_{L^2\to L^2}\|\data\|_{L^2}
          + C_N \|\chi\cM_0^{-1}(\omega)\chi\|_{L^2\to L^2}\omega^{-N}\|\newU\|_{L^2}.
\]
By \eqref{eq:polynomial} and $N>M$, the last term can be absorbed into the
left-hand side for sufficiently large $\omega\in\mathcal J$; we have therefore proved \eqref{eq:scaledbound2} and the proof is complete.
\end{proof}

\subsection{Proof of Theorem \ref{t:exp_conv_intro}}

\begin{lemma}[Decay of the free complex-scaled Maxwell resolvent]\label{lem:decay}
Fix either scaling in \eqref{eq:scaling} and $\delta_0>0$ with
$\Rstart+\delta_0<\Rlin$. In the radial case take $\delta_0$ small enough
that $f(s)\leq s$ for $\Rstart\leq s\leq\Rstart+\delta_0$
(such a $\delta_0$ exists since $f(R_1)=0$ and
$R_1 > 0$).

There exists $c_*>0$ -- with $c_*=1/2$ for radial scaling -- such that,
given $\varepsilon\in(0,\pi/4)$, there exist $C,\omega_0>0$ such that the 
following holds. For every admissible truncation, all
$\chi_1,\chi_2\in \mathcal{C}_c^\infty(\R^3;\R)$ with $\|\chi_j\|_{L^\infty}\leq1$ and
\[
 \supp\chi_1\Subset\mathcal B_{\Rstart+\delta_0},\qquad
 \supp\chi_2\Subset\mathcal B_{\Rtr}\setminus\overline{\mathcal B_{\Rlin}},
\]
all $\theta\in(\varepsilon,\pi/2-\varepsilon)$
and all $\omega\geq\omega_0$,
\begin{equation}\label{eq:kernelestimate}
 \norm{\chi_2\cM_{\theta,\fr}^{-1}(\omega)\chi_1}_{L^2\to L^2}
 \leq C\omega\exp\big(-c_*\omega\tan\theta\,
            \operatorname{dist}(\supp\chi_1,\supp\chi_2)\big).
\end{equation}
\end{lemma}

\begin{proof}
By 
\cite[Definition 4.34]{dyatlov2019mathematical}, the free
scaled Helmholtz resolvent can be written as 
\[
\big((-\Delta_\theta-\omega^2)^{-1}\newF\big)(\bx)= \int_{\R^3} 
 G_\theta(\omega)(\bx,\by) \newF(\by)\dd \by 
\]
where 
\beq\label{eq:HelmholtzFund}
 G_\theta(\omega)(\bx,\by) =J_\theta(\by)\frac{e^{i\omega d_\theta(\bx,\by)}}{4\pi d_\theta(\bx,\by)}
\eeq
and
\begin{equation}\label{eq:complexphase}
 d_\theta(\bx,\by)=
 \Big(\sum_{j=1}^3(\Phi_{\theta,j}(\bx)-\Phi_{\theta,j}(\by))^2\Big)^{1/2},
 \qquad \operatorname{Re}d_\theta(\bx,\by)>0.
\end{equation}
Strictly speaking, \cite[Definition 4.34]{dyatlov2019mathematical} considers smooth scalings $f$; the result for $f\in C^3$ (indeed, $f\in C^2$, since only second derivatives of $f$ appear in $\Delta_\theta$) follows by approximation by smooth profiles and then using the fact that the resulting approximation of 
$G_\theta(\omega)(\bx,\by)$ converges  uniformly on
$\supp\chi_2\times\supp\chi_1$ along with Theorem \ref{thm:GLS} with $s=2$.

We first establish for both scalings that, for $\bx\in\supp\chi_2$ and $\by\in\supp\chi_1$,
\begin{equation}\label{eq:phase-lower}
 \Im d_\theta(\bx,\by)\geq c_*(\tan\theta)|\bx-\by|.
\end{equation}
By 
\cite[Lemma 3.7]{AGS3}, for ${\mathbf a},{\mathbf b}\in\R^3$ with
${\mathbf a}\ne0$ and ${\mathbf a}\cdot {\mathbf b}\ge0$, 
\begin{equation}\label{eq:AGS3}
 \operatorname{Im}\bigg(\sum_{j=1}^3(a_j+ib_j)^2\bigg)^{1/2}
 \ge \frac{{\mathbf a}\cdot {\mathbf b}}{|{\mathbf a}|}.
\end{equation}
For radial scaling, since $|\bx|>\Rlin$, we have $f(|\bx|)=|\bx|$, and \eqref{eq:scaling} gives that
\[
 \Phi_\theta(\bx)-\Phi_\theta(\by)
 =(\bx-\by)+i\tan\theta\left(\bx-\frac{f(|\by|)}{|\by|}\by\right)
\]
(here $f(|\by|)/|\by|$ is understood to be zero at $\by={\mathbf 0}$, since $f$ vanishes
near the origin). By \eqref{eq:radialprofile} and the choice of $\delta_0$,
$0\leq f(|\by|)/|\by|\leq1$. 

We apply \eqref{eq:AGS3} with ${\mathbf a}=\bx-\by$ and ${\mathbf b}=(\tan\theta)(\bx-(f(|\by|)/|\by|)\by)$ with $\bx\in\supp\chi_2$ and $\by\in\supp\chi_1$. 
We now claim that 
 \begin{align}
  2(\bx-\by)\cdot\left(\bx-\frac{f(|\by|)}{|\by|}\by\right)  \geq |\bx-\by|^2;\label{eq:claim1}
 \end{align}
this inequality verifies the assumption that $a\cdot b\ge 0$.
To see \eqref{eq:claim1}, observe that 
\[
 2\left(\bx-\frac{f(|\by|)}{|\by|}\by\right)
 =\left(1+\frac{f(|\by|)}{|\by|}\right)(\bx-\by)
  +\left(1-\frac{f(|\by|)}{|\by|}\right)(\bx+\by)
\]
so that
\[
  2(\bx-\by)\cdot\left(\bx-\frac{f(|\by|)}{|\by|}\by\right)
  = \left(1+\frac{f(|\by|)}{|\by|}\right)|\bx-\by|^2  + \left(1-\frac{f(|\by|)}{|\by|}\right)(|\bx|^2-|\by|^2).
\]
Since $|\bx|>|\by|$ and $f(|\by|)/|\by|\leq 1$, \eqref{eq:claim1} follows.
Therefore, by \eqref{eq:AGS3}
\begin{equation*}
 \operatorname{Im}d_\theta(\bx,\by)
 \geq \frac{\tan\theta}{|\bx-\by|}
      (\bx-\by)\cdot\left(\bx-\frac{f(|\by|)}{|\by|}\by\right)
 \geq \frac12(\tan\theta)|\bx-\by| .
\end{equation*}

For Cartesian scaling, let $\bx\in\overline{\mathcal B_{\Rtr}}\setminus\mathcal B_{\Rlin}$ and
$\by\in\overline{\mathcal B_{\Rstart+\delta_0}}$. 
We argue in a similar way to the proof of 
\cite[Lemma 3.6]{AGS3}; the difference is that there $\supp\chi_1$ cannot enter the scaling region, whereas here we allow this. 
We apply the inequality \eqref{eq:AGS3} with $a_j= x_j-y_j$ and $b_j= f_j(x_j)- f_j(y_j)$; observe that since $f_j$ is non-decreasing $a_j$ and $b_j$ have the same sign, so the assumption that ${\mathbf a}\cdot {\mathbf b}\geq 0$ is satisfied. Thus 
\begin{equation}\label{eq:MondayCart1}
\Im d_\theta(\bx,\by) \geq \frac{\tan \theta}{|\bx-\by|}
\sum_{j=1}^3(x_j-y_j)(f_j(x_j)-f_j(y_j)).
\end{equation}
Let $\bx\in\supp\chi_2$ and
$\by\in\supp\chi_1$. Since $\bx\notin\mathcal B_{\Rlin}$ and
$\by\in\mathcal B_{\Rstart+\delta_0}$, there exists $i$ such that
\begin{equation}\label{eq:MondayCart2}
 |x_i|\geq R_{{\rm lin},i}
 \quad\text{ and }\quad
 |x_i-y_i|\geq c|\bx-\by|,
\end{equation}
where $c>0$ depends only on the two fixed boxes.

Since $\Rstart+\delta_0<\Rlin$, the strict monotonicity of $f_j$
outside the unscaled interval and the identities
$f_j(\pm R_{{\rm lin},j})=\pm R_{{\rm lin},j}$ imply that
$|f_j(y_j)|<R_{{\rm lin},j}$ for $\by \in\supp \chi_2$. 
By compactness, there exists $\kappa<1$ such that
$|f_j(y_j)|\leq\kappa R_{{\rm lin},j}$ for all $j$ and for all $\by \in\supp \chi_2$. 
Then, since $|y_i|<R_{{\rm lin},i}\leq |x_i|$ and $f_i(x_i)=x_i$,
\[
 |f_i(x_i)-f_i(y_i)|
 = |x_i-f_i(y_i)|
 \geq (1-\kappa)|x_i|
 \geq \frac{1-\kappa}{2}|x_i-y_i|
\]
(where we have used the crude bound $|x_i-y_i|\leq |x_i|+ |y_i|\leq 2 |x_i|$ in the last step).

Keeping only the $i$th term in the right-hand side of \eqref{eq:MondayCart1} and using that its two factors have
the same sign, we have
\[
 \Im d_\theta(\bx,\by)
 \geq \frac{\tan\theta}{|\bx-\by|}
       \frac{1-\kappa}{2}|x_i-y_i|^2
 \geq \frac{c^2(1-\kappa)}{2}(\tan\theta)|\bx-\by|,
\]
which proves \eqref{eq:phase-lower} with $c_*=c^2(1-\kappa)/2$ (which is crucially independent of $\Rtr$).

Having proved \eqref{eq:phase-lower}, we now prove the result \eqref{eq:kernelestimate}. 
The facts that (i) $D\Phi_\theta$ is uniformly bounded above and (ii) $|\bx-\by|$ is uniformly bounded below imply that the 
the first two
derivatives of $\Phi_\theta$ -- and hence of $d_\theta$ -- are uniformly bounded.
The combination of this with \eqref{eq:phase-lower} and \eqref{eq:HelmholtzFund} shows that, for $|\alpha|\leq2$,
\begin{equation}\label{eq:kernelbound}
 |\partial_\bx^\alpha G_\theta(\omega)(\bx,\by)|
 \leq \frac{C(1+\omega)^{|\alpha|}}{|\bx-\by|}
             \exp\big(-c_*\omega\tan\theta\,|\bx-\by|\big).
\end{equation}
We now show that  this kernel bound implies \eqref{eq:kernelestimate}; we need to be slightly careful, since the 
$\chi_2$ can occupy an annulus of arbitrarily large volume as $R_\tr$ increases, so we do not want the volume of $\supp \chi_2$ to appear in the estimate.
By the Cauchy--Schwarz inequality in $\by$, \eqref{eq:kernelbound}, and
$\|\chi_j\|_\infty\leq 1$, for $|\alpha|\leq 2$,
\begin{align}\nonumber
 &\|\chi_2\partial^\alpha(-\Delta_\theta-\omega^2)^{-1}(\chi_1 g)\|_{L^2}^2\\
 &\qquad\leq C(1+\omega)^{2|\alpha|}\|g\|_{L^2}^2
 \int_{\supp\chi_1}\int_{\supp\chi_2}
 \frac{\exp\big(-2c_*\omega\tan\theta\,|\bx-\by|\big)}{|\bx-\by|^2}\dd \bx\dd\by.
 \label{eq:MondayCart3}
\end{align}
In spherical coordinates centred at $\by$, 
\[
\begin{aligned}
 \int_{\supp\chi_2}
 \frac{\exp\big(-2c_*\omega\tan\theta\,|\bx-\by|\big)}{|\bx-\by|^2}\dd \bx
 &\leq 4\pi\int_{\operatorname{dist}(\supp\chi_1,\supp\chi_2)}^\infty
       \exp\big(-2c_*\omega\tan\theta\,r\big)\dd r\\
 &\hspace{-0.5cm}= \frac{2\pi}{c_*\omega\tan\theta}
    \exp\big(-2c_*\omega\tan\theta\,
               \operatorname{dist}(\supp\chi_1,\supp\chi_2)\big)\\
  &\hspace{-0.5cm}\leq  \frac{2\pi}{c_*\omega\tan\varepsilon}
    \exp\big(-2c_*\omega\tan\theta\,
               \operatorname{dist}(\supp\chi_1,\supp\chi_2)\big).
\end{aligned}
\]
Observe that the integral in $\by$ in \eqref{eq:MondayCart3} contributes at most
$|\mathcal B_{\Rstart+\delta_0}|$, which is independent of
$\Rtr$. Thus, for $|\alpha|\leq 2$,
\[
\begin{aligned}
 &\|\chi_2\partial^\alpha(-\Delta_\theta-\omega^2)^{-1}(\chi_1 g)\|_{L^2}\\
 &\qquad\leq C(1+\omega)^{|\alpha|}
 \exp\big(-c_*\omega\tan\theta\,
            \operatorname{dist}(\supp\chi_1,\supp\chi_2)\big)\|g\|_{L^2},
\end{aligned}
\]
with $C$ independent of $R_\tr$.  The result then follows by 
using this last bound in 
\eqref{eq:Epot} and \eqref{eq:Hpot} and observing 
that the zeroth-order terms on the right-hand sides of \eqref{eq:Epot} and \eqref{eq:Hpot} have a factor of $\omega$, the
second-order terms have a  factor of $\omega^{-1}$, and the transformations in \eqref{eq:pullbackfields} are $L^2\to L^2$ uniformly bounded by
Lemma~\ref{lem:scaled-coefficients}(ii).
\end{proof}

The following is a generalization of Theorem \ref{t:exp_conv_intro}; the statement uses the weighted $H(\curl)$ norm introduced in \eqref{eq:weightedNorm}.

\begin{theorem}[The PML error is exponentially small]\label{t:exp_conv}
Suppose there exist $\mathcal J\subset(0,\infty)$ and $M\geq0$ such that,
given $\chi\in \mathcal{C}_c^\infty(\R^3;\R)$, there exists $C_0>0$ such that the
polynomial resolvent estimate \eqref{eq:polynomial} holds.

Given either scaling in
\eqref{eq:scaling} and $\varepsilon\in(0,\pi/4)$, 
let $c_*$ be as in Lemma~\ref{lem:decay}.
Given $0<c<c_*$, there exist $C,\omega_0>0$ such that, for every admissible
truncation, all $\theta\in(\varepsilon,\pi/2-\varepsilon)$, and all
$\omega\in\mathcal J\cap[\omega_0,\infty)$,
\[
 \begin{aligned}
 &\norm{\cM_{\theta,\tr}^{-1}(\omega)-\cM_0^{-1}(\omega)}
 _{L^2(\mathcal B_{\Rstart}\cap\Omega)\to H_\omega(\curl;\mathcal B_{\Rstart}\cap\Omega)}
 \\
 &\qquad
 \le C\exp\big(-c\omega\tan\theta\,
             \operatorname{dist}(\overline{\mathcal B_{\Rstart}},\partial\mathcal B_{\Rtr})\big).
 \end{aligned}
\]
\end{theorem}

\begin{proof}
We argue in a similar way to in the proof of the Helmholtz result \cite[Theorem 2.1]{AGS3}.
Let $w:=\operatorname{dist}(\overline{\mathcal B_{\Rstart}},\partial\mathcal B_{\Rtr})$ ($w$ standing for ``width") and take $\delta_0$ as in Lemma~\ref{lem:decay}. Since $w>\varepsilon$,
we can choose $\delta,\eta>0$ such that
\beq\label{eq:fiddly1}
 \delta<\delta_0,\qquad \eta<\varepsilon,\qquad
 c_*(\eta+\delta)<(c_*-c)\varepsilon/2.
\eeq
We claim that it is sufficient to prove that
\begin{align}
 &\norm{\cM_{\theta,\tr}^{-1}(\omega)-\cM_\theta^{-1}(\omega)}
        _{L^2(\mathcal B_{\Rstart}\cap\Omega)\to H_\omega(\curlt ;\mathcal B_{\Rstart}\cap\Omega)}
 \nonumber\\
 &\qquad\leq C\omega^{1+2M}
\exp\big(-c_*\omega\tan\theta\,(w-\eta-\delta)\big).
 \label{eq:expDecay}
\end{align}
Indeed, 
by \eqref{eq:fiddly1},
$c_*(w-\eta-\delta)\geq cw+(c_*-c)\varepsilon/2$. Since
$\tan\theta\geq\tan\varepsilon$, 
$\omega^{1+2M}\exp( -\omega\tan\theta(c_*-c)\varepsilon/2 )\leq C$.
The result then follows from Corollary~\ref{cor:agreement} (noting that agreement of the resolvents in $L^2$ implies agreement of their 
distributional curls).

Let $\psi\in \mathcal{C}_c^\infty(\mathcal B_{\Rtr})$ be such that $\psi\equiv 1$ on
$\mathcal B_{\Rtr-\eta}$, $\psi\equiv 0$ outside $\mathcal B_{\Rtr-\eta/2}$, and 
$\|\nabla\psi\|_\infty\leq C/\eta$.
Let $\newF\in L^2(\Omega)$ vanish almost everywhere outside $\mathcal B_{\Rstart}$ and set $
\newU_\theta:= \cM_\theta^{-1}(\omega)\newF$ and $\newU_\tr := \cM_{\theta,\tr}^{-1}(\omega) \newF$.
Let $\mathscr{E}:= \psi \newU_\theta -\newU_\tr$; observe that 
$\mathscr{E}\in H_0(\curl;\Omega_\tr)\times H(\curlt;\Omega_\tr)$ and 
$\mathscr E=\newU_\theta-\newU_\tr$ on $\mathcal B_{\Rstart}\cap\Omega$.
Since $\psi\newF=\newF$,
\[
\cM_{\theta,\tr}(\omega)\mathscr{E} = [\cM_{\theta,\tr}(\omega), \psi]\newU_\theta =  [\cM_{\theta,\tr}(\omega), \psi]\phi\newU_\theta
\]
where $\phi\in \mathcal{C}^\infty(\R^3;\R)$ is such that $\phi\equiv 0$ on $\mathcal B_{\Rstart}$ and $\phi\equiv 1$ outside $\mathcal B_{\Rstart+\delta}$. 
Furthermore $\cM_{\theta,\fr}(\omega)(\phi \newU_\theta)= [\cM_{\theta,\fr}(\omega),\phi]\newU_\theta$ so that 
\[
\phi \newU_\theta= \cM_{\theta,\fr}^{-1}(\omega)[\cM_{\theta,\fr}(\omega),\phi]\newU_\theta.
\]
Therefore 
\beq\label{eq:turkey1}
\mathscr{E}= \cM_{\theta,\tr}^{-1}(\omega) [\cM_{\theta,\tr}(\omega), \psi] \cM_{\theta,\fr}^{-1}(\omega)[\cM_{\theta,\fr}(\omega),\phi]\newU_\theta
\eeq
so that, by \eqref{eq:polynomial} and Theorems~\ref{t:PMLinherit} and \ref{thm:scaledbound},
\begin{align}\label{eq:Monday1}
&\| \mathscr{E}\|_{H_\omega(\curl;\Omega_\tr)} \leq C \omega^{2M}
\big\|[\cM_{\theta,\tr}(\omega), \psi] \cM_{\theta,\fr}^{-1}(\omega)[\cM_{\theta,\fr}(\omega),\phi]\big\|_{L^2\to L^2} 
\|\newF\|_{L^2(\mathcal B_{\Rstart}\cap\Omega)}.
\end{align}
Recall that the two commutators act by cross product with $\nabla\psi$ and
$\nabla\phi$, respectively. The key point is that the supports of $\nabla\psi$ and $\nabla\phi$ lie in
$\overline{\mathcal B_{\Rtr-\eta/2}}\setminus\mathcal B_{\Rtr-\eta}$ and
$\overline{\mathcal B_{\Rstart+\delta}}\setminus\mathcal B_{\Rstart}$, respectively.
Thus
\[
 \operatorname{dist}(\supp\nabla\phi,\supp\nabla\psi)
 \geq \operatorname{dist}(\overline{\mathcal B_{\Rstart+\delta}},
                           \partial\mathcal B_{\Rtr-\eta})
 =w-\eta-\delta.
\]
Furthermore, 
by \eqref{eq:fiddly1} and the fact that $R_\tr >\Rlin + \varepsilon$, 
 the components of the two gradients satisfy the cutoff
support hypotheses of Lemma~\ref{lem:decay};
therefore, by  \eqref{eq:kernelestimate},
\begin{align}\nonumber
&\big\| [\cM_{\theta,\tr}(\omega), \psi] \cM_{\theta,\fr}^{-1}(\omega)[\cM_{\theta,\fr}(\omega),\phi]\big\|_{L^2\to L^2} \leq 
C \omega
\exp\big(-c_*\omega\tan\theta\,(w-\eta-\delta)\big).
 \nonumber
\end{align}
Inserting this in \eqref{eq:Monday1} and recalling that $\mathscr E=\newU_\theta-\newU_\tr$ on $\mathcal B_{\Rstart}\cap\Omega$,
we obtain \eqref{eq:expDecay} and the proof is complete.
\end{proof}

\appendix

\section{Black box assumptions}\label{s:black_box}

We first recall a standard vector calculus identity (Green's
first identity) that we use below; for a proof see for instance \cite[Section
2.8, (100)]{Ce:96} (see also \cite[(6.2)]{CoKr:19}).

\begin{lemma}\label{lemma:Green}
  For $\bu \in H^2$ and $\bv \in H^1$ compactly supported vector fields on a domain $D$ with boundary $\p D$
\be  \begin{aligned}\label{eq:Green}
    &\int_D (\nabla \times \bu)\cdot (\overline{\nabla \times \bv}) + (\nabla \cdot \bu )(\overline{\nabla \cdot \bv}) \dd x \\
    &\qquad= \int_D (-\Lap \bu ) \cdot \overline \bv \dd x+ \int _{\p D}\bn \cdot (\overline{\bv}\times (\nabla \times \bu) + \overline{\bv} (\nabla \cdot \bu))\dd S
  \end{aligned}\ee
  where $\bn$ is the outward unit normal to $\p D$. In particular:
  \begin{itemize}
    \item if $\bn \times \bv |_{\p D } = 0$ (i.e., $\bv$ has vanishing tangential trace) then the first boundary term vanishes;
    \item if $\bn \cdot \bv |_{\p D} = 0$ (i.e., $\bv$ has vanishing normal trace) then the second boundary term vanishes.
  \end{itemize}
\end{lemma}

Note that it is helpful in applications to use antisymmetry of the triple product
to write the penultimate term of \eqref{eq:Green} as $-\overline{\bv}
\cdot( \bn \times (\nabla \times \bu))$.

Now we prove that the self-adjoint realization of $-\Lap$ with absolute or relative boundary conditions satisfies the black-box hypotheses.

\begin{lemma}\label{lem:vainlem1}
Let $\mathcal H\coloneqq L^2(\Omega;\CC^3)$. For
$\#\in\{\mathrm{rel},\mathrm{abs}\}$, define
\begin{align}
  \mathcal D_{\mathrm{rel}}
  &\coloneqq
  \{\bu\in H^2(\Omega;\CC^3):
  \bn\times\bu|_\Gamma={\mathbf 0},\ 
  \nabla\cdot\bu|_\Gamma=0\},\\
  \mathcal D_{\mathrm{abs}}
  &\coloneqq
  \{\bu\in H^2(\Omega;\CC^3):
  \bn\cdot\bu|_\Gamma=0,\ 
  \bn\times(\nabla\times\bu)|_\Gamma={\mathbf 0}\}.
\end{align}
Let
\begin{align}
  P_\#:\mathcal D_\#\subset\mathcal H\longrightarrow\mathcal H,
  \qquad
  P_\#\bu\coloneqq-\Lap\bu.
\end{align}
Then $P_\#$ is nonnegative and self-adjoint.
\end{lemma}

\begin{proof}
We define the operators by means of their quadratic forms.  Let
\begin{align}
  V_{\mathrm{rel}}
  &\coloneqq
  \{\bu\in H^1(\Omega;\CC^3):
  \bn\times\bu|_\Gamma={\mathbf 0}\},\\
  V_{\mathrm{abs}}
  &\coloneqq
  \{\bu\in H^1(\Omega;\CC^3):
  \bn\cdot\bu|_\Gamma=0\}.
\end{align}
For each $\#\in\{\mathrm{rel},\mathrm{abs}\}$, define the
sesquilinear form
\begin{align}
  B_\#(\bu,\bv)
  \coloneqq
  (d\bu,d\bv)_{L^2}
  +
 (d^*\bu,d^*\bv)_{L^2},
  \qquad
  \bu,\bv\in V_\#.
\end{align}
Here we identify vector fields with $1$-forms, so that $d\bu$
corresponds to $\nabla\times\bu$ and $d^*\bu$ corresponds to
$-\nabla\cdot\bu$.  Equivalently,
\begin{align}
  B_\#(\bu,\bv)
  =
  \int_\Omega
  (\nabla\times\bu)\cdot\overline{\nabla\times\bv}
  +
  (\nabla\cdot\bu)\overline{(\nabla\cdot\bv)}\dd x .
\end{align}

The spaces $V_\#$ are dense in $\mathcal H$ and closed in
$H^1(\Omega;\CC^3)$.  The forms $B_\#$ are symmetric,
sesquilinear, and non-negative.  Moreover, the Gaffney inequality for
the relative and absolute boundary conditions gives
\begin{align}\label{eq:maxwell-estimate}
  \|\bu\|_{H^1}^2
  \leq
  C\left(
    \|\nabla\times\bu\|_{L^2}^2
    +
    \|\nabla\cdot\bu\|_{L^2}^2
    +
    \|\bu\|_{L^2}^2
  \right),
  \qquad
  \bu\in V_\#.
\end{align}
This follows by localizing
\cite[Chapter 5, Proposition 9.4]
{taylor1996partial} to a compact neighborhood of $\Gamma$ and using
the standard Euclidean estimate on the exterior end.  Consequently,
$B_\#$ is closed on $V_\#$, since the form norm
\begin{align}
  \|\bu\|_{B_\#}^2
  \coloneqq
  B_\#(\bu,\bu)+\|\bu\|_{L^2}^2
\end{align}
is equivalent to the $H^1$-norm on $V_\#$.

By the representation theorem for closed, densely defined,
non-negative symmetric forms
\cite[Chapter VI, Theorem 2.1]{kato1966perturbation}, there exists a
unique non-negative self-adjoint operator $\widetilde P_\#$ on
$\mathcal H$ such that $  \mathcal D(\widetilde P_\#)\subset V_\#$
and
\begin{align}\label{eq:form-representation}
  (\widetilde P_\#\bu,\bv)_{L^2}
  =
  B_\#(\bu,\bv),
  \qquad
  \bu\in\mathcal D(\widetilde P_\#),\quad
  \bv\in V_\#.
\end{align}
Moreover,
\begin{align}\label{eq:square-root-domain}
  \mathcal D(\widetilde P_\#^{1/2})
  =
  V_\#,
  \qquad
  \|\widetilde P_\#^{1/2}\bu\|_{L^2}^2
  =
  B_\#(\bu,\bu).
\end{align}

We now identify the operator domain.  First, suppose that
$\bu\in\mathcal D_\#$.  Green's formula (\Cref{lemma:Green}), initially with cutoffs at
infinity and then by density, gives
\begin{align}\label{eq:green-form-both}
  B_\#(\bu,\bv)
  &=
  (-\Lap\bu,\bv)_{L^2}
  +
  \int_\Gamma
  \bn\cdot
  \left(
    \overline{\bv}\times(\nabla\times\bu)
    +
    \overline{\bv}(\nabla\cdot\bu)
  \right)\dd S
\end{align}
for every $\bv\in V_\#$.

If $\#=\mathrm{rel}$, then $\bn\times\bv|_\Gamma={\mathbf 0}$, so $\bv$ is
normal at the boundary and
\begin{align}
  \bn\cdot
  \left(
    \overline{\bv}\times(\nabla\times\bu)
  \right)
  =0.
\end{align}
The remaining boundary term vanishes because
$\nabla\cdot\bu|_\Gamma=0$.

If $\#=\mathrm{abs}$, then $\bn\cdot\bv|_\Gamma=0$, so the second
boundary term vanishes.  Moreover,
\begin{align}
  \bn\cdot
  \left(
    \overline{\bv}\times(\nabla\times\bu)
  \right)
  =
  -\overline{\bv}\cdot
  \left(
    \bn\times(\nabla\times\bu)
  \right),
\end{align}
which vanishes because
$\bn\times(\nabla\times\bu)|_\Gamma=0$.  Thus, in either case,
\begin{align}
  B_\#(\bu,\bv)
  =
  (-\Lap\bu,\bv)_{L^2},
  \qquad
  \bv\in V_\#.
\end{align}
It follows from \eqref{eq:form-representation} that
\begin{align}
  \bu\in\mathcal D(\widetilde P_\#),
  \qquad
  \widetilde P_\#\bu=-\Lap\bu
\end{align}
so that $  \mathcal D_\# \subset \mathcal D(\widetilde P_\#).$

Conversely, let $\bu\in\mathcal D(\widetilde P_\#)$ and set $ \bf\coloneqq\widetilde P_\#\bu$.
Then
\begin{align}\label{eq:weak-hodge}
  B_\#(\bu,\bv)
  =
  (\bf,\bv)_{L^2},
  \qquad
  \bv\in V_\#.
\end{align}
Taking $\bv\in\mathcal C_c^\infty(\Omega;\CC^3)$ shows that $  -\Lap\bu=\bf$ in the sense of distributions. By standard interior elliptic regularity, $  \bu\in H^2_{\mathrm{loc}}(\Omega;\CC^3)$.

It remains to obtain regularity up to $\Gamma$.  Fix $\Rscat>0$ such that
the obstacle is contained in $B(0,\Rscat)$, write $ \Omega_R\coloneqq\Omega\cap B(0,R)$, 
and set   $M\coloneqq\Omega_{2\Rscat}$.
Choose $\chi\in\mathcal C_c^\infty(B(0,2\Rscat))$ such that
$\chi\equiv1$ on $B(0,\Rscat)$, and set $  \bw\coloneqq\chi\bu$.

On $M$, define
\begin{align}
  V_{\mathrm{rel}}(M)
  &\coloneqq
  \{\bv\in H^1(M;\CC^3):
  \bn_M\times\bv|_{\partial M}={\mathbf 0}\},\\
  V_{\mathrm{abs}}(M)
  &\coloneqq
  \{\bv\in H^1(M;\CC^3):
  \bn_M\cdot\bv|_{\partial M}=0\}.
\end{align}
Since $\bw$ vanishes near the boundary
$\partial B(0,2\Rscat)$, we have $\bw\in V_\#(M)$.

A standard commutator calculation in \eqref{eq:weak-hodge} gives
\begin{align}
  &(\nabla\times\bw,\nabla\times\bv)_{L^2(M)}
  +
  (\nabla\cdot\bw,\nabla\cdot\bv)_{L^2(M)}
  =
  (\bg,\bv)_{L^2(M)},
  \qquad
  \bv\in V_\#(M),
\end{align}
where
\begin{align}
  \bg
  \coloneqq
  \chi\bf-[\Lap,\chi]\bu
  \in L^2(M;\CC^3).
\end{align}
If $L_\#$ denotes the weak relative or absolute Hodge Laplacian on
$M$, then
\begin{align}
  (L_\#+C_0)\bw
  =
  \bg+C_0\bw.
\end{align}
The right-hand side belongs to $L^2(M;\CC^3)$.  The relative and
absolute versions of
\cite[Chapter 5, Propositions 9.5--9.6]
{taylor1996partial} therefore give
\begin{align}
  \bw\in H^2(M;\CC^3)
\end{align}
and the estimate
\begin{align}
  \|\bw\|_{H^2(M)}
  \leq
  C\left(
    \|\bg\|_{L^2(M)}
    +
    \|\bw\|_{H^1(M)}
  \right).
\end{align}
Since $[\Lap,\chi]$ is a first-order differential operator with
compactly supported coefficients,
\begin{align}
  \|\bg\|_{L^2(M)}
  \leq
  C\left(
    \|\bf\|_{\mathcal H}
    +
    \|\bu\|_{H^1(\Omega)}
  \right).
\end{align}
Because $\chi\equiv1$ on $B(0,\Rscat)$ and
$\bf=\widetilde P_\#\bu$, it follows that
\begin{align}\label{eq:local-H2-P}
  \|\bu\|_{H^2(\Omega_{\Rscat})}
  \leq
  C\left(
    \|\widetilde P_\#\bu\|_{\mathcal H}
    +
    \|\bu\|_{H^1(\Omega)}
  \right).
\end{align}
In particular,
\begin{align}
  \bu\in H^2_{\mathrm{loc}}(\overline\Omega;\CC^3).
\end{align}

To obtain global regularity, choose a cutoff $\eta$ which vanishes near
the obstacle and equals one outside a sufficiently large ball.
Extending $\eta\bu$ to $\RR^3$, we have
\begin{align}
  -\Lap(\eta\bu)
  =
  \eta\bf-[\Lap,\eta]\bu
  \in L^2(\RR^3;\CC^3).
\end{align}
The standard elliptic estimate on $\RR^3$, applied componentwise,
therefore gives $\eta\bu\in H^2(\RR^3;\CC^3)$.  Combining this with
the local regularity above yields
\begin{align}
  \bu\in H^2(\Omega;\CC^3).
\end{align}

The essential boundary condition is already contained in
$\bu\in V_\#$.  It remains to recover the natural boundary condition.
Comparing \eqref{eq:green-form-both} with \eqref{eq:weak-hodge}, in the
relative case we obtain
\begin{align}
  \int_\Gamma
  (\bn\cdot\overline{\bv})\,\nabla\cdot\bu\dd S
  =
  0,
  \qquad
  \bv\in V_{\mathrm{rel}}.
\end{align}
Taking test functions with arbitrary normal trace gives
\begin{align}
  \nabla\cdot\bu|_\Gamma=0.
\end{align}
In the absolute case, the same comparison gives
\begin{align}
  \int_\Gamma
  \overline{\bv}\cdot
  \left(
    \bn\times(\nabla\times\bu)
  \right)\dd S
  =
  0,
  \qquad
  \bv\in V_{\mathrm{abs}}.
\end{align}
Taking test functions with arbitrary tangential trace gives
\begin{align}
  \bn\times(\nabla\times\bu)|_\Gamma={\mathbf 0}.
\end{align}
Thus $\bu\in\mathcal D_\#$, and hence
\begin{align}
  \mathcal D(\widetilde P_\#)
  \subset
  \mathcal D_\#.
\end{align}
We conclude that
\begin{align}
  \mathcal D(\widetilde P_\#)
  =
  \mathcal D_\#,
  \qquad
  \widetilde P_\#\bu
  =
  -\Lap\bu.
\end{align}
Therefore $\widetilde P_\#=P_\#$, so $P_\#$ is non-negative and
self-adjoint.  After this identification,
\eqref{eq:square-root-domain} and \eqref{eq:local-H2-P} hold with
$P_\#$ in place of $\widetilde P_\#$.
\end{proof}

Before proceeding, we record the characterization of the domain of the
square root \eqref{eq:square-root-domain} as a separate corollary of the above proof:
\begin{corollary}\label{cor:domainsquareroot}
  For $P_\#$ as above,
  $$
D(P_\#^{1/2}) \subset H^1(\Omega).
  $$
   \end{corollary}

\begin{lemma}\label{lem:vain_2}
We have 
\begin{align}
    1_{B(0,\Rscat)} (P_\#+ i )^{-1} \colon \mathcal H \to \mathcal H 
\end{align}
is compact for $\#\in\{\mathrm{rel},\mathrm{abs}\}$.
\end{lemma}

\begin{proof}
Fix $\#\in\{\mathrm{rel},\mathrm{abs}\}$ and set
\begin{align}
  \bu\coloneqq(P_\#+i)^{-1}\bf.
\end{align}
Then $\bu\in\mathcal D(P_\#)$ and
\begin{align}
  -\Lap\bu
  =
  P_\#\bu
  =
  \bf-i\bu.
\end{align}
Since $P_\#$ is self-adjoint and non-negative, the functional calculus
gives
\begin{align}
  \|\bu\|_{\mathcal H}
  &\leq
  \|\bf\|_{\mathcal H},\\
  \|P_\#\bu\|_{\mathcal H}
  &\leq
  \|\bf\|_{\mathcal H},\\
  \|\sqrt{P_\#}\bu\|_{\mathcal H}
  &\leq
  C\|\bf\|_{\mathcal H}.
\end{align}
Using $\mathcal D(P_\#^{1/2})=V_\#$ and the Gaffney estimate
\eqref{eq:maxwell-estimate}, we obtain
\begin{align}
  \|\bu\|_{H^1}^2
  &\lesssim
  B_\#(\bu,\bu)+\|\bu\|_{\mathcal H}^2\\
  &=
  \|\sqrt{P_\#}\bu\|_{\mathcal H}^2
  +
  \|\bu\|_{\mathcal H}^2
  \lesssim
  \|\bf\|_{\mathcal H}^2.
\end{align}
The localized estimate \eqref{eq:local-H2-P} therefore gives
\begin{align}
  \|\bu\|_{H^2(\Omega_{\Rscat})}
  \leq
  C\|\bf\|_{\mathcal H}.
\end{align}
Thus
\begin{align}
  \bf
  \longmapsto
  \bu|_{\Omega_{\Rscat}}
\end{align}
is bounded from $\mathcal H$ into
$H^2(\Omega_{\Rscat};\CC^3)$.  Since $\Omega_{\Rscat}$ is bounded with
Lipschitz boundary, the Rellich embedding
\begin{align}
  H^2(\Omega_{\Rscat};\CC^3)
  \lhook\joinrel\longrightarrow
  L^2(\Omega_{\Rscat};\CC^3)
\end{align}
is compact.  Composing with extension by zero from
$L^2(\Omega_{\Rscat};\CC^3)$ into $\mathcal H$ shows that
\begin{align}
  1_{B(0,\Rscat)}(P_\#+i)^{-1}
  \colon
  \mathcal H\longrightarrow\mathcal H
\end{align}
is compact.
\end{proof}

We now verify that $P_\#$ (for $\# \in \{\mathrm{rel},\mathrm{abs}\}$) fits into the black-box framework. The compactness statement in Lemma \ref{lem:vain_2}, together with the fact that $P_\#$ agrees with
the free vector Laplacian outside $B(0,\Rscat)$, is the compactness hypothesis
needed in the black-box scattering construction.  
The meromorphic continuation of the cut-off resolvent then follows from the standard
analytic Fredholm argument in the black-box framework.

The operator $P_\#$ also satisfies the following exterior compatibility
properties.  

\begin{enumerate}
  \item If $\bu\in\mathcal D(P_\#)$, then
  \begin{align}
    \bu|_{\mathbb R^3\setminus B(0,\Rscat)}\in
    H^2(\mathbb R^3\setminus B(0,\Rscat);\CC^3).
  \end{align}

  \item For every $\bu\in\mathcal D(P_\#)$, one has
  \begin{align}
    (P_\#\bu)|_{\mathbb R^3\setminus B(0,\Rscat)}
    =
    -\Lap\left(\bu|_{\mathbb R^3\setminus B(0,\Rscat)}\right),
  \end{align}
  where the Laplacian acts componentwise.

  \item If $\bv\in H^2(\mathbb R^3;\CC^3)$ and
  \begin{align}
    \bv|_{B(0,\Rscat+\epsilon)}\equiv {\mathbf 0}
  \end{align}
  for some $\epsilon>0$, then $\bv|_\Omega\in\mathcal D(P_\#)$ and
  \begin{align}
    P_\#(\bv|_\Omega)=(-\Lap\bv)|_\Omega .
  \end{align}
\end{enumerate}

Lemmas \ref{lem:vainlem1} and \ref{lem:vain_2}, together with the
three properties above, establish that $P_\#$ is a vectorial black-box
Hamiltonian in the sense of \cite[Chapter 4]{dyatlov2019mathematical}.
The additional nontrapping condition required for
\cite[Theorem 4.43]{dyatlov2019mathematical} is supplied by
\Cref{thm:non-trapping-maxwell}.
  
\section{Semiclassical trace estimates}
\label{sec:trace}

In this section, we record the classically-known trace regularity/right inverse estimates (i.e., that the Dirichlet/Neumann trace loses $1/2$, resp.\ $3/2$ orders of Sobolev regularity, with a right inverse which makes up those losses) in the context of semiclassical Sobolev regularity.
The classical proofs (see, e.g., \cite[Ch.\ 4]{taylor1996partial}, \cite[Ch.\ 1]{LiMa:72}) carry over to the semiclassical setting, as long as one replaces the Fourier transform with the semiclassical Fourier transform.  These semiclassical estimates are stated (without proof) in, e.g., \cite[Equations 6.6 and 6.7]{Sjostrand2014} and appear for a restricted range of spaces in \cite[Theorem 5.6.4]{Ne:01}.
Multi-parameter generalisations of these results appear in \cite[Theorem 3.6]{DenkVolevich2002}.

We use the convention
\be
\mathcal{F}_hf(\xi) = \int_{\mathbb{R}^n} e^{-i\xi\cdot x/h}f(x)\dd x
\ee
for the semiclassical Fourier transform, in which case the Fourier Inversion Formula and the Plancherel Theorem become \cite[Section 3.3]{zworski2012semiclassical}
\be
\begin{aligned}
\mathcal{F}_h^{-1}\psi(x) &= (2\pi h)^{-n}\int_{\mathbb{R}^n} e^{ix\cdot\xi/h}\psi(\xi)\dd \xi,\\
\|f\|_{L^2(\mathbb{R}^n)} &= (2\pi h)^{-n/2}\|\mathcal{F}_hf\|_{L^2(\mathbb{R}^n)}.
\end{aligned}
\ee
The semiclassical Sobolev norm on $\mathbb{R}^n$ then becomes
\be
\|f\|_{H^s_h(\mathbb{R}^n)} = \|\langle hD\rangle^sf\|_{L^2(\mathbb{R}^n)} = (2\pi h)^{-n/2}\|\langle\xi\rangle^s\mathcal{F}_hf\|_{L^2(\mathbb{R}^n)}.
\ee

\subsection{Traces on half-spaces}\label{section:trace}

For convenience we only consider restricting to a hyperplane, i.e., codimension $1$, but the same arguments work with analogous results for arbitrary codimension.

Suppose $f:\mathbb{R}^{n-1}_x\times\mathbb{R}_{x'}\to\mathbb{C}$, and $g:\mathbb{R}^{n-1}_x\to\mathbb{C}$, $g(x) = f(x,0)$. Then
\be
\begin{aligned}
g(x) &= \mathcal{F}_h^{-1}(\mathcal{F}_hf)(x,0) \\
&= (2\pi h)^{-n}\int_{\mathbb{R}^n}e^{i(x\cdot\xi + 0\cdot\xi')/h}\mathcal{F}_hf(\xi,\xi')\dd \xi\dd \xi' \\
&=(2\pi h)^{-(n-1)}\int_{\mathbb{R}^{n-1}}e^{ix\cdot\xi/h}\left((2\pi h)^{-1}\int_{\mathbb{R}}\mathcal{F}_hf(\xi,\xi')\dd\xi'\right)\dd \xi,
\end{aligned}
\ee
from which we conclude
\be
\mathcal{F}_hg(\xi) = (2\pi h)^{-1}\int_{\mathbb{R}}\mathcal{F}_hf(\xi,\xi')\,d\xi'\quad\text{ for }\xi\in\mathbb{R}^{n-1}.
\ee
We now apply the usual argument to estimate $\|g\|_{H^s_h}$ in terms of $\|f\|_{H^{s+1/2}_h}$.
For $s>0$, we have
\be
\begin{aligned}
\|g\|_{H^s_h(\mathbb{R}^{n-1})}^2 =(2\pi h)^{-(n-1)}\int_{\mathbb{R}^{n-1}}(2\pi h)^{-2}\langle\xi\rangle^{2s}\left|\int_{\mathbb{R}}\mathcal{F}_hf(\xi,\xi')\,d\xi'\right|^2\,d\xi.
\end{aligned}
\ee
Applying Cauchy--Schwarz to $\mathcal{F}_hf = (\mathcal{F}_hf\langle(\xi,\xi')\rangle^{s+1/2})\cdot\langle(\xi,\xi')\rangle^{-(s+1/2)}$, and noting that
\be
\begin{aligned}\int_{\mathbb{R}}\langle(\xi,\xi')\rangle^{-2s-1}\,d\xi' &= \int_{\mathbb{R}}\frac{1}{(1+|\xi|^2+|\xi'|^2)^{s+1/2}}\,d\xi' \\
&\overset{\xi' = \langle\xi\rangle\eta}{=}\int_{\mathbb{R}}\frac{1}{\langle\xi\rangle^{2s+1}(1+\eta^2)^{s+1/2}}\langle\xi\rangle\,d\eta =C_s\langle\xi\rangle^{-2s}
\end{aligned}
\ee
where $C_s = \int_{\mathbb{R}}(1+\eta^2)^{-(s+1/2)}\,d\eta = B(1/2,s)$, it follows that
\be
\left|\int_{\mathbb{R}}\mathcal{F}_hf(\xi,\xi')\,d\xi'\right|^2\le C_s\langle\xi\rangle^{-2s}\int_{\mathbb{R}}|\mathcal{F}_hf(\xi,\xi')|^2\langle(\xi,\xi')\rangle^{2(s+1/2)}\,d\xi',
\ee
so
\be
\begin{aligned}
\|g\|_{H^s_h(\mathbb{R}^{n-1})}^2 
&=(2\pi h)^{-(n+1)}\int_{\mathbb{R}^{n-1}}\langle\xi\rangle^{2s}\left|\int_{\mathbb{R}}\mathcal{F}_hf(\xi,\xi')\,d\xi'\right|^2\,d\xi \\
&\le (2\pi h)^{-(n+1)}\int_{\mathbb{R}^{n-1}}C_s\left(\int_{\mathbb{R}}|\mathcal{F}_hf(\xi,\xi')|^2\langle(\xi,\xi')\rangle^{2(s+1/2)}\,d\xi'\right)\,d\xi \\
&= C_s(2\pi h)^{-1}\cdot (2\pi h)^{-n}\int_{\mathbb{R}^n}|\mathcal{F}_hf(\xi,\xi')|^2\langle(\xi,\xi')\rangle^{2(s+1/2)}\,d\xi\,d\xi' \\
&= C_s(2\pi h)^{-1}\|f\|_{H^{s+1/2}_h(\mathbb{R}^n)}^2.
\end{aligned}
\ee
This recovers the classical trace result that an $H^{s+1/2}$ function restricts to an $H^s$ function on the boundary, while also showing that it loses a power of $h^{1/2}$ under the semiclassical scaling.

We now follow the standard right inverse procedure. Given $g\in H^s(\mathbb{R}^{n-1}$), define $f$ by its semiclassical Fourier transform as
\be
\mathcal{F}_hf(\xi,\xi') = \frac{2\pi h \mathcal{F}_hg(\xi)\langle \xi\rangle^{2s}}{C_s\langle(\xi,\xi')\rangle^{2s+1}}.
\ee
Then, by construction, for each $\xi$ we have
\be
(2\pi h)^{-1}\int_{\mathbb{R}}\mathcal{F}_hf(\xi,\xi')\,d\xi'=\mathcal{F}_hg(\xi)\langle\xi\rangle^{2s}C_s^{-1}\int_{\mathbb{R}}\langle(\xi,\xi')\rangle^{-2s-1}\,d\xi' = \mathcal{F}_hg(\xi),
\ee
i.e., the trace of $f$ is $g$ by construction. Moreover, we estimate the $H^{s+1/2}_h$ norm of $f$ by the $H^s_h$ norm of $g$, as follows:
\be
\begin{aligned}
\|f\|_{H^{s+1/2}_h}^2 &= (2\pi h)^{-n}\|\langle(\xi,\xi')\rangle^{s+1/2}\mathcal{F}_hf\|_{L^2(\mathbb{R}^n_\xi)}^2 \\
&=(2\pi h)^{-n}\int_{\mathbb{R}^n}\langle(\xi,\xi')\rangle^{2s+1}\frac{(2\pi h)^2|\mathcal{F}_hg(\xi)|^2\langle\xi\rangle^{4s}}{C_s^2\langle(\xi,\xi')\rangle^{4s+2}}\,d\xi\,d\xi' \\
&=\frac{(2\pi h)^{-n+2}}{C_s^2}\int_{\mathbb{R}^{n-1}}|\mathcal{F}_hg(\xi)|^2\langle\xi\rangle^{4s}\left(\int_{\mathbb{R}}\langle(\xi,\xi')\rangle^{-(2s+1)}\,d\xi'\right)\,d\xi \\
&=\frac{(2\pi h)^{-n+2}}{C_s^2}\int_{\mathbb{R}^{n-1}}|\mathcal{F}_hg(\xi)|^2\langle\xi\rangle^{4s}\cdot C_s\langle\xi\rangle^{-2s}\,d\xi \\
&=\frac{2\pi h}{C_s}\cdot(2\pi h)^{-(n-1)}\int_{\mathbb{R}^{n-1}}\langle\xi\rangle^{2s}|\mathcal{F}_hg(\xi)|^2\,d\xi = \frac{2\pi h}{C_s}\|g\|_{H^s_h}^2.
\end{aligned}
\ee
Finally, we note that for fixed $g\in H^s(\mathbb{R}^{n-1})$, thinking of $f$ as depending on $h$, the map $h\to f$ is continuous from $(0,\infty)$ to $H^{s+1/2}(\mathbb{R}^n)$, as can be checked with the explicit formulas for $\mathcal{F}_hf$ and the continuity of $\mathcal{F}_h$ and $\mathcal{F}_h^{-1}$ in $h$.
To summarize, we have
\begin{proposition}
\label{prop:dir-h}
The Dirichlet trace $\tau_D$, initially defined $\mathcal{S}(\mathbb{R}^n)\to\mathcal{S}(\mathbb{R}^{n-1})$ by $f(x,x')\mapsto f(x,0)$, extends to a continuous map $H^{s+1/2}_h(\mathbb{R}^n)\to h^{-1/2}H_h^s(\mathbb{R}^{n-1})$ for all $s>0$, with
\be
\|\tau_Df\|_{H^s_h}^2\le \frac{C_s}{2\pi h}\|f\|_{H^{s+1/2}_h}^2.
\ee
Moreover, for fixed $s>0$, there exists an $h$-dependent right inverse $R_D(h):H^s(\mathbb{R}^{n-1})\to H^{s+1/2}(\mathbb{R}^n)$ for every $h>0$ sufficiently small, satisfying $\tau_D\circ R_D(h) = \text{Id}$ on $H^s(\mathbb{R}^{n-1})$, and
\be
\|R_D(h)g\|_{H^{s+1/2}_h}^2 = \frac{2\pi h}{C_s}\|g\|_{H^s_h}^2,
\ee
i.e.\ $R_D(h)$ is uniformly bounded when viewed as a family of maps $R_D(h): h^{-1/2}H^s_h\to H^{s+1/2}_h$. Finally, the map $h\to R_D(h)$ is continuous from $(0,\infty)$ to $\mathcal{L}(H^s, H^{s+1/2})$ in the strong operator topology, i.e.\ for fixed $g\in H^s$, the map $h\to R_D(h)g$ is continuous in $H^{s+1/2}$.
\end{proposition}
We can play the same game with the Neumann trace. For $f:\mathbb{R}^{n-1}_x\times\mathbb{R}_{x'}\to\mathbb{C}$, let $g(x) = \partial_{x'}f(x,0)$. Noting that
\be
\partial_{x'}f(x,x') = (2\pi h)^{-n}\int_{\mathbb{R}^n}e^{i(x\cdot\xi + x'\xi')/h}\frac{i\xi'}{h}\mathcal{F}_hf(\xi,\xi')\,d\xi\,d\xi',
\ee
it follows that
\be
\begin{aligned}
g(x) &= (2\pi h)^{-(n-1)}\int_{\mathbb{R}^{n-1}}e^{ix\cdot\xi/h}\frac{i}{2\pi h^2}\int_{\mathbb{R}}\xi'\mathcal{F}_hf(\xi,\xi')\,d\xi'\,d\xi\\
\implies\mathcal{F}_hg(\xi) &= \frac{i}{2\pi h^2}\int_{\mathbb{R}}\xi'\mathcal{F}_hf(\xi,\xi')\,d\xi'.
\end{aligned}
\ee
Consequently,
\be
\begin{aligned}
\|g\|_{H^s_h}^2 &= (2\pi h)^{-(n-1)}\int_{\mathbb{R}^{n-1}}\langle\xi\rangle^{2s}|\mathcal{F}_hg(\xi)|^2\,d\xi \\
&=(2\pi h^3)^{-1}(2\pi h)^{-n}\int_{\mathbb{R}^{n-1}}\langle\xi\rangle^{2s}\left|\int_{\mathbb{R}}\xi'\mathcal{F}_hf(\xi,\xi')\,d\xi'\right|^2\,d\xi \\
&\le(2\pi h^3)^{-1}(2\pi h)^{-n}\int_{\mathbb{R}^{n-1}}\langle\xi\rangle^{2s}\cdot C'_s\langle\xi\rangle^{-2s}\cdot\int_{\mathbb{R}}|\mathcal{F}_hf(\xi,\xi')|^2\langle(\xi,\xi')\rangle^{2s+3}\,d\xi'\,d\xi \\
&=\frac{C_s'}{2\pi h^3}\|f\|_{H^{s+3/2}_h}^2,
\end{aligned}
\ee
where $C_s' = \int_{\mathbb{R}}\frac{\eta^2}{(1+\eta^2)^{s+3/2}}\,d\eta$, since
\be
\int_{\mathbb{R}}\frac{\xi'^2}{\langle(\xi,\xi')\rangle^{2s+3}}\,d\xi'\overset{\xi'=\langle\xi\rangle\eta}{=}\int_{\mathbb{R}}\frac{\langle\xi\rangle^2\eta^2}{\langle\xi\rangle^{2s+3}\langle\eta\rangle^{2s+3}}\langle\xi\rangle\,d\eta = C_s'\langle\xi\rangle^{-2s}.
\ee
For a right inverse, for a fixed $g$ and $s>0$ we set
\be
\mathcal{F}_hf(\xi,\xi') = \frac{2\pi h^2\mathcal{F}_hg(\xi)\langle\xi\rangle^{2s}\xi'}{iC_s'\langle(\xi,\xi')\rangle^{2s+3}},
\ee
since then
\be
\begin{aligned}
\frac{i}{2\pi h^2}\int_{\mathbb{R}}\xi'\mathcal{F}_hf(\xi,\xi')\,d\xi' &=\frac{\mathcal{F}_hg(\xi)\langle\xi\rangle^{2s}}{C_s'}\int_{\mathbb{R}}\frac{\xi'^2}{\langle(\xi,\xi')\rangle^{2s+3}}\,d\xi' = \mathcal{F}_hg(\xi).
\end{aligned}
\ee
We then estimate
\be
\begin{aligned}
\|f\|_{H_h^{s+3/2}}^2 &= (2\pi h)^{-n}\int_{\mathbb{R}^n}\langle(\xi,\xi')\rangle^{2s+3}|\mathcal{F}_hf(\xi,\xi')|^2\,d\xi\,d\xi' \\
&=(2\pi h)^{-n}\int_{\mathbb{R}^{n-1}}\frac{(2\pi h^2)^2|\mathcal{F}_hg(\xi)|^2\langle\xi\rangle^{4s}}{(C_s')^2}\int_{\mathbb{R}}\langle(\xi,\xi')\rangle^{2s+3}\frac{(\xi')^2}{\langle(\xi,\xi')\rangle^{4s+6}}\,d\xi'\,d\xi \\
&=(2\pi h)^{-(n-1)}\int_{\mathbb{R}^{n-1}}\frac{2\pi h^3|\mathcal{F}_hg(\xi)|^2\langle\xi\rangle^{4s}}{(C_s')^2}\cdot C_s'\langle\xi\rangle^{-2s}\,d\xi \\
&=\frac{2\pi h^3}{C_s'}\cdot(2\pi h)^{-(n-1)}\int_{\mathbb{R}^{n-1}}|\mathcal{F}_hg(\xi)|^2\langle\xi\rangle^{2s}\,d\xi = \frac{2\pi h^3}{C_s'}\|g\|_{H^s_h}^2.
\end{aligned}
\ee
Finally, like earlier, for a fixed $g$ the map $h\to f$ is continuous $(0,\infty)\to H^{s+3/2}$ from the explicit formulas.
Thus, to summarize:
\begin{proposition}
\label{prop:neu-h}
The Neumann trace $\tau_N$, initially defined $\mathcal{S}(\mathbb{R}^n)\to\mathcal{S}(\mathbb{R}^{n-1})$ by $f(x,x')\mapsto \partial_{x'}f(x,0)$, extends to a continuous map $H^{s+3/2}_h(\mathbb{R}^n)\to h^{-3/2}H_h^s(\mathbb{R}^{n-1})$ for all $s>0$, with
\be
\|\tau_Nf\|_{H^s_h}^2\le \frac{C_s'}{2\pi h^3}\|f\|_{H^{s+3/2}_h}^2.
\ee
Moreover, for fixed $s>0$, there exists an $h$-dependent right inverse $R_N(h):H^s(\mathbb{R}^{n-1})\to H^{s+3/2}(\mathbb{R}^n)$, satisfying $\tau_N\circ R_N(h) = \text{Id}$ on $H^s(\mathbb{R}^{n-1})$, and
\be
\|R_N(h)g\|_{H^{s+3/2}_h}^2 = \frac{2\pi h^3}{C_s'}\|g\|_{H^s_h}^2,
\ee
i.e.\ $R_N(h)$ is uniformly bounded as a family of maps $R_N(h): h^{-3/2}H^s_h\to H^{s+3/2}_h$. Finally, the map $h\to R_N(h)$ is continuous from $(0,\infty)$ to $\mathcal{L}(H^s,H^{s+3/2})$ in the strong operator topology.
\end{proposition}

\subsection{Right inverse with prescribed Dirichlet and Neumann data}

\begin{proposition}
\label{prop:right-inverse-h}
Let $\Omega$ be a bounded open set in $\mathbb{R}^n$ with smooth boundary, or the exterior of such a set. For any $s>3/2$, there exists $C>0$ such that, for any $g_0\in H^{s-1/2}(\partial\Omega)$, $g_1\in H^{s-3/2}(\partial\Omega)$, and $h>0$, there exists $f\in H^s(\Omega)$ (depending on $g_0,g_1,h$) such that
\be
f|_{\partial\Omega} = g_0,\quad \partial_{\mathbf{n}} f|_{\partial\Omega} = g_1,
\ee
and
\be
\|f\|_{H^s_h(\Omega)} \le C\left(h^{1/2}\|g_0\|_{H^{s-1/2}_h(\partial\Omega)} + h^{3/2}\|g_1\|_{H^{s-3/2}_h(\partial\Omega)}\right).
\ee
Moreover, the $f$ can be chosen in a way such that if $\{g_0^{(j)}\}$, $\{g_1^{(j)}\}$, and $\{h^{(j)}\}$ are sequences in $H^{s-1/2}(\partial\Omega)$, $H^{s-3/2}(\partial\Omega)$, and $(0,\infty)$, respectively, converging to $g_0$, $g_1$, and $h$ in $H^{s-1/2}$, $H^{s-3/2}$, and $(0,\infty)$, respectively, then the corresponding sequence $\{f^{(j)}\}$ converges to $f$ in $H^s(\Omega)$ as well.
\end{proposition}
\begin{proof}
Assume first that $\Omega$ is bounded.
By localization arguments and passing to normal coordinates, it suffices to replace $\Omega$ with the half-space $\{(x,x')\in\mathbb{R}^{n-1}\times\mathbb{R}\,:\,x'>0\}$, with the assumption that $g_0,g_1$ are compactly supported.
By Propositions \ref{prop:dir-h} and \ref{prop:neu-h}, there exist $f_0(x,x')$, $f_1(x,x')$ such that $f_0(x,0) = g_0(x)$, $\partial_{x'}f_1(x,0) = -g_1(x)$ (namely $f_0 = R_D(h)g_0$ and $f_1=-R_N(h)g_1$), and
\be
\|f_0\|_{H^s_h} \le Ch^{1/2}\|g_0\|_{H^{s-1/2}_h},\quad \|f_1\|_{H^s_h}\le Ch^{3/2}\|g_1\|_{H^{s-3/2}_h}
\ee
where $C>0$ does not depend on $h$. Then
\be
f(x,x') := 2f_0(x,x')-f_0(x,2x') + f_1(x,2x')-f_1(x,x')
\ee
satisfies $f(x,0) = f_0(x,0) = g_0(x)$, $\partial_{\mathbf{n}}f(x,0) = -\partial_{x'}f_1(x,0) = g_1(x)$, and
\be 
\|f\|_{H^s_h} \le C'\left(h^{1/2}\|g_0\|_{H^{s-1/2}_h}+h^{3/2}\|g_1\|_{H^{s-3/2}_h}\right).
\ee
Since $g_0$ and $g_1$ are compactly supported, we may multiply $f$ by an appropriate compactly supported function, without changing any of the above properties, except possibly adjusting the constant above.

Having proven this for bounded open $\Omega$ with smooth boundary, assume now that $\Omega$ is in fact the exterior of such a set. Choose $R'>R>0$ such that the open ball $B_R(0)$ contains $\partial\Omega$. Let $\chi\in \mathcal{C}_c^\infty(\mathbb{R}^n)$ be identically equal to $1$ on $B_R(0)$ and supported in $B_{R'}(0)$, and let $\tilde\Omega = \Omega\cap B_{R'}(0)$. Then $\tilde\Omega$ is a bounded open set, with boundary $\partial\tilde\Omega = \partial\Omega\cup \partial B_{R'}(0)$. Letting $\tilde{g}_0$, $\tilde{g}_1$ be equal to $g_0$, resp.\ $g_1$, on $\partial\Omega$, and both be equal to $0$ on $\partial B_{R'}(0)$, it follows that there exists $\tilde{f}\in H^s(\tilde\Omega)$ satisfying $\tilde{f}|_{\partial\tilde\Omega} = \tilde{g}_0$, $\partial_{\mathbf{n}}\tilde{f}|_{\partial\tilde\Omega} = \tilde{g}_1$, with corresponding estimates. Letting $f = \chi\tilde{f}$ then gives the desired function on $\Omega$, with corresponding estimates.

Finally, the convergence statement follows from the continuity of $R_D(h)$ and $R_N(h)$ in $h$ in the strong operator topology, combined with a standard fact from functional analysis that if $\{T_j\}$ is a family of bounded linear operators between Banach spaces which converges in the strong operator topology to $T$, then $g_j\to g$ implies $T_jg_j\to Tg$ as well.
\end{proof}

\section{Derivation of the complex-scaled Maxwell problem}\label{a:scaled}

For a scalar $u$ and vector $\bv$, the complex-scaled differential operators are defined by 
\begin{equation}\label{eq:scaledops}
\begin{aligned}
 \nabla_\theta u&:=(D\Phi_\theta)^{-T}\nabla u,\\
 \operatorname{div}_\theta \bv
   &:=J_\theta^{-1}\operatorname{div}\bigl(J_\theta (D\Phi_\theta)^{-1}\bv\bigr),\\
 \curl_\theta \bv&
   :=J_\theta^{-1}(D\Phi_\theta)\curl\bigl((D\Phi_\theta)^T \bv\bigr),
\end{aligned}
\end{equation}
Then 
\begin{equation}\label{eq:scaledDelta}
 \Delta_\theta u=\operatorname{div}_\theta\nabla_\theta u
 =J_\theta^{-1}\operatorname{div}
 \big(J_\theta (D\Phi_\theta)^{-1}(D\Phi_\theta)^{-T}\nabla u\big)
\end{equation}
is the complex-scaled Laplacian. For radial scaling this gives the operator in, e.g.,  \cite[Equation 1.4]{GLS2};
for Cartesian scaling
\[
 \Delta_\theta=\sum_{j=1}^3
 \left(\frac{1}{1+i(\tan\theta)f_j'(x_j)}\,\partial_{x_j}\right)^2.
\]
The differential operators in \eqref{eq:scaledops} are defined as functions of  the real
variable $\bx$. On $\mathcal B_{\Rstart}$ the map $\Phi_\theta$ is the identity.
Where $\Phi_\theta(\bx)$ is not real, evaluation of a field at $\Phi_\theta(\bx)$
requires an analytic continuation (see the proof of Theorem \ref{thm:agreement}).

The motivation for these definitions is that if $u_\theta=u\circ\Phi_\theta$ and
$\bv_\theta=\bv\circ\Phi_\theta$ with $\bz=\Phi_\theta(\bx)$,  by the chain rule and the Piola identities,
\begin{equation}\label{eq:scaledops-chainrule}
\begin{aligned}
 (\nabla_\bz u)\circ\Phi_\theta
   &=(D\Phi_\theta)^{-T}\nabla_\bx u_\theta,\\
 (\operatorname{div}_\bz \bv)\circ\Phi_\theta
   &=J_\theta^{-1}\operatorname{div}_x
     \bigl(J_\theta(D\Phi_\theta)^{-1}\bv_\theta\bigr),\\
(\curl_\bz \bv)\circ\Phi_\theta
   &=J_\theta^{-1}(D\Phi_\theta)
     \nabla_\bx\times\bigl((D\Phi_\theta)^T\bv_\theta\bigr);
\end{aligned}
\end{equation}
see, e.g., \cite[Lemma 9.6]{ErGu:21} (strictly speaking, \cite[Lemma 9.6]{ErGu:21} only consider real coordinate transformations, but the argument -- using only the chain rule, symmetry of mixed
partial derivatives, and algebraic identities -- applies equally to complex-valued transformations). 

These definitions imply that  
\beq\label
{eq:scaledcurl-chain}
(\curl_\bz \bv)\circ\Phi_\theta
 =\curl_\theta(\bv\circ\Phi_\theta)
 \eeq
so the scaled Maxwell system is 
\begin{equation}\label{eq:Maxwell-scaledcurl}
 \curl_\theta\mathsf E-i\omega\mathsf H=\mathsf F,\qquad
 \curl_\theta\mathsf H+i\omega\mathsf E=\mathsf G
\end{equation}
where $\mathsf E=\newE\circ\Phi_\theta$ and
$\mathsf H=\newH\circ\Phi_\theta$ (provided that the analytic continuation is possible). 
Both here and later in the paper, we use the notation $\mathsf E$ and $\mathsf H$ for the unknowns in the scaled formulation involving $\curl_\theta$.

Since it is convenient to work with the standard $\curl$ operator, we 
introduce the transformed fields
\begin{equation}\label{eq:pullbackfields}
 \newE_\theta=(D\Phi_\theta)^T\mathsf E,\qquad
 \newH_\theta=(D\Phi_\theta)^T\mathsf H.
\end{equation}
Multiplying both equations in \eqref{eq:Maxwell-scaledcurl} by
$J_\theta (D\Phi_\theta)^{-1}$ and then using \eqref{eq:pullbackfields} we obtain 
\begin{equation}\label{eq:transformed-sources}
 \curl \newE_\theta-i\omega M_\theta \newH_\theta={\mathbf F}_\theta,\qquad
 \curl \newH_\theta+i\omega M_\theta \newE_\theta={\mathbf G}_\theta,
\eeq
where
\beqs
{\mathbf F}_\theta=J_\theta (D\Phi_\theta)^{-1}\mathsf F, \qquad
{\mathbf G}_\theta=J_\theta (D\Phi_\theta)^{-1}\mathsf G,
\eeqs
and 
\begin{equation*}
 M_\theta
 =J_\theta (D\Phi_\theta)^{-1}(D\Phi_\theta)^{-T}.
\end{equation*}

\begin{lemma}[Properties of $M_\theta, D\Phi_\theta$, and $J_\theta$]\label{lem:scaled-coefficients}
(i) For radial scaling,
\begin{equation}\label{eq:outerM}
M_\theta=I \quad\text{ for } r\leq \Rstart \quad\text{ and }\quad M_\theta=(1+i\tan\theta)I
 \quad \text{ for } r \geq \Rlin.
\end{equation}

(ii) 
For either scaling in \eqref{eq:scaling},
given $\varepsilon\in(0,\pi/2)$ there exists $C>0$ such that for all
$\theta\in[0,\pi/2-\varepsilon)$,
\beqs
\|D\Phi_\theta\|_{L^\infty(\R^3)}
+\|(D\Phi_\theta)^{-1}\|_{W^{1,\infty}(\R^3)}\leq C.
\eeqs
In particular, $J_\theta^{\pm1}$ and $M_\theta^{\pm1}$ are uniformly bounded in $L^\infty(\R^3)$.
\end{lemma}

\begin{proof}
(i) Recall the standard notation 
\begin{equation}\label{eq:alphabeta}
 \alpha_\theta(r):=1+i(\tan\theta)f'(r),\qquad
 \beta_\theta(r)
: =1+i(\tan\theta)\frac{f(r)}r.
\end{equation}
Then, with  $P_r=\widehat \bx\otimes\widehat \bx$ and $P_t=I-P_r$,
\beq\label{eq:lastproof1}
 D\Phi_\theta
 =\alpha_\theta P_r+\beta_\theta P_t,\qquad
 J_\theta:=\det(D\Phi_\theta)=\alpha_\theta\beta_\theta^2,
\eeq
so that 
\beq\label{eq:lastproof2}
 M_\theta
 =\frac{\beta_\theta^2}{\alpha_\theta}P_r
   +\alpha_\theta P_t
   \quad\text{ and }\quad M_\theta^{-1}
 =\frac{\alpha_\theta}{\beta_\theta^2}P_r
  +\frac1{\alpha_\theta}P_t.
\eeq
The expression \eqref{eq:outerM} then follows from the fact that  $f(r)=0$ for $r\leq \Rstart$ and $f(r)=r$
for $r\ge \Rlin$ \eqref{eq:radialprofile}.

(ii) In the radial case the results follow from \eqref{eq:lastproof1} and \eqref{eq:lastproof2}, along with the facts that  $\Re\alpha_\theta=\Re\beta_\theta=1$.
In the Cartesian case, $D\Phi_\theta=\operatorname{diag}(a_1,a_2,a_3)$ with
$a_j=1+i(\tan\theta)f_j'(x_j)$. Observe that $a_j$ are uniformly bounded and $|a_j|\geq1$.
Finally, since $f_j''$ is bounded, $\partial_{x_j}(a_j^{-1})=-i(\tan\theta)f_j''(x_j)/a_j^2$
is uniformly bounded as well.
\end{proof}

\section*{Statement of AI use}

This project was conceived and mostly completed without use of AI, but some LLM queries proved helpful in overcoming technical points in the later stages of the project.  
LLMs were used extensively in the final stages of manuscript preparation for proofreading and checking the correctness of the arguments.
The text of the paper was completely written by the authors.

\bibliographystyle{plain}
\bibliography{maxwellresolvent2}

\end{document}